\documentclass[12pt]{article}
\usepackage[english]{babel}
\usepackage{pdfpages}
\usepackage{array,xcolor,color,xcolor,caption,subcaption,graphicx,float}
\usepackage{amsmath,amssymb,amsthm,mathtools,bm,enumitem,microtype}
\usepackage[letterpaper,left=0.9in,right=0.9in,top=1in,bottom=1in]{geometry}

\title{Closed-form Exact Solution to Bellman's Lost-in-a-forest Problem in All Isosceles Triangles}
\author{Zhipeng Deng}
\date{}

\graphicspath{{figures/}}
\newtheorem{theorem}{Theorem}
\newtheorem{lemma}[theorem]{Lemma}
\newtheorem{corollary}[theorem]{Corollary}
\newtheorem*{radialtheorem}{Finite approximation theorem}
\newtheorem*{gridcor}{Corollary on minimizing slopes}
\newtheorem*{shapecor}{Corollary on minimizing paths}
\newcommand{\dd}{^{\circ}}

\newcommand{\rot}{\mathcal R}
\newcommand{\Lop}{L}
\newcommand{\bnd}{\mathcal U}
\newcommand{\ph}{\Phi}
\newcommand{\norm}[1]{\left\lVert#1\right\rVert}
\newcommand{\tr}{\renewcommand{\arraystretch}{1.15}}
\newcommand{\strutrow}{\tr}
\newcommand{\Area}{\mathcal A}
\allowdisplaybreaks[2]
\newcommand{\eqindex}[1]{{\scriptsize #1}}
\begin{document}
\maketitle

\begin{abstract}
For Bellman's Lost-in-a-forest Problem in all isosceles triangle with base one, we solve and prove the closed-form exact shortest rectifiable path ensuring escape the isosceles triangle forest when both location and orientation are unknown. The reciprocal length is the least base of a similar closed triangle covering all unit worms. We give closed-form exact solution to path construction and length formula for each base angle. The lower bounds use an ordered list of supporting visits, so the comparison allows arbitrary rectifiable competitors. Some branches are specified by isolated roots and others by a contracting recursion. Infinitely many nonanalytic junctions preclude a finite partition into analytic pieces. The two local minima of the covering area occur at changes of path. The smaller area is $0.25787835028774\ldots$ at $75.5771303689\ldots\dd$. We also give a separate optimization over finitely many headings and rational slopes at each resolution, with explicit error bounds for the length at a fixed angle and the least area over all angles. A sampling criterion recovers all minimizing paths up to parametrization. We have compiled 20 distinct path construction patterns with precise angular intervals, comprising varying numbers of straight-line segments and circular arcs. We also discuss the discrepancies of exact solution with the results from previous numerical simulations by Gibbs.
\end{abstract}

\noindent\textbf{Keywords:} Moser's worm problem, isosceles triangles, support functions, geometric optimization, analytical solution.

\medskip
\noindent\textbf{MSC2020 Classification:} 49Q10, 52A40, 52C15, 90C34.

\tableofcontents

\section{Introduction}

Bellman's lost-in-a-forest problem asks for the shortest curve that cannot be covered by the forest. The hiker knows the shape and size of the forest but knows neither the initial position nor the heading \cite{Bellman}. A path of prescribed length therefore fails precisely when a rigid motion puts its entire trace in the interior. 

Gross \cite{Gross} studied the circular case. Its minimax value is the diameter. Indeed, the point at half the arclength of any shorter curve is the centre of an open disk of the given radius containing the trace. A diameter itself cannot fit. For an infinite strip, Zalgaller \cite{Zalgaller} obtained a curved path. Isbell \cite{Isbell} and Gluss \cite{Gluss} considered searches for a line and a circle, respectively. These target searches illustrate how the information supplied about the boundary affects the strategy. Williams \cite{Williams} and Finch and Wetzel \cite{Finch} discuss the broader problem. The expected distance in a strip \cite{Zalgaller05} and the competitive approximation of escape paths in unknown forests \cite{Kubel} are related objectives with different quantifiers.

In Moser's worm problem the curve length is fixed and the cover varies. The question is how small an area suffices to cover every unit arc, with a separate placement for each arc. Work of Poole and Gerriets \cite{PG}, Norwood, Poole and Laidacker \cite{NPL}, and Wetzel \cite{Wetzel13} gives constructions and bounds. Johnson, Poole and Wetzel \cite{JPW} treat the smaller class of convex arcs. Panraksa, Wetzel and Wichiramala \cite{PWW} prove that for each fixed $n$ a convex set can cover all $n$-segment unit arcs and still miss a unit arc. That result alone does not identify which triangles have this property. We give a quantitative answer for a range of isosceles triangles in Section~2.10.

For a fixed similarity class the forest and worm questions are dual under scaling \cite{Finch}. \textbf{Bellman's "lost-in-a-forest" problem is precisely to find the shortest curve that cannot be covered by a given shape.} An escaping path gives an upper bound for the escape length and hence a lower bound for the requisite covering area. A proof that all shorter paths fit gives the reverse bounds. The change from open to closed containment at equality is crucial. We use the scaling relation in Section~2.1.

While closed-form exact solution would allow for the direct determination of precise results without the need for complex numerical simulations, deriving such a solution is extremely challenging, and existing literature on the subject is limited. For triangles, Besicovitch \cite{Besicovitch} identified a three-link obstruction for the equilateral case. Coulton and Movshovich \cite{Coulton} and Movshovich \cite{Mov} developed the corresponding covering theory for families of triangles. Gibbs \cite{Gibbs} used a numerical search to propose eleven phases for isosceles triangles. His area plot and estimates on pp.~15--16 locate two very close minima. His conjectures raise two distinct questions. Which contacts are necessary to guarantee escape at every orientation? Can any shorter path realize them, perhaps by visiting the contacts in a different order? Actually, little is known about exact escape path patterns in various scenarios, particularly those involving different types of triangles, where the escape path shape can be highly complex, comprising a varying number of straight-line segments and curves.

Three formulations underlie our analysis. Deng \cite{DengGeneral} describes the optimization over placements, \cite{DengProof} develops the boundary conditions for escape, and \cite{DengTri} relates covering by triangles to three supporting directions. Related work treats the strip and the broadworm \cite{DengStrip} and numerical optimization for quadrilaterals \cite{DengQuad}. Recent exact analyses include the golden gnomon at base angle $36\dd$ \cite{Gnomon}, Wetzel's $30\dd$--$60\dd$--$90\dd$ triangle \cite{Wetzel}, and a support certificate at slope $766/197$ \cite{DengBalance}. Only a few special cases and subfamilies have been treated in this way. The cited literature lacks a closed-form analytical solution for the full isosceles family.

The purpose of this paper is to determine the closed-form exact unit-base isosceles triangle escape length and the corresponding unit-worm area, while allowing all rectifiable paths. We give a construction and a matching lower bound at each slope. We also compare the two area minima. Section~\ref{sec:radial} gives a second method of determining the unrestricted value. It uses timed observations and yields bounds for the minimum over all shapes without selecting a contact pattern. The detailed branch comparisons combine analytic estimates with finite interval and integer inequalities in the appendix. Section~2.10.1 compares the resulting geometries with Gibbs's proposals. The term closed form has a limitation here. The finite constructions use selected roots of explicit systems and elementary functions. The infinite constructions use a contracting recursion with a proved error estimate. 

\section{Method and solution}
\subsection{Normalization and the covering problem}

Let $\alpha$ be either base angle and $t=\tan\alpha$. Choose the unit-base isosceles triangle
\[
 T_t=\operatorname{conv}\{(-1/2,0),(1/2,0),(0,t/2)\},
 \qquad 0<\alpha<\pi/2.
\]
If $\ell$ denotes rectifiable length, define the unit-base length by
\[
 L(t)=\inf_\gamma\left\{\ell(\gamma):
 \ g(\gamma)\not\subset\operatorname{int}T_t
 \text{ for every rigid motion }g\right\}.
\]
Here and below a curve in a set relation means its trace. The length for a base of length $b$ is $bL(t)$. For equal sides of length one it is $2L(t)/\sqrt{1+t^2}$. Thus a triangle with unit escape length has base $1/L(t)$ and height $t/(2L(t))$. Formulas use radians, even when tables and figures give degrees. Finite decimals used as bounds in proofs are rational numbers.

We use the forest--worm correspondence of Deng \cite{DengProof}. The escape test uses the open triangle. The least closed triangle of the given shape covering all unit paths has base $1/L(t)$ and area $\Area(t)=t/(4L(t)^2)$. The inclusions $T_s\subset T_t\subset (t/s)T_s$ give the useful continuity estimate
\[
          L(s)\le L(t)\le(t/s)L(s)\qquad (0<s\le t).\tag{N}
\]

Figure 1 shows the exact unit-base escape length and the corresponding unit-worm covering area as functions of the base angle \(\alpha\). Although the escape length increases with the base angle, the covering area is nonmonotonic and exhibits two distinct local minima separated by a local maximum at the equilateral configuration.

\begin{figure}[H]
\centering\includegraphics[width=.99\linewidth]{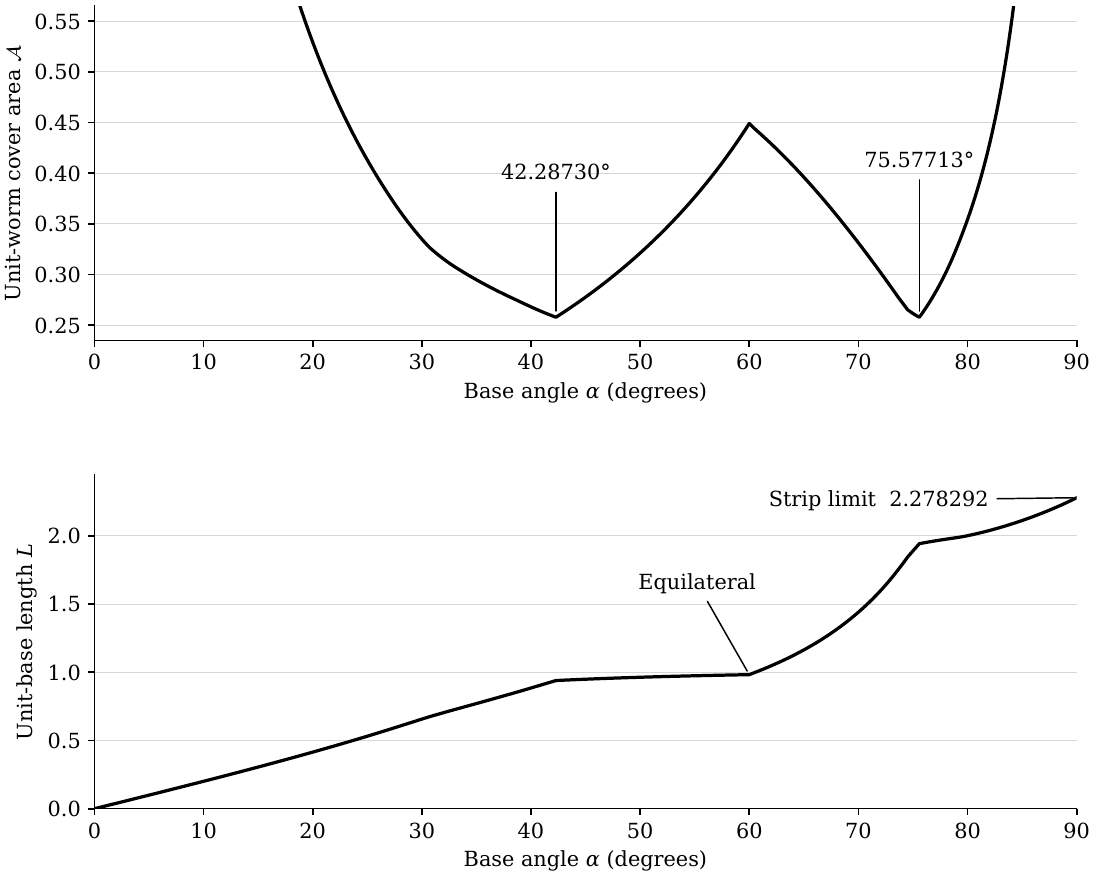}
\caption{Resulting exact unit-worm area and unit-base escape length for isosceles triangles. The area scale is cropped at both ends. }\label{fig:curve}
\end{figure}

\subsection{The angle law}\label{sec:law}
\begin{theorem}[Unrestricted value]\label{thm:main}
For each $0<\alpha<\pi/2$ the infimum defining $L$ is attained. Its unit-base value is given by Table~\ref{tab:law}. At a tie both indicated constructions attain the common length. The proof compares them with all rectifiable paths, with no assumed number of links, arcs or changes of direction.
\end{theorem}
At selected junction angles, geometrically distinct constructions attain the same unrestricted minimum length. Four such pairs of optimal paths are illustrated in Figure 8, demonstrating that the change of optimal branch need not arise from a continuous deformation of a single path geometry.

Table 1 summarizes the complete angle-dependent solution for all nondegenerate unit-base isosceles triangles. For each angular interval, it specifies the minimizing path construction, the exact expression for the unit-base escape length, the numerical value of the right endpoint, and the equations determining the exact junction angle, escape length, and corresponding unit-worm covering area. The indexed rows describe the two infinite sequences of contact changes, while the intermediate rows identify the infinite-contact branches and the isolated harmonic configuration. Representative geometries from these construction families are illustrated in Figures 2–7 and are analyzed in Sections 2.5–2.9.

Write $J=1+t^2$, $H=\sqrt J$, $\epsilon=\pi/2-\alpha$ and
\[
 D_z=5J-4\sqrt{t^4-7t^2+1},\quad
 u=2\max(\alpha,\arctan t_c),\quad v=\arccos(\cos u/2).
\]
On row 3 put $R=2\cos\alpha$, $\Delta=2v-\pi+\alpha$, $d_0=\arctan(\sin\Delta/(R-\cos\Delta))$, $b=v-2(d_0+\Delta)$. All other geometric parameters are local to their row. Write $E_j(t)$ for the length expression on row $j$. The exact pair at any angle $\omega$ of that row, with $s=\tan\omega$, is
\[
 [E_j]_\omega=\left(E_j(s),\frac{s}{4E_j(s)^2}\right).
 \tag{T}
\]
Use the same notation for any other displayed length expression. Thus every interval gives both graphs. At a shared end either expression gives the same pair.

For the contact interval put $k=2\cos\alpha$, $R_c=k/(1+k)$. Write
\[
 \mathcal J=t\left[\frac M2+d-c+2R_c\delta+
 \sum_{i=0}^N\{k(v_i-y_i)+y_i-w_{i+1}\}\right].
\]
On the two finite sequences the subscript selects A or B, the superscript the side, and $N\ge1$ ranges over all integers. The arc counts refer to the entire path at an interior angle. At a junction delete any collapsed arc. For $\mathcal L,\mathcal R,\mathcal S$ use $N=\infty$ or equivalently (A6). The harmonic angle $M_*$ has just two arcs. The four-arc interval $B_0^-$ ends at $C_0^-=\theta_D$. The three-arc arm $B_0^+$ has six arcs in total and ends at $R_0^+=\theta_4$. Row 5 is $A_0^+$. Thus one must distinguish a count on a single arm from a count on the whole path.

The quantities $A_x,A_y$ are the components defined after (8), $a,m,b$ are the selected bearings and $B$ is the half-width in height units. In rows 12--14 evaluate at the unique zero of the derivative of the stated objective in the interval of Section~\ref{sec:polygon}. These are algebraic selectors. On the free pair $W_*>1$ is the selected zero of $\Psi$. The endpoints $0$ and $\pi/2$ are respectively the empty-interior convention and the width-one strip limit. Neither endpoint represents a nondegenerate triangle. The endpoint conventions are
\[
 \begin{aligned}
  &\theta_0=0,\quad L(0)=0,\quad\lim_{t\downarrow0}\Area(t)=+\infty,\\
  &\theta_{20}=\pi/2,\quad L(\infty)=2(\sin u_c+v_c-u_c),\quad
                 \lim_{t\to\infty}\Area(t)=+\infty ,
 \end{aligned}\tag{E}
\]
where $u_c=2\arctan t_c$, $v_c=\arccos(\cos u_c/2)$. See Sections~2.5 and~2.9 for the limiting laws.

\begin{table}[H]
\centering\footnotesize
\caption{Complete angle law. Decimal entries give the right endpoint in degrees, with $N=1$ for an indexed row. The last column are equation numbers for calculating the exact right endpoint and unit-base length, respectively. The escape path results are shown in Figure 2-7.}\label{tab:law}
\renewcommand{\arraystretch}{1.32}
\setlength{\tabcolsep}{2.55pt}
\begin{tabular}{@{}clrl lc@{}}\hline
Row&Exact angle interval&End $(\dd)$ &Construction&Unit-base length $E$&Eq.\ $\alpha/L$\\\hline
1&$(0,\theta_1]$&27.55533015&Free caliper&$t(\sin u+v-u)$&\eqindex{5b/5}\\
2&$(\theta_1,\theta_2]$&29.62456746&Truncated caliper&$t(\sin 2\alpha+v-2\alpha)$&\eqindex{5b/5}\\
3&$(\theta_2,\theta_3]$&30.72938674&Four arcs I&$t(\sin 2\alpha+b-2\alpha+2R d_0)$&\eqindex{5b/5}\\
4a&$(\theta_3,C_0^-]$&30.98673820&Four arcs II&$t[m+kv-(k-1)y-x]$&\eqindex{5c/5a}\\
4b&$(C_{N-1}^-,R_N^-]$&31.02437857&$A_N^-$, $4N+2$ arcs&$\mathcal J_{A_N^-}$&\eqindex{C5b/C2}\\
4c&$(R_N^-,C_N^-]$&31.04202681&$B_N^-$, $4N+4$ arcs&$\mathcal J_{B_N^-}$&\eqindex{C5b/C2}\\
4d&$[F_*,M_*)$&31.75695092&Infinite $\mathcal L$&$\mathcal J_{\mathcal L}$&\eqindex{C8/A6}\\
4e&$\{M_*\}$&31.75695092&Harmonic&$t[\sin(2\alpha)+R_c(\pi-5\alpha)]$&\eqindex{C8/C8a}\\
4f&$(M_*,X_*]$&32.35631316&Infinite $\mathcal R$&$\mathcal J_{\mathcal R}$&\eqindex{C8/A6}\\
4g&$(X_*,S_*]$&32.37689501&Outer arc $\mathcal S$&$\mathcal J_{\mathcal S}$&\eqindex{C8/A6}\\
4h&$(C_N^+,R_N^+]$&32.41686135&$B_N^+$, $4N+6$ arcs&$\mathcal J_{B_N^+}$&\eqindex{C5b/C2}\\
4i&$(R_N^+,C_{N-1}^+]$&32.47629405&$A_N^+$, $4N+4$ arcs&$\mathcal J_{A_N^+}$&\eqindex{C5b/C2}\\
4j&$(C_0^+,\theta_4]$&32.75484314&$B_0^+$, six arcs&$\mathcal J_{B_0^+}$&\eqindex{7a/C2}\\
5&$(\theta_4,\theta_5]$&33.37661226&Terminal $A_0^+$&$t(m_0+b-c+2kh)$&\eqindex{7a/7a}\\
6&$(\theta_5,\theta_6]$&38.08341575&Moving contact I&$t(A_y+b-a)$&\eqindex{8a/8b}\\
7&$(\theta_6,\theta_7]$&39.43516361&Mixed radius II&$t[A_y+m-a+k(b-m)]$&\eqindex{8a/8b}\\
8&$(\theta_7,\theta_8]$&41.75282988&Shifted source III&$t[A_y+k(b-a)]$&\eqindex{8a/8b}\\
9&$(\theta_8,\theta_9]$&42.28729955&Active width IV&$t[A_y+BA_x+k(b-a)]$&\eqindex{11/8b}\\
10&$(\theta_9,\pi/3]$&60&Zigzag $C_3$&$3t/\sqrt{1+9t^2}$&\eqindex{Z/Z}\\
11&$(\pi/3,\theta_{11}]$&60.53419017&Zigzag $C_+$&$3tH/(2\sqrt{1+9t^2})$&\eqindex{W1/Z}\\
12&$(\theta_{11},\theta_{12}]$&67.88098045&Four links $W_4$&$tH\sqrt{1+G^2}/(2\sigma)$&\eqindex{W1/W}\\
13&$(\theta_{12},\theta_{13}]$&73.65633918&Five links $W_A$&$tH(C+GS)/(2\sigma)$&\eqindex{W1/W}\\
14&$(\theta_{13},\theta_{14}]$&74.50738148&Five links $W_B$&$H[1-4q(C-x)/(t+q)]/2$&\eqindex{W1/W}\\
15&$(\theta_{14},\theta_{15}]$&75.57713037&Steep zigzag $Z$&$3t/\sqrt{D_z}$&\eqindex{11/Z}\\
16&$(\theta_{15},\theta_{16}]$&75.81104253&Free $U_0$&$t[2\sin(3\epsilon-\pi/6)+\pi/3-4\epsilon]$&\eqindex{S1/S}\\
17&$(\theta_{16},\theta_{17}]$&78.80728882&Constrained $U_1$&$2[R(q+b-a)+h_*+D]$&\eqindex{S1/S}\\
18&$(\theta_{17},4\pi/9)$&80&Pointed $V$&$2[R(q+b-a)+h_*]$&\eqindex{S1/S}\\
18a&$\{4\pi/9\}$&80&Two equal links&$2$&\eqindex{S1/S1}\\
19&$(4\pi/9,\theta_{19}]$&82.41791370&Fixed pair&$2[m+h_*+\rho Q/\mu+c(w-u)]_{W=1}$&\eqindex{S1/P}\\
20&$(\theta_{19},\pi/2)$&90&Free pair&$2[m+h_*+\rho Q/\mu+c(w-u)]_{W=W_*}$&\eqindex{E/P}\\\hline
\end{tabular}
\end{table}

The subdivision in Table 1 is not merely a numerical classification of path shapes. Each interval corresponds to a specified construction attaining the unrestricted minimum over all rectifiable escape paths, with the common endpoint values determined by the corresponding exact selectors.

Read 4b and 4c alternately for increasing $N$ up to $F_*$. Beyond $S_*$ there is no first finite interval. Read 4h and 4i for decreasing $N$, then 4j. Thus $32.40\dd$ has ten arcs on $B_1^+$, and $32.45\dd$ has eight on $A_1^+$. The change of comparison at $t=2.64$ does not change row~13.

\begin{table}[H]
\centering\footnotesize
\setlength{\tabcolsep}{2.12pt}
\renewcommand{\arraystretch}{1.24}
\caption{Junctions in increasing order. Each row gives the exact angle $\omega=\arctan t$ selected by its condition and the exact pair $[E]_\omega=(E,t/(4E^2))$ from (T). The last column indexes the equation for exact  angle selector and length in that order. Numerical columns are rounded. At $C_N^\pm$ a central gap closes. At $R_N^\pm$ the terminal changes type. Some of the Junctions results are shown in Figure 8.}\label{tab:ends}
\begin{tabular}{@{}clcrrrrc@{}}\hline
$\omega$&Exact selector&$E$&$\omega$ (degrees)&$t$&$L$&$\Area$&Eq.\ $\alpha/L$\\\hline
$\theta_0$&$\alpha=0$&$0$&0&0&0&$\infty$&\eqindex{E/E}\\
$\theta_{1}$&$t=t_c$&$E_{1}$&27.55533014844&0.521795055&0.5944006559&0.3692167605&\eqindex{5b/5}\\
$\theta_{2}$&$\cos2\alpha=2\sin(\alpha/2)$&$E_{2}$&29.62456746294&0.568646361&0.6468803938&0.3397303104&\eqindex{5b/5}\\
$\theta_{3}$&$t=t_4$&$E_{3}$&30.72938674398&0.594450476&0.6746510050&0.3265106448&\eqindex{5b/5}\\
$C_{0}^-$&$F(t,0)=0$&$E_{4a}$&30.98673819553&0.600545635&0.6806554381&0.3240644461&\eqindex{5c/5a}\\
$R_{1}^-$&$A_{1}^-,\ \xi=1$&$\mathcal J_{A_{1}^-}$&31.02437856672&0.601439868&0.6815293973&0.3237151572&\eqindex{C5b/C2}\\
$C_{1}^-$&$B_{1}^-,\ \xi=0$&$\mathcal J_{B_{1}^-}$&31.04202681308&0.601859386&0.6819386907&0.3235522196&\eqindex{C5b/C2}\\
$R_{2}^-$&$A_{2}^-,\ \xi=1$&$\mathcal J_{A_{2}^-}$&31.04584179046&0.601950093&0.6820271316&0.3235170628&\eqindex{C5b/C2}\\
$C_{2}^-$&$B_{2}^-,\ \xi=0$&$\mathcal J_{B_{2}^-}$&31.04773113789&0.601995017&0.6820709268&0.3234996602&\eqindex{C5b/C2}\\
$R_{3}^-$&$A_{3}^-,\ \xi=1$&$\mathcal J_{A_{3}^-}$&31.04815127036&0.602005007&0.6820806651&0.3234957912&\eqindex{C5b/C2}\\
$C_{3}^-$&$B_{3}^-,\ \xi=0$&$\mathcal J_{B_{3}^-}$&31.04836079256&0.602009989&0.6820855215&0.3234938618&\eqindex{C5b/C2}\\
$R_{4}^-$&$A_{4}^-,\ \xi=1$&$\mathcal J_{A_{4}^-}$&31.04840752044&0.602011101&0.6820866046&0.3234934315&\eqindex{C5b/C2}\\
$C_{4}^-$&$B_{4}^-,\ \xi=0$&$\mathcal J_{B_{4}^-}$&31.04843084220&0.602011655&0.6820871452&0.3234932168&\eqindex{C5b/C2}\\
$R_{5}^-$&$A_{5}^-,\ \xi=1$&$\mathcal J_{A_{5}^-}$&31.04843604512&0.602011779&0.6820872658&0.3234931689&\eqindex{C5b/C2}\\
$C_{5}^-$&$B_{5}^-,\ \xi=0$&$\mathcal J_{B_{5}^-}$&31.04843864212&0.602011841&0.6820873260&0.3234931450&\eqindex{C5b/C2}\\
\multicolumn{8}{c}{$R_N^-,C_N^-\ (N\ge6)$ increasing, $R_N^-=A_N^-(1)$ and $C_N^-=B_N^-(0)$, (C5b/C2)}\\
$F_*$&$\delta=0\ \text{on }\mathcal L$&$E_{4d}$&31.04843961956&0.602011864&0.6820873486&0.3234931360&\eqindex{C8/A6}\\
$M_*$&$q=0$ on $\mathcal L$&$E_{4e}$&31.75695091608&0.618986562&0.6983459343&0.3173072618&\eqindex{C8/C8a}\\
$X_*$&$\sigma=0\ \text{on }\mathcal R$&$E_{4f}$&32.35631316231&0.633550253&0.7119388634&0.3124896774&\eqindex{C8/A6}\\
$S_*$&$\delta=0\ \text{on }\mathcal S$&$E_{4g}$&32.37689501299&0.634053775&0.7124015717&0.3123319148&\eqindex{C8/A6}\\
\multicolumn{8}{c}{$C_N^+,R_N^+\ (N\ge6)$ decreasing, $C_N^+=B_N^+(0)$ and $R_N^+=A_N^+(1)$, (C5b/C2)}\\
$C_{5}^+$&$B_{5}^+,\ \xi=0$&$\mathcal J_{B_{5}^+}$&32.37689671954&0.634053817&0.7124016100&0.3123319017&\eqindex{C5b/C2}\\
$R_{5}^+$&$A_{5}^+,\ \xi=1$&$\mathcal J_{A_{5}^+}$&32.37690121054&0.634053927&0.7124017110&0.3123318673&\eqindex{C5b/C2}\\
$C_{4}^+$&$B_{4}^+,\ \xi=0$&$\mathcal J_{B_{4}^+}$&32.37691028096&0.634054149&0.7124019148&0.3123317979&\eqindex{C5b/C2}\\
$R_{4}^+$&$A_{4}^+,\ \xi=1$&$\mathcal J_{A_{4}^+}$&32.37695046081&0.634055132&0.7124028179&0.3123314903&\eqindex{C5b/C2}\\
$C_{3}^+$&$B_{3}^+,\ \xi=0$&$\mathcal J_{B_{3}^+}$&32.37703161296&0.634057118&0.7124046419&0.3123308692&\eqindex{C5b/C2}\\
$R_{3}^+$&$A_{3}^+,\ \xi=1$&$\mathcal J_{A_{3}^+}$&32.37739112167&0.634065915&0.7124127222&0.3123281176&\eqindex{C5b/C2}\\
$C_{2}^+$&$B_{2}^+,\ \xi=0$&$\mathcal J_{B_{2}^+}$&32.37811735057&0.634083686&0.7124290446&0.3123225596&\eqindex{C5b/C2}\\
$R_{2}^+$&$A_{2}^+,\ \xi=1$&$\mathcal J_{A_{2}^+}$&32.38133641455&0.634162461&0.7125013917&0.3122979300&\eqindex{C5b/C2}\\
$C_{1}^+$&$B_{1}^+,\ \xi=0$&$\mathcal J_{B_{1}^+}$&32.38784863303&0.634321842&0.7126477348&0.3122481376&\eqindex{C5b/C2}\\
$R_{1}^+$&$A_{1}^+,\ \xi=1$&$\mathcal J_{A_{1}^+}$&32.41686135141&0.635032182&0.7132994479&0.3120268507&\eqindex{C5b/C2}\\
$C_{0}^+$&$B_{0}^+,\ \xi=0$&$\mathcal J_{B_{0}^+}$&32.47629404608&0.636488744&0.7146330897&0.3115763559&\eqindex{C5b/C2}\\\hline
\end{tabular}
\end{table}

The selectors $A_N^\pm(\xi),B_N^\pm(\xi)$ give the angle at parameter $\xi$ for every $N$. Appendix~\ref{app:distances} gives the distances to the two limits. The next junction is $\theta_4=R_0^+$.

\begin{table}[H]
\centering\footnotesize
\setlength{\tabcolsep}{2.12pt}
\renewcommand{\arraystretch}{1.24}
\ContinuedFloat
\caption{Junctions continued. The same pair $[E]_\omega$ gives the exact unit-base length and unit-worm area. The last column again indexes the angle and length exact equations. The strip limit $E_\infty$ is given by (E). Some of the Junctions results are shown in Figure 8.}
\begin{tabular}{@{}clcrrrrc@{}}\hline
$\omega$&Exact selector&$E$&$\omega$ (degrees)&$t$&$L$&$\Area$&Eq.\ $\alpha/L$\\\hline
$\theta_{4}$&$\chi=0\ \text{in (7)}$&$E_5$&32.75484314125&0.643341122&0.7208621792&0.3095115355&\eqindex{7a/7a}\\
$\theta_{5}$&$q=0\ \text{in (7)}$&$E_{5}$&33.37661225678&0.658793000&0.7345827907&0.3052161326&\eqindex{7a/7a}\\
$\theta_{6}$&$\Delta(b)=0\ \text{on I}$&$E_{6}$&38.08341574766&0.783632857&0.8397089840&0.2778401767&\eqindex{8a/8b}\\
$\theta_{7}$&$m=a\ \text{on II}$&$E_{7}$&39.43516360729&0.822437585&0.8710637704&0.2709836301&\eqindex{8a/8b}\\
$\theta_{8}$&$B=t/(1+H)\ \text{on III}$&$E_{8}$&41.75282987964&0.892622865&0.9262140774&0.2601268972&\eqindex{8a/8b}\\
$\theta_{9}$&$t=t_-\ \text{in (11)}$&$E_{9}$&42.28729954730&0.909524873&0.9389293970&0.2579221947&\eqindex{11/12}\\
$\theta_{10}$&$\alpha=\pi/3$&$3\sqrt{3/28}$&60.00000000000&1.732050808&0.9819805061&0.4490502094&\eqindex{Z/Z}\\
$\theta_{11}$&$C_+=W_4$&$E_{11}$&60.53419016844&1.769957555&0.9988983628&0.4434659276&\eqindex{W1/Z}\\
$\theta_{12}$&$GC=S\ \text{on }W_A$&$E_{12}$&67.88098044694&2.460359718&1.3068947183&0.3601284328&\eqindex{W1/W}\\
$\theta_{13}$&$W_A=W_B$&$E_{13}$&73.65633917824&3.410084860&1.7527926243&0.2774879453&\eqindex{W1/W}\\
$\theta_{14}$&$W_B=Z$&$E_{14}$&74.50738148153&3.607688292&1.8437528490&0.2653161013&\eqindex{W1/W}\\
$\theta_{15}$&$t=t_z\ \text{in (11)}$&$E_{15}$&75.57713036892&3.888299001&1.9415223288&0.2578783503&\eqindex{11/12}\\
$\theta_{16}$&$W=1\ \text{on }U_0$&$E_{16}$&75.81104252723&3.955166724&1.9450692742&0.2613573133&\eqindex{S1/S}\\
$\theta_{17}$&$a=A\ \text{on }U_1$&$E_{17}$&78.80728882488&5.053743178&1.9835082366&0.3211331655&\eqindex{S1/S}\\
$\theta_{18}$&$\alpha=4\pi/9$&$2$&80.00000000000&5.671281820&2.0000000000&0.3544551137&\eqindex{S1/S1}\\
$\theta_{19}$&$\Psi(1)=0$&$E_{19}$&82.41791369543&7.512567689&2.0471334568&0.4481630989&\eqindex{S1/P}\\
$\theta_{20}$&$\alpha=\pi/2$&$E_\infty$&90&$\infty$&2.2782916414&$\infty$&\eqindex{E/E}\\\hline
\end{tabular}
\end{table}

Table 2 lists the junction angles separating the construction branches in Table 1, together with their exact defining conditions, slopes, common escape lengths, and corresponding covering areas. The finite junctions are presented alongside the indexed contact-change sequences and their accumulation angles. At an ordinary junction, the adjacent length laws agree, while the defining selector identifies the geometric event responsible for the transition. Selected equal-length crossings between distinct optimal geometries are illustrated in Figure 8.

The exact definitions in Table~\ref{tab:ends} use isolated roots. In particular $t_4$ denotes the last slope of row 3, whereas $\theta_4$ denotes the last angle of row 4j. They are different quantities. The four displayed angles separating infinite branches use (C8). For an indexed junction use the indicated sign, terminal and parameter in (C3)--(C7), and take the arctangent of the selected slope. The corresponding $E_j$ always uses that same root. Formula (A4) gives quantitative separation of the infinitely many further junctions. Section~\ref{sec:exact} specifies the polynomials for the other changes.

The proof proceeds from support and visit order to the measure comparison. We then construct the contacts that give equality. The geometry at higher angles requires additional comparisons of orders, given in Appendices~\ref{app:w} and~\ref{app:late}.

\subsection{Translation, support and visit order}
\label{sec:reduction}Write $e(u)=d(u)=(\cos u,\sin u)$, $n(u)=(-\sin u,\cos u)$, and $\rot_u$ for positive rotation. For the compact convex hull $K$ of the path write $h(v)=\max_{X\in K}v\cdot X$ on vectors and $h(u)=h(n(u))$ on angles. Put $J=1+t^2$, $r=\sqrt J/2$, $p=\pi-\alpha$. Height-one coordinates are converted to base-one coordinates by multiplying by $t/2$.

\begin{lemma}\label{lem:test}
A path expressed in height-one coordinates escapes if and only if at every heading
\begin{equation}
             h(u)+r[h(u+p)+h(u-p)]\ \ge\ 1.
\end{equation}
\end{lemma}
\begin{proof}
Fix the orientation in unit-base coordinates and let $h_0=\max(-y)$ and $h_\pm=\max(\pm tx+y)$ on the path. Translating by $(X,Y)$ places it in the interior just if $Y>h_0$ and $\pm tX+Y+h_\pm<t/2$. Equalize the last two left sides by choosing $X=(h_--h_+)/(2t)$. A translation exists just if $2h_0+h_++h_-<t$. Normalize the normals, rotate, and change units. This proves (1), including the case of equality. The reflection of any placement is covered by the symmetry of the triangle.
\end{proof}

\begin{lemma}[Reduction to ordered support contacts]\label{lem:orders}
Fix a nondegenerate triangle and a proposed unit-base lower bound $B_0$. If an escaping rectifiable path has length below $B_0$, so does an open polygonal visit to the vertices of a strictly convex polygon with the following properties.
\begin{enumerate}[label=\textup{(\roman*)},leftmargin=2em,itemsep=2pt]
\item Every chronological prefix and every suffix of the vertices is a circular interval in their boundary order. A horizontal bottom edge has ends $F,T$, from left to right, visited in that order with a top visit strictly between.
\item The upper chain from $F$ to $T$ has two cut edges of bearings $U,-V$, with $0<V\le U<\pi$. Put $w=\tan(U/2)$ and $z=\tan(V/2)$. The part strictly before $F$ is a left boundary block and the part strictly after $T$ is a right boundary block. Between $F$ and $T$ the intermediate vertices occur in upper-chain order. Empty exterior visits are allowed.
\item Any finite list of required support observations can be labelled in a single chronology. In decreasing bearing from $\pi$ to $-\pi$, the marks strictly above $U$ are before $F$, those strictly between $U$ and $-V$ occur in decreasing order between $F,T$, and those strictly below $-V$ are after $T$. The exterior and central copies of each cut normal lie on opposite sides of the corresponding bottom visit in time. They have the same support value. Each prefix of the expanded chronology is a cyclic interval of the expanded ranks, as is each suffix. A prefix confined to the left exterior or a suffix confined to the right exterior is a linear interval in that group.
\end{enumerate}
Here and below the observations at the bottom bearing are the distinguished marks $F,T$. Marks at a common point can be separated by zero lengths. Finite subdivisions of slope and cut space may be checked on their open cells, with the one-sided convention proved below.
\end{lemma}

\begin{proof}
First dilate the path by a factor slightly above one. Its length remains below $B_0$ and (1) has uniform positive slack. The support error under Hausdorff perturbation of size $\delta$ is at most $\delta$ for each unit normal. A sufficiently fine inscribed polygon therefore retains the slack. Keep its extreme vertices in order of first visit and shortcut all intervening portions. The hull and its supports are unchanged. A segment hull can first be replaced by a thin rectangle, visiting its two short sides and one long side. The excess length tends to zero.

Perturb the vertices slightly in convex position, keeping a strict saving in the retained order and strict slack. Choose a shortest open order of the perturbed vertices. In particular perturbation precedes the final choice of order. We can exclude parallel distinct edges and any finite list of accidental equalities between relative edge bearings. Indeed the supporting lines of the edges of a strictly convex polygon may be rotated independently by sufficiently small amounts without changing their incidence. The strict inequalities survive uniformly. The cut edges themselves will require two observations, even in generic position.

A crossing of nonadjacent links can be removed by reversing the intervening subpath, with strict shortening by the triangle inequality. If a prefix were disconnected on the boundary, two of its vertices and two complementary vertices would alternate. The prefix and suffix subpaths joining the respective pairs would intersect in the closed polygon, by separation of alternating boundary points. This contradicts noncrossing. The complement of a proper circular interval is a circular interval.

For a unit normal $v$, let $I(v)$ be the closed interval of visit indices from the first to the last vertex of its supporting face. If $I(v)$ and $I(-v)$ were always disjoint, their order would be locally constant. Indeed nearby maximizing vertices belong to the old face. A half-turn interchanges the intervals, which is impossible. At an intersection one face is a vertex, since no two edges are parallel. The two faces are disjoint, so the other is an edge whose visits strictly bracket that vertex. Rotate this edge to the bottom and reflect horizontally if necessary to put its earlier end on the left.

Index the upper boundary $X_0=F,X_1,\ldots,X_n=T$ from left to right along the chain. Just before $F$ the visited set is $X_1,\ldots,X_i$ for some $i\ge0$. It must adjoin $F$ on this side since $T$ is still unvisited. After $F$ the only other available end of the growing interval is $T$. Until $T$ is taken the visits must therefore be $X_{i+1},\ldots,X_j$, with $j>i$ because the top vertex lies there. The remaining set is $X_{j+1},\ldots,X_{n-1}$. Take as cuts the edges $X_iX_{i+1}$ and $X_jX_{j+1}$. This includes $i=0$ and $j=n-1$. The edge bearings strictly decrease along the chain and bracket the top, giving $U>0$ and $-V<0$. If $U<V$, reverse the entire traversal and reflect the horizontal coordinate. This interchanges the two blocks and cuts and sends a prefix to a reflected suffix. Relabel once in this frame before assigning forces. A mirrored field uses this same involution on the whole list. The parameter swap is $(z,w)\mapsto(w,z)$ and vector loads are reflected too. For a balanced list the new partial sum is the negative reflection of the complementary old partial sum. Its norm is unchanged.

To expand the ranks, place a mark at a vertex for each normal in its normal cone, ordered spatially by bearing. At an edge normal choose either incident vertex when only the value is needed. For a two-ended observation put one copy at each end, adjacent in the cyclic list. All occurrences referring to a specified copy use that same point. At the bottom use the two ends $F,T$. In decreasing cyclic bearing order the bottom ranks are $T,F$. At the positive cut use $X_i$ for the exterior copy and $X_{i+1}$ for the central copy. At the negative cut use $X_j$ for the central copy and $X_{j+1}$ for the exterior copy. Thus, in the indexing of Appendix~C, the cut pairs are $(2,6)$ and $(7,13)$ and the bottom pair is $(5,8)$. Signed transfers are valid across the corresponding equal projections.

At each visit insert its block of marks starting at the end adjacent to the already visited ranks, extending the circular interval one mark at a time. The first block may start at either end, subject to the convention at $F$ below. If the last block has two adjacent visited ends, choose the end prescribed by the chronology. This puts the bottom copy last at $F$ and first at $T$. When $i=0$, begin the marks at $F$ on the upper-chain side and finish with the bottom copy. When $j=n-1$, begin at $T$ with its bottom copy and continue onto its upper-chain side. In these cases the respective exterior observations have zero travel. Intermediate blocks are read in decreasing bearing. Construct this order first with all vertices present, using dummy marks on unobserved vertices. Deleting dummy or unused marks restricts circular intervals to circular intervals. Within one exterior the other route around the circle would include the absent middle marks. Hence the stated linear-interval property holds. These conventions cover different normals at one vertex as well as a single normal at different vertices. They do not require a simultaneous choice of distinct support points.

Finally, the slope may first be taken in an open subdivision interval. There are only finitely many edge triples that could become the bottom and the two distinct cuts. Independent changes of their relative bearings avoid every prescribed cut endpoint and diagonal, for all triples at once, including after the interchange. A strict counterexample at an exceptional slope would persist for nearby slopes by the strict slack in (1) and continuity of the target bound. For the value function continuity follows from (N). For the proposed expressions it follows from matching endpoint values, including the tail bound of Appendix~A at accumulations. Equivalently, take a sequence of generic ordered polygons, fixing the discrete order and cell along a subsequence when the number of vertices is fixed. Keep its one-sided ranks when positions coalesce. Only a continuous, weak lower bound is needed in the limit. We never combine a precedence relation from one side of a wall with a force from the other. This also deals with $z=0$, $z=w$, and an infinite half-angle coordinate when these occur as limits.
\end{proof}

An optimum exists. After anchoring the initial point, a minimizing sequence with uniformly bounded length can be parametrized on $[0,1]$ with uniformly bounded speed. Uniform compactness, continuity of (1) and lower semicontinuity of length give an escaping limit of the required length.

\subsubsection{A second exact characterization by finite optimization}
\label{sec:radial}
The following construction gives an independent check on the unrestricted value. It uses times as variables, so a permutation of the contacts requires no change in the constraints. We work in unit-base coordinates and identify the plane with $\mathbb C$. A heading is a complex number $u$ of modulus one. For a triple $p=(a,b,c)$ of points put
\[
 H_u(p)=-2\Im(ua)+t\Re(ub)+\Im(ub)-t\Re(uc)+\Im(uc).
 \tag{R1}
\]
In this subsection $H$ carries a direction subscript and $t$ is fixed. The translation calculation in Lemma~\ref{lem:test} shows that a continuous curve escapes exactly when, for every $u$, some triple of its points has $H_u(p)\ge t$. The three maxima exist by compactness. Rotations and translations suffice since $z\mapsto-\bar z$ preserves the triangle.

There is a useful exact test for a proposed lower bound $B$. Let $P$ be a nonempty finite list of distinct points, and let $c(P)$ be the sum of the distances between successive entries, with no return edge. Call $P$ strict if for each unit $u$ some triple from $P$ has $H_u>t$. A vertex is exposed if a linear functional has a strict maximum there. Then
\[
 \begin{aligned}
 B\le L(t)\quad\Longleftrightarrow\quad
 &B\le c(P)\ \text{for every strict list of exposed vertices}\\[-2pt]
 &\text{in a shortest permutation of its own vertex set}.
 \end{aligned}\tag{R1a}
\]
In particular one must allow ties between different shortest permutations.

For the nontrivial implication by contraposition, dilate any counterexample slightly, retaining a strict saving. Each witness triple works on an open set of headings. A finite subcover of the unit circle gives finitely many visits. Read them chronologically and join by chords. Their cost is at most the length of the dilated path, by the definition of variation. Delete repetitions and choose, among strict lists still below $B$, one of minimum cardinality. If a point is unexposed, each of the three linear functionals in (R1) can replace it by another vertex without decreasing that term. Replacements may differ between terms and headings. Deleting the point would preserve strictness and could only shorten the route, a contradiction. A shortest permutation preserves strictness. Conversely, the polyline of any such list escapes by (R1). This proves (R1a).

There is an equivalent version of (R1a) that needs no generic-position convention. Require at least three vertices, retain a distinguished bottom pair $F,T$ with an intervening top visit, and retain the two cuts described below. These requirements suffice at every positive slope.

To see why small sets can be omitted, write $K=\max(1,\sqrt{1+t^2}/2)$. A strict list of at most two points has cost greater than $K$. A singleton fails (R1). For a segment, rotate it first to the horizontal, then parallel to $(1,t)$. In the first position the largest score is $t$ times the length. In the second, $y-tx$ is constant and the largest score is twice the vertical span. The two strict inequalities give the claim. Moreover $L(t)<K$. For $t\ge1$ the four points constructed on page~\pageref{page:c3} give $L(t)\le K\,3t/\sqrt{1+9t^2}<K$. For $t\le1$ inclusion gives $L(t)\le L(1)\le3/\sqrt{10}<1$. Thus any strict saving below $B$ can first be obtained below $\min(B,K)$.

For a continuous path on a compact time interval, the headings admitting a height minimum at or before a height maximum form a closed set. Indeed the two ordered times have a converging subsequence, and each of the height inequalities passes to the limit. The same proof works for a finite ordered set of visits. Interchanging minimum and maximum gives a second closed set. These sets cover the circle and a half-turn exchanges them. Connectedness gives a common heading. Of the two ordered pairs there, one extremum is bracketed by visits to the other, as is seen by comparing their first times. Change the sign of the height if necessary. This gives bottom, top, bottom in that order. For three or more distinct exposed vertices the height range is positive and the time inequalities are strict. Reflect the horizontal coordinate if necessary to put $F$ to the left of $T$. This argument allows parallel faces.

Here is a construction of the boundary ranks from the vertices alone. Write $[abc]$ for twice the signed area, positive clockwise in this frame. Put $F$ first and order the other vertices by $x\prec y$ when $[Fxy]>0$. Exposure excludes collinear triples. For any linear functional $w$, let $\Delta(x)=w(x)-w(F)$. Expansion gives
\[
 \Delta(y)[Fxz]=\Delta(x)[Fyz]+\Delta(z)[Fxy].
\]
If $x\prec y\prec z$, take $w$ exposing $F$ to get $[Fxz]>0$. Taking $w$ exposing $y$ instead gives $[Fxz]<[Fxy]+[Fyz]$, hence $[xyz]>0$. Counting predecessors now assigns consecutive ranks $0,\ldots,n$, with $T$ last. Alternating chords are the diagonals of a strictly convex quadrilateral. The sum of their lengths strictly exceeds either opposite-side sum, by splitting at the intersection and applying the triangle inequality. If a prefix and its complement alternate, a chord joining two complementary vertices separates two prefix vertices. Some consecutive prefix link changes sides. Its endpoints in turn separate the two complementary vertices, so a consecutive suffix link crosses that link. Reversing the intervening visits shortens the order. This proves the interval property, and hence the block description of Lemma~\ref{lem:orders}.

Let $X_k=(x_k,y_k)$ be the vertex of rank $k$, $m$ the chosen top rank, $i$ the greatest rank reached by the visit to $F$ and $j$ the greatest reached strictly before $T$. Thus $i<m\le j<n$. For a direction $(p,q)$ set
\[
 h_k=px_k+qy_k,\qquad d_a=h_{a+1}-h_a .
\]
If $p<0$, any maximizing rank lies in $[0,m]$. On that side $d_i<0$ places it at or before the visit to $F$ and $d_i>0$ strictly between $F,T$. For $p>0$ it lies in $[m,n]$, with $d_j>0$ placing it at or after $T$ and $d_j<0$ strictly between $F,T$. For either test a zero difference means that precisely the two incident vertices attain the maximum. Indeed the heights increase weakly to the top and decrease weakly afterwards. On each side the edge normals turn strictly through at most a half-circle. Equivalently, a supporting maximum on that side makes the successive differences strictly positive before it and strictly negative afterwards, with just the possible tie at the incident edge. This also follows by substituting $[X_aX_bX_c]>0$ for $a<b<c$ into the differences. The normal $(y_a-y_{a+1},x_{a+1}-x_a)$ supports both ends of edge $a$. At a cut the two ends lie on the indicated opposite sides of the time division, even for $i=0$ or $j=n-1$. All tests therefore refer to a single order. Adding forces at a common time before taking partial sums needs no choice of an order within the tie.

A timed observation is a pair $(s,z)\in[0,1]\times\mathbb C$. For a budget $B\ge0$ impose, simultaneously for all observations,
\[
 |z_i|\le B,\qquad |z_i-z_j|\le B|s_i-s_j|. \tag{R2}
\]
We may put the initial point of a given path at the origin because $H_u$ is translation invariant. For $B>0$ assign to each visit the preceding arclength divided by $B$. Any path of length at most $B$ then satisfies (R2). At zero budget all its points agree.

Conversely the distance inequalities in (R2) suffice to visit all the observations with length at most $B$, even for an infinite family. Equal times give equal positions. To insert one time $x$, its position must belong to the disks of centres $z_i$ and radii $B|s_i-x|$. For finitely many observations interpolate between the nearest times to the left and right, or continue constantly beyond the first and last times. The triangle inequality verifies all the other disks. For infinitely many observations the disks have the finite intersection property. Intersecting with one fixed disk gives compactness. Ordered by inclusion, the collections of consistent time-position pairs extending the given family have upper bounds on chains by union. A maximal extension therefore contains every time in $[0,1]$. The resulting $B$-Lipschitz curve has total variation at most $B$. The bound $|z_i|\le B$ is used for compactness of the input observations and need not be imposed on the extension.

For a finite set $S$ of headings choose one timed triple for each $u\in S$, subject to (R2) and $H_u(p)\ge t$. Write $G_t(S)$ for the minimum budget. Then
\[
 L(t)=\sup_{S\ {\rm finite}}G_t(S). \tag{R3}
\]
Indeed, the left side dominates every finite minimum. In the other direction fix a budget allowing every finite test and take the product of the compact sets $[0,1]\times\{|z|\le B\}$ over all headings and all three indices. Every finite set of constraints can be met by solving the test on its finite set of headings. All constraints are closed, so the product contains a common solution. The extension just proved gives an escaping path. This also proves attainment at the supremum. In particular every strictly insufficient budget fails on some finite set of headings.

We now obtain a quadratic error bound. For each $v\in S$ choose two timed triples $p_v,q_v$ and $k_v\in[0,1]$. Require that the triples agree as timed observations in at least two corresponding positions, so there are at most four visits per heading. Drop the subscript $v$ on the triples and the weight in the next display. In addition to (R2), require
\[
 \begin{aligned}
 kH_v(p)+(1-k)H_v(q)&\ge t,\\
 kH_{iv}(p)+(1-k)H_{iv}(q)&=0 .
 \end{aligned}\tag{R4}
\]
Here a triple inside $H$ denotes its three positions. Let $D_t(S)$ be the minimum of $B$ in this system. The equalities of positions and times form a finite union of closed conditions. Squaring the two sides in (R2) gives polynomial inequalities. A straight path of length $1+t$ escapes since any two points in the triangle have separation less than $1+t$. The argument below supplies feasible data from this path. The constraints on a bounded budget interval are compact, proving existence of the minimum.

\begin{radialtheorem}
Let $t>0$. If every unit $u$ has a $v\in S$ with $\Re(u\bar v)\ge c>0$, then
\[
                  cL(t)\le D_t(S)\le L(t). \tag{R5}
\]
For $N\ge3$ equally spaced headings one may take $c=\cos(\pi/N)$. For the rational directions
\[
 S_n=\left\{\pm\frac{1-s^2+2is}{1+s^2}\ :\
       s=\frac j{n+1}-1,\quad 0\le j\le 2(n+1),\quad j\in\mathbb Z\right\}
\]
put $m=n+1$, $C_n=1+m^{-2}$, $c_n=C_n^{-1/2}$ and
\[
 d_n(t)=D_t(S_n),\qquad Y_n(t)=\frac{t}{4d_n(t)^2}.
\]
For every integer $n\ge0$ the best angular covering constant of $S_n$ is $c_n$, and
\[
 \begin{aligned}
 d_n(t)&\le L(t)\le\sqrt{C_n}\,d_n(t),\\
 Y_n(t)/C_n&\le\Area(t)\le Y_n(t).
 \end{aligned}\tag{R6}
\]
Thus $L(t)=\lim_n d_n(t)$. A proposed length $a$ is exact if and only if
$d_n(t)\le a$ and $c_na\le d_n(t)$ for every $n\ge0$.
\end{radialtheorem}

\begin{proof}
Take any escaping path. For fixed $v$ put $A=H_v$ and $C=H_{iv}$ on the compact space of triples of visit parameters. For every real $r$, the heading $(1+ir)v/|1+ir|$ gives some triple satisfying
\[
                  A+rC\ge t\sqrt{1+r^2}\ge t .
\]
The sets of $r$ for which $A+rC\ge t$ has a witness with $C\le0$ and with $C\ge0$, respectively, are both closed by compactness of the triples. Both are nonempty, by using the headings $\pm iv$ and taking $r$ sufficiently large in absolute value with the appropriate sign. Their union is the real line. Connectedness gives a common $r$ and two witnesses with opposite weak signs.

For this $r$, $A+rC$ is a sum of three functions, one for each visit. Choose in each position the better of the two available arguments. From either witness change one argument at a time to reach this common triple. Neither route decreases the sum. Follow the first route and the reverse of the second. At two consecutive triples the sign of $C$ straddles zero, allowing a zero at either end. These triples share two visits. Take the convex combination cancelling $C$. Its value of $A$ is at least $t$. This proves (R4), and the path supplies all times in (R2). Thus $D_t(S)\le L(t)$.

In the converse direction interpolate all observations of a minimizing system. For $u\bar v=a+ib$, one has $H_u=aH_v+bH_{iv}$. The combination in (R4) has $H_u$ at least $ct$, so one of the two triples does too. Dilating the entire path by $1/c$ gives escape in every direction. This proves (R5).

For equally spaced headings the nearest angular distance is at most $\pi/N$. For the rational grid, the argument of the displayed fraction is $2\arctan s$. The derivative $2/(1+s^2)$ is even and decreases on $[0,1]$. The grid contains $0$ and both endpoints. The two semicircles therefore meet without a gap, and a largest gap is the one from $s=0$ to $s=1/m$. Its angular width is $2\arctan(1/m)$. Every direction is within half this width of a node. The midpoint direction $(1+i/m)/\sqrt{C_n}$ attains this distance. Its scalar product with the nearest node is $c_n$. This proves sharpness for the angular test. Substitution in (R5) and (T) gives (R6), including positivity of $d_n(t)$. The two length bounds have a common limit, which proves the last assertion.
\end{proof}

The distinction between a feasible input and a global minimum is important here. A single feasible input with budget $B$ gives $L(t)\le B/c_n$. In fact
\[
 \begin{aligned}
 L(t)<a\quad\Longleftrightarrow\quad&
 \text{for some $n$, (R2), (R4) on $S_n$ admit}\\
 &\text{a budget $B<c_na$.}
 \end{aligned}\tag{R7}
\]
If $L(t)<a$, take $n$ so large that $L(t)<c_na$ and use the minimizing data for $d_n(t)$. The converse follows by the dilation in the proof. Consequently an escaping candidate of length $a$ is optimal precisely when every feasible budget at every level is at least $c_na$. Its competitors may revisit points in any order. Checking finitely many levels alone does not establish equality.

\begin{gridcor}
For $s,t>0$ one has
\[
 \Area(s)<\Area(t)
 \quad\Longleftrightarrow\quad
 C_nY_n(s)<Y_n(t)\quad\text{for some }n.                    \tag{R8}
\]
Let $A_*=\min_{t>0}\Area(t)$ and put
\[
 q_n=\inf_{s>0}Y_n(s),\qquad
 V_n=\min_{j\in\{1,\ldots,11m^2\}}Y_n\!\left(\frac{j}{2m^2}\right),
 \quad m=n+1 .
\]
Then
\[
 A_*\le q_n\le C_n A_*,\qquad
 A_*\le V_n\le C_n^2 A_*.                                  \tag{R9}
\]
The entire set of minimizing slopes is
\[
 \bigcap_{n\ge0}\{t>0:Y_n(t)\le C_n q_n\}
 =
 \bigcap_{n\ge0}\{t>0:Y_n(t)\le C_n V_n\}.                   \tag{R10}
\]
\end{gridcor}
\begin{proof}
By (R6), the strict finite inequality in (R8) implies the strict area inequality. Conversely $Y_n(s)\to\Area(s)$, $Y_n(t)\to\Area(t)$ and $C_n\to1$, so any strict gap is eventually detected.

The estimate (N) implies continuity. Writing $D_\infty$ for the width-one strip value, rotation and rescaling of a strip trial give $L(t)\le D_\infty\min(1,t/2)$. Hence the area tends to infinity at both ends. A minimizer $t_*$ therefore exists. Taking the infimum in (R6), or evaluating at $t_*$, gives the claims about $q_n$. To restrict to rational slopes we use only the coarse exclusion (M0) proved below, which uses a strip trial, the three-link comparison and the value at a single slope. It gives $1/2<t_*<11/2$. Take $j=\lfloor2m^2t_*\rfloor+1$ and $r=j/(2m^2)$. Then $1\le j\le11m^2$ and
\[
 t_*\le r\le t_*+\frac1{2m^2}\le C_nt_*,
 \qquad
 \Area(r)\le\frac r{t_*}\Area(t_*),
\]
where the last inequality follows from $L(r)\ge L(t_*)$. Hence
$A_*\le V_n\le Y_n(r)\le C_n^2A_*$. Finally every minimizer belongs to both intersections by (R6). Membership in either intersection implies $\Area(t)\le C_n^3 A_*$ for every $n$, hence equality in the limit.
\end{proof}

At each fixed $n$ the constraints on real and imaginary parts, times, weights and budgets are polynomial inequalities and equalities with rational coefficients when $t$ is rational. One can express minimality by feasibility and exclusion of a smaller feasible budget. Quantifier elimination over the reals \cite{BPR} therefore defines the graph of $Y_n$ by a finite Boolean combination of polynomial signs over $\mathbb Q$. The greatest-lower-bound condition likewise defines $q_n$. In particular $q_n$ and $V_n$ are real algebraic. For $V_n$ the list of slopes is explicit, so no search over a real slope parameter is required. These statements concern the finite problems. The limits need not be algebraic.

\begin{shapecor}
Fix $t>0$. Put $b_n=d_n(t)/c_n$, $m=n+1$, $s_i=i/m$ for $0\le i\le m$, and $\Lambda_t=4+2t$. For an array $p_0,\ldots,p_m$ of complex numbers impose the finite conditions
\[
 \begin{aligned}
 |p_i-p_j|&\le b_n|s_i-s_j|\qquad(0\le i,j\le m),\\
 \max_{0\le i,j,k\le m} H_v(p_i,p_j,p_k)
   &\ge t-\Lambda_t b_n/m\qquad(v\in S_n).
 \end{aligned}                                                \tag{R11}
\]
A continuous $f:[0,1]\to\mathbb C$ is an $L(t)$-Lipschitz minimizing escape if and only if its samples $p_i=f(s_i)$ satisfy (R11) for every $n\ge0$.

For any rectifiable escape $g$ of length $\ell$, let $a_g(x)$ be the length traversed through time $x$, divided by $\ell$. Then $g$ is optimal if and only if
\[
     g=f\circ a_g\quad\text{for a continuous $f$ passing (R11) at every level}.
                                                               \tag{R12}
\]
\end{shapecor}
\begin{proof}
Changing each of the three positions by at most $\delta$ changes $H_v$ by at most $\Lambda_t\delta$, by (R1). If $f$ is an $L(t)$-Lipschitz escape, use the three witnesses for $v$ and round their times down to the grid. Each moves by at most $L(t)/m\le b_n/m$, proving both conditions. Indices need not be distinct or ordered.

Conversely $b_n\to L(t)$ by (R6). Approximate any two times by their lower grid points and pass to the limit in the first condition. This proves the Lipschitz bound. Fix an arbitrary heading $u$, choose $v_n\in S_n$ tending to $u$, and take a maximizing triple in the second condition. Some subsequence of its three times converges in $[0,1]^3$. Continuity gives $H_u\ge t$ at the limiting triple. Thus $f$ escapes and has length at most $L(t)$, which forces equality.

For (R12), $a_g$ is continuous, nondecreasing and onto. If two parameter values give the same $a_g$, the intervening variation vanishes. Assigning $f(a_g(x))=g(x)$ is therefore unambiguous and gives an $\ell$-Lipschitz curve with the same trace. When $\ell=L(t)$ the first part applies. Conversely any ordered partition for $g$ maps to a weakly ordered partition for $f$. Hence $\ell\le\ell(f)=L(t)$.
\end{proof}

There is also a construction by finite sets of constraints. Let $\mathcal P_n$ consist of the linear interpolants of all the arrays in (R11) with $p_0=0$. Let $\mathcal K$ be the set of all anchored $L(t)$-Lipschitz escapes. These nonempty compact sets of continuous functions satisfy
\[
               d_{\rm H}(\mathcal P_n,\mathcal K)\longrightarrow0,     \tag{R13}
\]
where the Hausdorff distance uses the uniform norm. Indeed every $f\in\mathcal K$ gives an interpolant in $\mathcal P_n$ with error at most $L(t)/(2m)$. At fraction $\lambda$ of one time interval the error is at most $2\lambda(1-\lambda)L(t)/m$. Conversely the interpolants have Lipschitz constants at most $b_n$ and a common initial point. Every sequence with levels tending to infinity has a uniformly convergent subsequence by Arzel\`a--Ascoli. The preceding argument with the three times, now using uniform convergence, puts its limit in $\mathcal K$. This proves the other directed distance tends to zero by contradiction. Compactness of $\mathcal K$ follows in the same way, and compactness at fixed $n$ follows from the closed bounded constraints on the array.

The interpolants at a finite level need not escape. The limit in (R13) recovers all minimizing traces up to translation and parametrization, without any bound on their numbers of straight or curved pieces.

The branch comparisons below provide a separate argument for the formulas in Table~\ref{tab:law}.

An equivalent limit using ordered vertices.
For comparison we record a second choice of variables. In unit-base coordinates set \(A_1=2I,\ A_2=-I+tR,\ A_3=-I-tR\), with \(R\) a quarter turn. Write \(K\) for the hull of the path. Equation (1) is exactly \(t\overline{\mathbb D}\subseteq\sum_k A_kK\) by comparison of support functions.

For \(N\ge3\) put \(v_j=e(2\pi j/N),\ 0\le j<N\). Define the following polynomial optimization, with ordered points \(X_i\) and nonnegative weights,
\[
\begin{aligned}
 \widetilde D_N&=\min \sum_{i=1}^{4N-1}|X_{i+1}-X_i|,\quad X_1=0,\\
 &\sum_{i=1}^{4N}p_{jki}=1,\quad p_{jki}\ge0,\quad
 \sum_{k=1}^3\sum_{i=1}^{4N}p_{jki}A_kX_i=tv_j .
\end{aligned}
\]
Distances can be encoded by nonnegative auxiliary variables and squared equations. The weights and every sublevel set of the anchored points are compact. Then
\[
 {\widetilde D_N\le\Lop(t)\le \widetilde D_N\sec(\pi/N)},\qquad
 \Lop(t)=\lim_{n\to\infty} \widetilde D_{2^n}(t).
\]

For an escaping path take the last point of the sum on a given ray. Its radius is at least \(t\). A supporting line exposes a sum of three parallel segments, possibly points. Starting from their left endpoints and moving along them in succession covers this whole segment. Thus any point uses at most one interpolated summand. Four endpoints suffice. They are images of extreme points of \(K\), all visited by the original path. Retain the corresponding visits for all rays and join them in time order, repeating points if necessary. The sum still contains zero because \(\sum A_k=0\), and hence it contains the required \(tv_j\). This proves the first inequality. Conversely the regular polygon contains the disk of radius \(t\cos(\pi/N)\), so reciprocal scaling proves the second.

The relative ratio is below \(1+5/(N^2-5)\), using \(1-\cos(\pi/N)<5/N^2\). The point formulation and (R4) have the same limiting value. No equality of the two finite minima is needed.

\subsection{A linear program for shallow triangles}
\label{sec:arch}We show that a symmetric arch realizes the unrestricted value up to the first crossing $t_-\in(.90,.91)$, and that $C_3$ then realizes it through $\sqrt3$. The symmetry will be a consequence of a matching lower bound.

\subsubsection{A linear program on two intervals}
Fold any angle by \(\gamma(u)=\arccos(\cos u)\). For \(0\le\beta\le\pi/2\) set
\[
 f(u,\beta)=\max\{|\sin u|\cos\beta,\ \cos u\sin\beta\},\qquad
 K_t(u,\beta)=f(u,\beta)+r[f(u+p,\beta)+f(u-p,\beta)] .
\]
The following two values coincide.
\begin{equation}
\begin{aligned}
 \bnd(t)&=\min_{\mu\ge0}\{\|\mu\|:\int K_t(u,\beta)\,d\mu(\beta)\ge1,\ 0\le u\le\pi\}\\
 &=\max_{\lambda\ge0}\{\|\lambda\|:\int K_t(u,\beta)\,d\lambda(u)\le1,\ 0\le\beta\le\pi/2\}.
\end{aligned}
\end{equation}
Here \(\|\cdot\|\) is total mass of a finite Borel measure. The primal variable lives on the tangent interval and the dual on the heading interval.

On two uniform grids solve the finite matrix game with payoff \(K_t\), minimizing over heading probabilities and maximizing over tangent probabilities. Equality of the two game values follows from finite linear programming duality. Uniform continuity bounds the error in either player's payoff from rounding a pure action to the nearest grid point, uniformly in the opponent. Take weak limits of optimizing probabilities on the two compact intervals. Testing every fixed action by its nearest grid action proves the saddle inequalities. The value is positive, since \(\beta=0\) yields \(K_t=|\sin u|+\max(|\sin u|,t|\cos u|)>0\). Divide the probabilities by this common game value to get (2).

On the left half of an arch, concatenate tangents \(e(\beta)\) in decreasing order, spending length \(d\mu\). Formally integrate the decreasing quantile of the angle distribution in arclength. Center the upper endpoint on the vertical axis and the lower on the horizontal baseline. Reflect the reversed half for the second arm. For \(u\in[0,\pi]\), start with the left endpoint projection \(\sin u\int\cos\beta\,d\mu\). Each tangent adds \(\sin(\beta-u)\) per unit length. The positive contributions occur first. Reflection shows the other arm cannot improve the maximum. Consequently \(h(u)=\int f(u,\beta)d\mu\). Reflection also gives the remaining bearings. The path escapes and costs \(2\|\mu\|\) in height units. In particular \(\Lop(t)\le t\bnd(t)\).

\subsubsection{Controlling visits on both sides of the cuts}
A force \(f_i\) is applied at a chosen contact \(P_i\). If their total is zero, with chronological prefix sums \(S_j\), summation by parts gives
\begin{equation}
 \sum f_i\cdot P_i=-\sum S_j\cdot(P_{j+1}-P_j)\le\ell\max_j|S_j| .
\end{equation}
A mass on (1) pays at least that mass. A multiple of a supporting normal can be transferred from one maximizer to another without changing work. Adding a nonnegative multiple at its maximizer and subtracting it anywhere else only increases work. With a measure of tests, aggregate loads on each vertex, using the same argument.

First assume \(V\ge\alpha\).

Use one copy of the optimal dual \(\lambda\) at \(u\) and one at \(-u\), including at \(0,\pi\). Each of the three rays \(u,u+p,u-p\) paired with its reflection gives one left load \(w n(\gamma)\), \(w=1,r,r\) respectively, and its reflected right load. Split the bottom loads between \(F,T\) and top loads at the highest mark. At a cut tie of a normal bearing \(\alpha\) use the central contact. On the left, the sum of all vertical components vanishes for each test pair.

After \(F\) up to the top the left prefix includes all bearings above its current bearing. Its horizontal component is nonpositive. Its vertical component is nonpositive too, since the negative components occur before the positive ones and the total is zero. Its negative projects in some direction \(e(\beta)\) of the first quadrant to its norm. The sum of positive parts bounds that projection. Per test pair this upper bound is
\[
 \sum w(\sin\gamma\cos\beta-\cos\gamma\sin\beta)_+
 =\sum w f(\gamma,\beta)=K_t(u,\beta),
\]
using \(\sum w\cos\gamma=0\). Equation (2) bounds the norm by one. The right side follows by taking the complementary suffix.

Before \(F\) only left bearings strictly greater than \(\alpha\) need be considered. For a downward sum the same projection proof applies. For an upward sum a sufficient test, independent of the visit order, is
\begin{equation}
 \int E_t(u,\beta)\,d\lambda\le1,\qquad
 E_t=\sum_{\gamma>\alpha} w(\sin\gamma\cos\beta+\cos\gamma\sin\beta)_+ .
\end{equation}
The bottom can be included at zero cost in this bound. The same estimate controls the terminal suffix. The next argument proves (4) for an optimizing dual without solving for its support. Thus this entire cut class costs at least \(2\bnd(t)\) in height units.

\subsubsection{The exterior comparison}
Use a grid \(\beta_i^{(n)}=2\arctan(i/n)\), \(0\le i\le n\). Its cosine and sine are rational. On each of the twelve slabs covering $[.05,.91]$ in the array of slope bounds a feasible dual at the upper slope has mass \(m\), a feasible arch at the lower slope has mass \(A\). They give \(m\le\bnd(t)\le A\) throughout the slab, since \(K_t\) is even and convex in \(t\) by the vector formula below. For each \(j=0,\ldots,8\), use nonnegative \(a_i,c\) satisfying
\[
 E_t(u,\beta_j^{(8)})\ \le\
 \sum_{i=0}^{16}a_i K_t(u,\beta_i^{(16)})-c,\qquad
 \sum a_i-cm\le.99 .
\]
Integration against any maximizing dual proves the .99 ceiling. Between adjacent grid rays the unit vector is a positive combination of them with total weight at most \(\sqrt{65/64}\), since the largest angular gap is \(2\arctan(1/8)\). Convex positive homogeneity extends (4), as \(.99^2\,65<64\).

For \((x,y)=(\cos u,\sin u)\) use the following three pairs \((a,b)\), including weights and a common factor two,
\[
 (2x,2y),\quad(-x-ty,-y+tx),\quad(-x+ty,-y-tx).
\]
Twice the kernel sums \(\max(|b|\cos\beta,a\sin\beta)\). Twice the exterior expression uses \((|b|\cos\beta+a\sin\beta)_+\) on eligible terms. The two companion pairs are exchanged by changing the sign of \(t\). For eligibility one can always include the second pair. The first needs \(u\ge\alpha\), the last \(u\le\pi-2\alpha\), with equality allowed for this overestimate. At \(u=\pi\) the last bearing equals \(\alpha\) and is excluded.

Use \((x,y)=(\pm(1-q^2),2q)/(1+q^2)\) for \(0\le q\le1\). On a box retain a possible first or last pair whenever the respective quantity \(y-tx\) or \((1+t^2)x+1-t^2\) can be nonnegative at the lower slope. For the first test \(x<0\) ensures inclusion automatically. For the last, the expression decreases with slope. Choose a single lower linear form in each maximum on the right. Clear \(1+q^2\). The resulting comparisons are affine in \(t\) and quadratic in \(q\) for every choice of upper forms. Check both slope endpoints and all three Bernstein coefficients, maximizing the upper forms separately at each coefficient. This is sufficient by nonnegative interpolation. Bisection closes 1,196 boxes, including the primal checks. The dual check uses 49 tangent nodes and factor \(1+1/(2\cdot48^2)\) by the same positive interpolation.
\begin{center}\footnotesize
\begin{tabular}{@{}rrrrrrr@{}}\hline
$1000t_{\rm lo}$&$1000t_{\rm hi}$&$10^9 m$&$10^9 A$&$10^9 M$&$10^9 F_0$&Boxes\\\hline
50&460&1138834665&1142366113&678798764&205608141&276\\
460&665&1112490389&1142366113&692951108&249847853&121\\
665&767&1076887073&1115940143&702473681&278932805&114\\
767&818&1060185895&1080226426&705576382&294423618&99\\
818&844&1052277897&1063476317&700238922&299761078&99\\
844&857&1048309999&1055543756&697538682&302461318&87\\
857&863&1046481405&1051565006&696285612&303714388&80\\
863&866&1045567287&1049731514&695657497&304342503&76\\
866&870&1044350259&1048813887&694818392&305181608&76\\
870&890&1038144004&1047592137&---&---&60\\
890&900&1035011697&1041366273&---&---&54\\
900&910&1031862417&1038224672&---&---&54\\\hline
\end{tabular}
\end{center}
The first two columns are the slope endpoints. The next two are bounds on mass. The last pair of parameters supplies the small-cut forces below. A dash indicates use of a different small-cut estimate.

\subsubsection{Small cuts}
\label{page:small}Suppose \(V<\alpha\). In this cut calculation lengths are in height units. For \(t\le.87\) use mass \(M\) at \(\pi\) and \(1-M\) at zero. Split the downward bottom force into amounts \(F_0,M-F_0\) at \(F,T\). Put
\[
 L=M(-t,1)/2,\quad l=(1-M)(-t,-1)/2.
\]
The first three observations are \(L,l,F\) in the arrangements \(LlF,lLF,lFL,FlL\). Indeed their nonbottom bearings are \(\alpha,p\), and any still inside the left cut follow \(F\) in descending order. Next are top, of load \((0,1-M)\), and \(T\), then the right reflections of \(L,l\) in either order. Both right bearings are outside. Every squared prefix norm increases weakly in \(t\). The values \(M,F_0\) in the array of slope bounds divided by \(10^9\) give norms strictly below \(1/(2A)\) at the upper slope of each slab. This proves a cost above \(2\bnd(t)\). The first slab's test extends to \(t=0\) with the same cap on the caliper cost as in the caliper calculation below.

We next treat $.87\le t\le1$.

Put \(\delta=(.90-t)_+\) and \(H^2=t^2+1/9+.74\delta\). With \(U<\alpha\), masses \(4/3,2/3\) at \(\pi,0\) and equal bottom split give squared norms at most \(\max(4J/9,t^2+1/9)\le H^2\), by direct addition in the preceding orders with both left marks before \(F\).

If \(U\ge\alpha\), set \(z=\min(\tan(V/2),1/15)\), let \(R\) rotate by \(-2\arctan z\), \(N=(0,1)\), and put
\[
 g=2/3-2tz+10z^2+\delta/2,\quad m=g+1/3-5z,\quad
 u=1/3+5z-10z^2-.7\delta .
\]
Use masses \(2-m,m\) at \(\pi,-2\arctan z\). Write \(a=1-m/2,b=m/2\). The ordered groups are
\[
 \{bR(-t,-1),-uN\},\quad a(-t,1),\quad gRN,\quad
 -(2-m-u)N,\quad\{a(t,1), bR(t,-1),(m-g)RN\}.
\]
The high left bearing \(p-2\arctan z\) exceeds \(\alpha\). It may precede or follow \(F\). The split of \(RN\) is at the right cut, or \(m-g=0\) when the tilt is capped below it. The other right rays are exterior. The 12 proper prefix sets pass \(\norm{S}^2\le H^2\) after multiplication by \((1+z^2)^2\). Hence the length is at least \(2/H\). Up to .90 the two cap tests in the array of slope bounds give \(AH<1\), using the upper slope for \(H\). From .90 this is exactly \(2C_3/t\).

\subsubsection{The free caliper}
\label{page:initial}We first identify the unconstrained caliper.

Let \(b_0\) be the positive root of \(3x^6+9x^4+x^2-1=0\), and put \(u=2\arctan b_0,\ v=\arccos(\cos u/2)\). We prove
\[
 \bnd(t)=\sin u+v-u\qquad(0<t\le b_0).
\]
The cubic in \(x^2\) is strictly increasing there and gives \(2b_0\sin v=1\). On the left of a symmetric arch let \(F=(0,0),T=(2b_0,0),P=(b_0,1)\). Go from \(F\) by the tangent to \(T+n(v)\), then along the unit circle to \(T+n(u)\), and by the tangent to \(P\). The first and last tangent lengths are \(2b_0\cos v,b_0\), summing to \(\sin u\). For normals \(0\le\theta\le u\) use \(P,T\) to get width at least \(\cos\theta+b_0\sin\theta\ge1\). Through \(v\) use the circular point and \(T\). Up to \(\pi/2\) use \(F,T\). Reflection completes the width test. Since \(r[n(\theta+p)+n(\theta-p)]=-n(\theta)\), support subadditivity gives escape.

Use \(\lambda=\sin u\,\delta_\pi+{\bf1}_{[u,v]}\,d\theta\). Write \(w=p-v\). The bounds \(u> \alpha,\ w\ge v,\ p-u\ge v,\ \pi+\alpha-v>\pi/2\) hold since \(b_0\) lies in \((.521,.522)\), \(\cos v=\cos u/2\) and \(\cos u\ge2\sin(\alpha/2)\) there. The atom contributes \(\sin u\max(t\cos\beta,\sin\beta)\). On the band the two companion terms together contribute \(\sin\theta\cos\beta\), except for an extra \(r\sin(\beta-p+\theta)_+\) when \(\beta>p-\theta\), where the positive part applies to the sine.

Integrating gives the dual projection on the successive intervals cut by \(\alpha,u,v\),
\[
 (\cos u+t\sin u)\cos\beta,\quad
 \cos(\beta-u),\quad 1,\quad
 \cos(\beta-v)+r[1-\cos((\beta-w)_+)] .
\]
In the last term the full integral formula uses \(p-u\ge\pi/2\), which follows from \(3\arctan b_0<\pi/2\). Each expression is at most one, since \(t\le b_0\), \(w\ge v\) and \(r<1\). This proves the formula. For \(t<.05\), the exterior contribution from the band is at most \((1+\sqrt J)(v-u)<1\), while the atom contributes zero. The small-cut calculation excludes smaller cuts. For instance \(.961<u<.963\), \(1.280<v<1.282\) give the stated comparisons and \(\sin u+v-u<1.142366113\) by enclosing the cubic root and using the alternating series on page~\pageref{page:round}.

\subsubsection{Why there is only one first crossing}
\label{page:c3}Let $D=1+9t^2$, $K=\max(1,\sqrt{1+t^2}/2)$ and $C_3=3t/\sqrt D$. We first prove the upper bound $K C_3$ for every $3t^2>1$ with $t>0$. In unit-base coordinates take the successive points $KtP_i/D$, where
\[
 P_0=(0,0),\quad P_1=(3t,1),\quad P_2=(6t,0),\quad P_3=(9t,1).
\]
Each link before scaling has length $\sqrt D$. In (R1) put $u=y+ix$ and write $abc$ for the triple $P_a,P_b,P_c$. Central symmetry makes it enough to test $y\ge0$. The following array gives successive rays in the $(x,y)$ plane, a triple for the sector from that ray to the next, and its unscaled score $v$ on the initial ray. Neighboring triples agree at the shared ray. Put $s=t^2$ and $Q=v^2-D^2(x^2+y^2)$.
\begin{center}
\small\renewcommand{\arraystretch}{1.16}
\begin{tabular}{@{}ccll@{}}\hline
$(x,y)$ & Triple & $v$ & $Q$\\ \hline
$(-1,0)$&$300$&$18t$&$81s(3-s)+63s-1$\\
$(-3s-1,2t)$&$310$&$2t(27s+7)$&$(3s+1)[243s^2(3-s)+171s-1]$\\
$(-t,1)$&$330$&$19s-1$&$s(3-s)(81s-19)$\\
$(-1,3t)$&$230$&$t(27s+7)$&$(5s+1)(27s-1)$\\
$(0,1)$&$030$&$D$&$0$\\
$(3s-1,4t)$&$031$&$4t(15s-1)$&$(3s-1)[243s^2(3-s)+66s^2+15s+1]$\\
$(t,1)$&$033$&$2D$&$(3-s)D^2$\\
$(1,0)$& & $18t$&$81s(3-s)+63s-1$\\\hline
\end{tabular}
\end{center}
Every $v$ is positive. The last column is nonnegative for $1/3<s\le3$. For $s\ge3$, expand $4Q+(s-3)v^2$ in $s-3$. In row order its coefficient lists, constant term first, are
\[
\begin{gathered}
 (752,252),\quad(20480,18432,5488,540),\quad(0,448,260,37),\\
 (5120,26560,22540,6939,729),\quad (0,784,504,81),\\
 (20480,43776,28480,7440,684),\quad (0),\quad(752,252).
\end{gathered}
\]
Thus $Kv\ge D\sqrt{x^2+y^2}$ on each ray. The successive determinants have the same strict sign for $3s>1$. Throughout each cone the chosen triple is linear in $(x,y)$, so a positive linear combination and the triangle inequality give the same bound inside. Scaling now gives (R1) on the whole unit circle. In particular $K=1$ up to the equilateral case. The two cut estimates and the arch construction give
$\Lop=\min(t\bnd,C_3)$ on $[.90,.91]$.

By (2) and the endpoint certificates, \(\bnd(.9)\le1.041366273<C_3(.9)/.9\) and \(\bnd(.91)\ge1.031862417>C_3(.91)/.91\). To see continuity and uniqueness take \(.9\le s<t\le.91\) and a minimizing measure at \(t\). Put \(b=\cos\beta\) and \(f_\pi=K_t(\pi,\beta)=\max(tb,\sin\beta)\). The slope of \(K\) is at most \(\max(b,1/2)\). Indeed if both companion maxima use absolute sines, the slope is at most \(b\). If both use cosines it vanishes. In a mixed case it is at most \((|\cos u|b+\sin u\sin\beta)/2\le1/2\). This also bounds secants by piecewise linearity.
\[
 \max(b,1/2)\le\tfrac12+(1-f_\pi)/.18 .
\]
For \(b\ge1/2\) one has \(f_\pi\le.91\). Integrating, using the test at \(\pi\) and \(\bnd(t)<1.042\), gives a bound below .76. Hence
\[
 \bnd(t)\le\bnd(s)\le\bnd(t)/(1-.76(t-s)).
\]
Since \(\sqrt{s^2+1/9}/\sqrt{t^2+1/9}\le 1-.9(t-s)\) by direct rationalization, \(\bnd(t)\sqrt{t^2+1/9}\) strictly increases. This proves uniqueness without assumptions on the number or stability of contacts.

\subsubsection{Completion through the equilateral triangle}
We give a separate lower bound in unit-base coordinates. It also identifies which visit orders can still affect the first transition. For $p^2+q^2=d^2>0$ the three vectors
\[
     2(p,q),\qquad (-tq-p,tp-q),\qquad (tq-p,-tp-q)                 \tag{Z1}
\]
sum to zero. Their total scalar product with respective support points is at least $dt$ by rotation of (R1). In a chronological list of balanced forces, write $S_a$ for the sum through time $a$, including the whole group at that time. If all these sums have norm at most $R$, the total work is at most $R$ times the length. Indeed, for distinct visit times $a_1<\cdots<a_s$ and positions $X_b$ the work equals $\sum_{b<s} S_{a_b}\cdot(X_b-X_{b+1})$. The same calculation applies to a curve with arbitrary intervening visits.

First let $t\ge1$. Use the bracketed visits $F,Y,T$ to the bottom, top and bottom proved in Section~\ref{sec:radial}, directly on the given curve. Write $L,R$ for visits maximizing $-tx+y,tx+y$ respectively and $l,r$ for visits maximizing $-tx-y,tx-y$. In this paragraph the letters denote times. Apply (Z1) at $(0,-1)$ and $(0,1)$ with weights $a$ and $6-a$. The forces in the order of labels $F,Y,T,L,R,l,r$ are
\[
 (0,-b),\ (0,12-2a),\ (0,b-2a),\ a(-t,1),\ a(t,1),\
 (6-a)(-t,-1),\ (6-a)(t,-1).
\]
Take $(a,b)=(3,6)$ if $\max(L,R)\le\min(l,r)$, then $(3,0)$ if $\max(l,r)\le\min(L,R)$ in the remaining cases, and $(4,4)$ otherwise. These choices are made once for the entire curve.

For a time threshold, replace each label by its indicator of having been visited. Put $P=L+R$, $Q=l+r$. The sum $(tx,y)$ then satisfies
\[
 x=a(R-L)+(6-a)(r-l),\quad
 y=aP-(6-a)Q-bF+(12-2a)Y+(b-2a)T.
\]
Here $(F,Y,T)$ is one of $000,100,110,111$. The maxima below follow by taking $P,Q$ from $\{0,1,2\}$ and using
$|x|\le a\,{\bf1}_{P=1}+(6-a){\bf1}_{Q=1}$.
\begin{center}
\begin{tabular}{@{}clcc@{}}\hline
$(a,b)$ & Permitted counts & $\max x^2$ & $\max(x^2+y^2)$\\\hline
$(3,6)$&$Q=0$ or $P=2$&9&36\\
$(3,0)$&$P=0$ or $Q=2$&9&36\\
$(4,4)$&$(P,Q)\ne(2,0),(0,2)$&36&40\\\hline
\end{tabular}
\end{center}
Thus $t^2x^2+y^2\le36(t^2-1)+40$. The work is at least $6t$, giving length at least $C_3$ for every $t\ge1$.

Next suppose $9/10\le t\le1$ and put $c=\sqrt{t^2+1/9}$. Work on a shortest strict list as in (R1a). Call the left support $L$ exterior if its time is at most $F$, and the right support $R$ exterior if its time is at least $T$. If both are exterior then $l,r$ are exterior on their respective sides, by rotation of the supporting normals. The chronological groups are
\[
  \{L,l\},\quad F,\quad Y,\quad T,\quad \{R,r\}.
\]
Use the preceding seven forces with $a=4,b=4$ divided by two. The squared norms of single exterior forces are at most $4(1+t^2)\le9t^2+1$. The successive sums through the complete initial pair and through $F,Y,T$ are $(-3t,\pm1)$. The final group is handled by complementary sums. The work is at least $3t$ and the cap is $3c$.

If exactly one support is exterior, reversal and horizontal reflection put it on the right. The construction on page~\pageref{page:small} has $\delta=0$. For precision, write $N_z=(2z,1-z^2)/(1+z^2)$ and use the rank jump $d_j$ of Section~\ref{sec:radial} in this direction. At $z=0$ it is nonpositive. If still negative at $1/15$, take $z=1/15$ and choose the maximizing rank between $m$ and $j$, where $m$ here denotes the top rank. Otherwise take a zero in $[0,1/15]$. Both ends of the cut then maximize, including when the top edge is horizontal. The two slant normals of this tilted test have horizontal components of opposite signs. Those on the left and right point farther down their respective chains than $(-t,1)$ and $(t,1)$, as is seen from $t(1-z^2)>2z$ and the determinants. This puts their marks at or before $L$ and at or after $T$, respectively. The shares of $N_z$ can consequently be placed on the two sides of the cut as in the small-cut calculation. At the cap the second share vanishes.

Here are details of the norm check over this entire rectangle. Denote the displayed groups on page~\pageref{page:small} by $\{l,F\},L,Y,T,\{R,r,E\}$ in the order printed. For a word $W$ let $S_W$ be the sum of its vectors. Before $T$ the only nonempty possibilities are $F,l,Fl,FlL,FlLY$. From $T$ onwards take complements in the final group. For each word form
\[
 P_W(t,z)=(1+z^2)^2(c^2-\norm{S_W}^2).
\]
This is a polynomial of bidegree at most $(4,8)$. To reproduce the sign test, let $(a,b)$ be its actual bidegree. Expand
\[
 (1+X)^a(1+Y)^b P_W\left(\frac{9/10+X}{1+X},\frac{Y}{15(1+Y)}\right).
\]
The following entries give the bidegrees and counts of positive coefficients. Every nonzero coefficient is at least $2/225$, by the binomial expansion above. The test includes the endpoints by continuity.
\begin{center}
\small\setlength{\tabcolsep}{4pt}
\begin{tabular}{@{}l*{12}{c}@{}}\hline
$W$&$F$&$l$&$Fl$&$FlL$&$FlLY$&$R$&$r$&$E$&$Rr$&$RE$&$rE$&$RrE$\\\hline
$a$&2&4&4&4&4&4&4&2&4&4&4&4\\
$b$&8&8&8&8&8&8&8&6&8&8&8&8\\
Count&27&45&45&35&35&45&45&21&45&45&45&35\\\hline
\end{tabular}
\end{center}
These balanced forces give work at least $t$ by (Z1), with cap $c$. Thus whenever at least one support is exterior the cost is at least $t/c=C_3$, down to $t=9/10$. A strictly cheaper list must have both supports strictly inside, for every choice among tied maxima.

Put $\tau=.90986615$. For $\tau\le t\le1$ we finish even this last case. Set $W=1-t^2$, $J=1+t^2$, $D_0=6t^2-1-t^4$. Use (Z1) with weight $2(3t^2-1)$ at $(0,-1)$ and weight $W$ at each of $(\pm t,1)$. Combining like directions and splitting the bottom load equally gives the successive groups
\[
 \{(0,-D_0),(-2tW,-W^2)\},\quad (-4t^3,4t^2),\quad
 (4t^3,4t^2),\quad \{(2tW,-W^2),(0,-D_0)\}.
\]
The second and third marks occur at $L,R$. Maximizers on the two side chains move monotonically in boundary rank as the normal rotates. Since both $L,R$ are interior, the left outer mark is no later than $L$ and the right outer mark no earlier than $R$. Coincidences only remove partial sums. The cap is $2tJ$. Indeed $0\le D_0\le4t^2\le2tJ$, the other singleton has norm $WJ$, and after the initial pair the sum is $(-2tW,-4t^2)$, followed by $(-2tJ,0)$. Both have norm $2tJ$ and reflection handles the suffix.

The payment is at least $2t(3t^2-1+W\sqrt J)$. To see that the quotient is at least $t/c$, use $h=1.3519824$ and $h^2<1+\tau^2\le J$. Put $x=t^2-\tau^2$. The coefficients of the cubic
\[
 (t^2+1/9)\big(3t^2-1+(1-t^2)h\big)^2-t^2(1+t^2)^2
\]
in ascending powers of $x$ exceed $10^{-9},1.8,3.7,1.7$, respectively. These rational comparisons follow by expanding at $t^2=\tau^2+x$. All terms are therefore positive for $x>0$, and the constant term suffices at zero.

Together with the sector construction, this proves directly
\[
 L(t)=\frac{3t}{\sqrt{1+9t^2}},\qquad
 \Area(t)=\frac{1+9t^2}{36t}\qquad(\tau\le t\le\sqrt3).
 \tag{Z2}
\]
The rational cutoff in (Z2) is internal to row 10. The preceding comparison with $\bnd(t)$ treats the earlier part of that row.

\subsubsection{A finite linear program with a uniform error bound}
Restrict the primal tangent set to \(\beta_i^{(n)}\) of the exterior comparison. The resulting minimum \(U_n\) satisfies
\[
 {\quad U_n/\sqrt{1+n^{-2}}\le\bnd(t)\le U_n.\quad}
\]
Indeed positive sine interpolation replaces each tangent by its two neighbors with cost multiplier at most \(\sqrt{1+n^{-2}}\). Every support value can only increase, by subadditivity and positive homogeneity of a maximum of linear forms. Integrate the coefficients to transfer any measure. This works for singular and atomic parts as well. The dyadic upper values decrease to the answer. At \(n=1024\) the relative error is below \(4.77\cdot10^{-7}\).

For each tangent \(\beta\) include the headings at which one of \(u,u+p,u-p\) equals \(\pm\beta\) or \(\pi\) modulo \(2\pi\). Include 0 and \(\pi\), and fold by reflection. These cover every switch in the absolute values and maxima that can affect the sum. On each intervening interval the sum is nonnegative and solves \(f''=-f\), so is concave. The finitely many endpoint constraints suffice. For rational \(t\) these rays have rational directions and the normalized coefficients are algebraic.

The sample certificates use adaptive directions. A stored triple \((x,y,m)\) represents a ray with positive mass \(m\sqrt{x^2+y^2}\) before common rescaling. For the primal, the procedure above gives the minimum payment, so divide total mass by that minimum. For the dual collect all contributions in the form \(\max(b\cos\beta,a\sin\beta)\) with \(b\ge0\), absorbing the common weights. Start at \((\sum b,0)\). In increasing order of \(b/a\) for \(a>0\), add \((-b,a)\). The largest norm encountered is the exact maximum of the projection sum. Every state underestimates the sum in any direction and has a first-quadrant maximizing direction. Conversely, one of these states realizes the sum at each direction. Divide the dual mass by this norm. The integer square roots in these norm estimates round each bound outwards.

Let $D(n)$ be the minimum coordinate sum of the feasible intersections of $n+1$ independent active rows in the finite program, including coordinate zeros among the possible rows. There is an optimal vertex because a nonempty optimal face is compact. Thus $D(n)=U_n$ and each candidate is a quotient of determinants. On the arch portion,
\[
 L(t)=t\left[D(1)-\sum_{j=0}^{\infty}\big(D(2^j)-D(2^{j+1})\big)\right].
\]
After $k$ differences the error is at most $tD(2^k)(1-1/\sqrt{1+4^{-k}})$. Every weak subsequential limit of the corresponding optimal tangent measures is feasible by continuity of the kernel and optimal by convergence of masses. The decreasing-quantile construction gives a minimizing pat even if the limiting measure has infinitely many support points.

\subsection{Calipers and two exact contact examples}
\label{sec:caliper}For the next three rows let $c=\cos\alpha$, $s=\sin\alpha$, $R=2c$, $r=1/R$. The first three junctions have the following selectors.
\subsubsection{The caliper and four-arc laws}
\[
\begin{array}{ccl}
 \theta_1=\arctan t_c&3t_c^6+9t_c^4+t_c^2-1=0&t_c\in(.52,.53)\\
 \theta_2=\arctan t_f&\cos(2\theta_2)=2\sin(\theta_2/2)&t_f\in(.565,.57)\\
 \theta_3=\arctan t_4&t_4^6-13t_4^4-21t_4^2+9=0&t_4\in(.59445,.59446)
\end{array}\tag{5b}
\]
Take $u=2\max(\alpha,\arctan t_c)$ and $v=\arccos(\cos u/2)$. Through $t_f$ use $d_0=k_0=0$. From $t_f$ through $t_4$ set
\[
 \Delta=2v-p,\qquad d_0=\arctan\frac{\sin\Delta}{R-\cos\Delta},\quad k_0=d_0+\Delta .
\]
With $b=v-2k_0$ the answer in base units is
\[
                 L=t[\sin u+b-u+2R d_0]. \tag{5}
\]
In height units start from $F=0$, put $T=(W,0)$, $B=W/2$,
\[
 D=(1-\cos u-B\sin u)/t,\quad H_*=1-tD,\quad P=(B-D,H_*).
\]
Use $W=1/\sin v$ through $t_f$. path to $T+n(v)$, follow $T+n(\theta)$ down to $u$, take the tangent to $P$, traverse the horizontal to $P^*=(B+D,H_*)$ and reflect in reverse. The identities $W\sin v=1$ and $n(u)\cdot(P-T)=1$ give the tangencies.

The first row of Figure 2 illustrates the free and truncated caliper constructions at \(\alpha=20^\circ\) and \(28.5^\circ\), respectively. The free caliper has a pointed summit, whereas the truncated caliper contains a nonzero horizontal top segment. The transition between these two geometries occurs at \(\theta_1\), where the horizontal segment first appears.

Here is a direct proof of the first two rows by finite sums. In particular, it does not require a bound on the number of sides of a competing path. The two cutoffs are the unique positive zeros of
\[
 P_c(X)=3X^6+9X^4+X^2-1,\qquad P_f(X)=X^8+8X^6+26X^4-3 .
\]
Both polynomials are strictly increasing on the positive axis. The sign changes are in $(.521,.522)$ and $(.568,.569)$ respectively. Indeed
\(P_f(X)=(1+6X^2+X^4)^2-4(1+X^2)^3\).
Taking positive square roots and using the half-angle formula gives (5b), since $t_f<1$. The function $\cos(2a)-2\sin(a/2)$ strictly decreases on $(0,\pi/2)$, which also proves the angular uniqueness.

First take $t_c\le t\le t_f$, $a=\arctan t$, $S=\sin u$, $u=2a$. Then
\[
 u<v<\min(2u,\pi/2),\quad 2v+a\le\pi,\quad
 (1+t^2)^2(4t^2\sin^2 v-1)=P_c(t).
\]
The first comparison uses $\cos(2u)<0$, the second uses $\cos v\ge\sin(a/2)$. Thus $1/2\le B\le t$. The identities
\[
 D=(t-B)(1+\cos u),\quad B+D=S-B\cos u,\quad H_*=\cos u+BS
\]
give $0\le D\le B$. In fact $D\le2(.57-.5)$. The two tangent displacements on the left are $2B\cos v\,d(v)$ and $B\,d(u)$. The half-length in height units is therefore
\[
 2B\cos v+v-u+B+D=S+v-u.
\]
Reflection and scaling by $t/2$ give (5). At $t_c$ we have $B=t_c$ and $D=0$.

For a direct escape check move the midpoint of $FT$ to the origin. Use (Z1) at $(p,q)=(-\sin w,\pm\cos w)$ for $0\le w\le\pi/2$. The threshold in height units is two. Reflection supplies the other half of the circle. Put $Q_w=T+n(w)$ and let the star denote reflection in the vertical axis. The three entries of each triple are points of the path in the order of the three forces in (Z1).
\[
\begin{array}{c|cc}
 w&+\cos w&-\cos w\\ \hline
 {[0,a]} &(P,F,T)&(F,P^*,P)\\
 {[a,u]} &(P,T,T)&(F,T,P^*)\\
 {[u,v]} &(Q_w,T,T)&(F,Q_w^*,Q_w^*)\\
 {[v,\pi/2]} &(F,T,T)&(F,T,T)
\end{array}
\]
For fixed points the work is linear in $\sin w,\cos w$. On an interval of length less than $\pi$ the two sine interpolation coefficients are nonnegative and sum to at least one. On the first interval the half-works are $D\sin w+(H_*+tB)\cos w$ and $B\sin w+\cos w$. At zero use $D\le B$, and at $a$ both equal $\cos a+B\sin a\ge1$, since $\tan(a/2)\le1/2$. On the second interval the first half-work is $(B+D)\sin w+H_*\cos w$, equal to one at $u$. For the second triple the full work at $a$ and $\pi/2$ is
\[
 \cos a\,[4Bt+H_*(1+t^2)],\qquad 3B+D+tH_*.
\]
The first is at least $(2+t^2)\cos a\ge2$ since $D(1+t^2)=2(t-B)$ and $6Bt-1-2t^2\ge(2t-1)(1-t)$. The second is at least $3/2+t$. Interpolation covers even $[a,\pi/2]$ for this triple. On the last two intervals both half-works are respectively one and $2B\sin w\ge1$.

At $t_c$ use $(P,T,T)$ and $(F,P^*,P^*)$ throughout $[0,u]$. Here the common half-work $B\sin w+\cos w$ equals one at both ends. In every triple the last two points now coincide, so this proves width at least one in every direction. This same height-one path works for all $0<t<t_c$.

We next prove the matching lower bound. Return to unit-base coordinates and $t_c\le t\le t_f$. Write $M=S+v-u$. The rational enclosure $.52\le t\le .57$ in the double-angle formulas gives
\[
 1/2<\cos u\le23/40,\quad .81\le S\le.863,\quad .95\le\sin v\le.97 .
\]
Thus $\sin(v-u)=\cos u(\sin v-S/2)\le13/40<\sin(.337)$, the last comparison following from the cubic Taylor lower bound. Hence $v-u<.337$ and $M\le6/5$.

Use Lemma~\ref{lem:orders} and the strict-list test of Section~\ref{sec:radial}. Use the seven labels of (Z1) as in the proof of (Z2). Suppose the visit $L$ is at or before $F$. Then $l$ also precedes or coincides with $F$, since its rank is no higher on the left chain. On the right chain $R$ lies no farther down than $r$. The increasing central visits and the exterior blocks give one of the weak orders
\[
 \{L,l\},F,Y,R,\{T,r\},\qquad
 \{L,l\},F,Y,T,\{R,r\}.
\]
Indeed if $R$ is visited by $T$ then $r$ cannot be earlier than $R$ in the central block. Otherwise $r$ belongs to the terminal block too. Use the following loads.
\[
\begin{array}{c|ccccccc}
 & L & l & F & Y & T & R & r\\ \hline
 &(-2t,2)&(-t,-1)&(0,-11/4)&(0,2)&(0,-5/4)&(2t,2)&(t,-1)
\end{array}
\]
Their work is at least $3t$ by (Z1) at $(0,-1)$ and $(0,1)$ with weights two and one. The squared norms of nontrivial sums through complete visits belong to
\[
 \{4(1+t^2),1+t^2,9t^2+1,9t^2+49/16,9t^2+1/16,25/16,t^2+81/16\}.
\]
All are at most $25/4$. Summation by parts gives length at least $6t/5\ge tM$. Reversing and reflecting deals with $R$ at or after $T$.

It remains to treat $F<L\le Y\le R<T$ in visit time. Subdivide $[u,v]$ into $N$ equal intervals. For each interval $[x,y]$ set
\[
 z=(x+y)/2,\quad k=2\sin((y-x)/2),\quad f=d(y)-d(x)=k n(z).
\]
For this calculation write
\[
 A(p,q)=\tfrac12(p-tq,-tp-q),\qquad
 B_1(p,q)=\tfrac12(p+tq,tp-q).
\]
On the half through the peak $Y$ place $(0,-S)$ at $F$. Place the following other forces at their respective supporting vertices in the common labelling,
\[
 \bigl(B_1f\bigr)_{z\uparrow},\quad
 \bigl(Af\bigr)_{z\uparrow},\quad
 \bigl(f\bigr)_{z\downarrow},\quad S(-t,1).
\]
Use the identical rule on the reversed, reflected path, so that its foot is $T$. The two halves together have work at least $t(S+\sum k)$. In fact the bottom test has weight $S$ and the two reflected headings $n(z),n(-z)$ each have weight $k/2$. Substitution in (Z1) gives exactly the displayed loads.

All the listed rays have negative first component. Their bearings in the $n$ convention are $\pi+a-z,\pi-a-z,z,a$, in decreasing order by $v<2u$ and $2v+a\le\pi$. Consequently all occur by $Y$. At any time from $F$ through $Y$ the rays already visited form a prefix of that list. The initial exterior block is already complete, and the central visits increase in rank. A tie includes the whole visit. Before $F$ even an arbitrary subset of the first three groups has norm at most $(1+2r)(v-u)<1$, since $r=1/(2\cos a)\le2/3$. The last ray is absent there.

After $F$, the partial sums in the first group have the form
\[
 (0,-S)+B_1(d(x)-d(u)),\qquad u\le x\le v .
\]
Both components are nonpositive and nonincreasing. At $v$ this expression joins the second group, whose sums are
\[
 -d(v)-A(d(v)-d(x)),\qquad u\le x\le v .
\]
The join follows from $2\cos v=\cos u$. Write $\delta=(v-x)/2$, $\gamma=\pi-a-(v+x)/2$. The subtracted vector is $R_0n(\gamma)$ with $R_0=2r\sin\delta$. The squared norm is $1+R_0^2-2R_0\sin(\gamma-v)\le1$, since $\delta\le\gamma-v\le\pi-\delta$. This also bounds the first group. The third group gives $-d(x)$ in reverse order. The final sum is $(-1,0)$ by $\cos u+tS=1$.

For each half subtract its peak position from every charged position. The two changes in work cancel, as the two resultant forces are opposite and the peak is common. Summation by parts up to that peak now gives combined work at most the full length. Finally $\sum k\ge v-u-(v-u)^2/N$, by $\sin h\ge h-h^2$ for $0\le h\le1$. Letting $N$ increase proves $L(t)\ge tM$. The subdivision is of the test directions only. It places no restriction on the competing curve. For $0<t<t_c$ apply (N) to obtain $L(t)/t\ge L(t_c)/t_c$. This proves both rows, including their common boundary.

\subsubsection{A second circle on each arm}
For $t_f\le t\le t_4$ let $u=2\alpha$, $S=\sin u$, $p=\pi-\alpha$ and retain $R=2\cos\alpha$. Put
\[
 m=v-k_0,\qquad x=m+d_0=p-v,\qquad
 y=m-d_0=p-w,\qquad w=v+2d_0 .
\]
The choice of $d_0$ gives $\sin k_0=R\sin d_0$. The following sign calculation fixes the branch of the endpoint polynomial. Write $h=(v-u)/2$ and
\[
 \begin{aligned}
 E&=(R\cos\Delta-1)(1-\cos(v-u))-R\sin\Delta\sin(v-u)\\
  &=2\sin h\,(R\cos d_0-\cos k_0)\sin(h-k_0),\\
 J_\pm&=3+t^4\pm4t(1+t^2)\sin v .
 \end{aligned}
\]
The second line follows by expanding $\sin(h-\Delta)$ about $h-k_0$. Substitution of $2\cos v=\cos u=(1-t^2)/(1+t^2)$ and $S=2t/(1+t^2)$ gives
\[
 2(1+t^2)^3E=(1-t^2)J_-,\qquad
 J_-J_+=(1+t^2)(t^6-13t^4-21t^2+9).
\]
The cubic in $t^2$ is strictly decreasing on $[0,1]$ and changes sign in the isolating interval of (5b). Since $J_+>0$, we have $E\ge0$ with equality only at $t_4$.

Here are explicit bounds used to interpret this sign. The function $2v+\alpha$ increases and equals $\pi$ at $t_f$. For $.568\le t\le .595$, the double-angle formulas give
\[
 1.718\le R\le1.74,\quad .2385\le\cos v\le .257,\quad
 .966\le\sin v\le .972,\quad .858\le S\le .88 .
\]
In particular $v+.2385\le\pi/2$ and $\sin(v-u)=\cos v(2\sin v-S)\le .280<\sin(.285)$. Also $v+u< p$, since $v<\pi/2-.238$ and $\alpha<.54$ (use $\tan(.54)>.595$). Thus $0\le\Delta<v-u\le.285$. We have $0\le d_0<\pi/2$ and $R^2\cos^2 d_0=R^2-\sin^2 k_0>1$. Hence $-\pi<h-k_0<\pi$ and the sign just proved gives $0\le k_0\le h$. In particular $b\ge u$, with equality exactly at $t_4$. The equality $d_0=0$ occurs exactly at $t_f$.

Using $\sin j\ge .995j$ for $0\le j\le .1425$, we get $d_0\le .084$ and
\[
 \alpha<u\le b\le y\le x\le v\le w<\pi/2,\qquad
 y-b=\Delta,\quad p-b\ge w,\quad b-u+2Rd_0\le .300 .
\]
Indeed $Rd_0\le k_0/.995$ and $b-u=v-u-2k_0$. Define
\[
\begin{aligned}
 q&=\tan(\Delta/2)=\frac{\sin k_0-\sin d_0}{\cos k_0+\cos d_0},
 & j_0&=n(b)-q\,d(b),\\
 W&=\frac{1-2\sin k_0(\sin k_0+\sin d_0)(1+q^2)}{\sin v},
 & G&=W\cos v-(1+R)q .
\end{aligned}
\]
The numerator of $q$ is $(R-1)\sin d_0$. Using $\cos j\ge1-j^2/2$ gives $0\le q\le .032$. The bounds above give $.96\le W\le1.04$, $G>0$ and $0\le D=(t-B)(1+\cos u)\le B=W/2$.

Take $F=0$, $T=(W,0)$, $I=T+j_0$ and
\[
 C=R[-n(w)+q\,d(w)],\qquad O(\theta)=C+R n(\theta),\qquad Q(\theta)=T+n(\theta).
\]
Start at $F$, go to $O(w)$, follow $O$ down to $v$, go via $I$ to $Q(b)$, follow $Q$ down to $u$, then go to $P$ and the midpoint of $PP^*$. Complete the path by reflected reversal. The straight displacements in order are
\[
 Rq\,d(w),\quad G\,d(v),\quad q\,d(b),\quad B\,d(u),\quad (D,0).
\]
For the second displacement expand $I-O(v)$ in $n(v),d(v)$. The first component vanishes by the formula for $W$ and the second equals $G$, using $\sin k_0=R\sin d_0$ and $q(\cos k_0+\cos d_0)=\sin k_0-\sin d_0$. The other displacements follow directly from the coordinates. Their lengths sum to $W\cos v+B+D=S$ since $2\cos v=\cos u$. The arcs add $2Rd_0+b-u$. This proves the upper estimate in (5) once the escape test is checked.

The left panel of the second row of Figure 2 illustrates the resulting four-arc construction at \(\alpha=30^\circ\). In contrast to the truncated caliper, each arm now contains two circular arcs of different radii, together with the intervening straight links. The additional circular piece enters at \(\theta_2\), producing the construction denoted by Four arcs I in Table 1.

For the positive sign of $\cos\theta$ keep the first three triples of the preceding proof up to $b$. The endpoint checks use $B\ge .48$, $\cos\alpha+B\sin\alpha\ge1$, and $(B+D)\sin u+H_*\cos u=1$. For the negative sign use $(F,P^*,P)$ up to $\alpha$ and $(F,T,P^*)$ thereafter. For the latter triple the work at $\alpha$ is $(1-t^2+6Bt)\cos\alpha\ge2$. Indeed $1.16^2+1+t^2\le1.16(1-t^2+6Bt)$ by the two slope endpoints and concavity with $B=.48$. At $\pi/2$ the work is $3B+t+D(1-t^2)>2$.

For the remaining positive headings use $(I,T,T)$ up to $y$. Its half-work is $\cos j+q\sin j$ at $j=\theta-b$, equal to one at $0,\Delta$. For a triple $(Z,T,Y^*)$ write the test as
\[
 M_\theta(Z,Y)=R n(\theta)\cdot(Z-T)+n(p-\theta)\cdot Y\ge R.
\]
The choices are
\[
\begin{array}{c|cccc}
\theta &[y,x]&[x,v]&[v,w]&[w,\pi/2]\\ \hline
(Z,Y)&(I,O(p-\theta))&(I,I)&(O(\theta),I)&(F,I).
\end{array}
\]
On the first interval $n(\theta)\cdot C=-R n(p-\theta)\cdot j_0$ gives equality. Tangency allows either choice at a shared endpoint. Put $f(j)=\sin j-q\cos j$ and $m'=(v+x)/2$. Subtracting the endpoint values on the second interval gives
\[
 M_v(I,I)-M_x(I,I)=2\sin((v-x)/2)
 [W\cos m'-(R-1)f(m'-b)]\ge0
\]
since $.96(.2385)>.74(.285)$. On the third interval the derivative is
\[
 R[W\cos\theta+R f(\theta-w)]+W\cos(p-\theta)+f(p-\theta-b).
\]
The last term here is nonnegative since $\Delta\le p-\theta-b\le\pi/2$. The bracket is at least $W\cos v-R(w-v+q)\ge-.12$ by $R\ge W$ and $|\cos'|\le1$. The derivative is therefore positive, since $.96(.2385)>1.74(.12)$. At the last endpoint,
\[
 2M_{\pi/2}(F,I)/R=W+\sin b+t\cos b+q(\cos b-t\sin b)\ge2.
\]
Here $\sin b+t\cos b\ge1.1$ by checking $u,v$ and interpolating. Sine interpolation on every fixed interval proves feasibility, including the collapsed intervals by their endpoint values.

\subsubsection{Matching length and endpoint proof}
Set $M=S+b-u+2Rd_0\le1.18$. The seven loads above still apply to exterior slant visits since $9(.595)^2+49/16<25/4$. They give $6t/5\ge tM$. In the other orders subdivide $[u,b]$ and $[y,x]$ independently. Give a chord $f=d(j_2)-d(j_1)$ weight one on the first band and $R$ on the second. In the following list $f$ includes its weight. Start with $(0,-S)$ at $F$ and use
\[
 (B_1 f)_{\uparrow},\qquad (Af)_{\uparrow},\qquad
 (f)_{\downarrow},\qquad S(-t,1),
\]
where the arrows refer to the two bands together in order of midpoint. The companion bearings decrease through $\pi+\alpha-\theta$ and then $p-\theta$, followed by the decreasing midpoints and $\alpha$. The first two groups are separated by $x<2u$ and the next two by $p-x=v\ge x$. Thus the same visit-order proof applies. Before $F$ the last force is absent and any subset of the others has norm at most $3(b-u+2Rd_0)\le.9$.

For clarity write $D_{ij}=d(j)-d(i)$. The two exact identities
\[
 R D_{yx}=D_{bv},\qquad A D_{bv}=D_{vw}
\]
follow from the common midpoint $m$, $\sin k_0=R\sin d_0$ and the companion bearing formula. Thus after the first group the sum is
\[
 (0,-S)+B_1D_{uv}=-d(w)-A D_{ub}.
\]
On the first band of the second group the sums are $-d(w)-A D_{jb}$ for $u\le j\le b$. Put $\delta=(b-j)/2$, $\gamma=p-(b+j)/2$. The added term has magnitude $2\sin\delta/R$ and $\delta\le\gamma-w\le\pi-\delta$ by $p-b\ge w$. Squaring gives a norm at most one, also bounding the entire first group by monotonicity of both component magnitudes. On the second band the sum runs through $-d(p-j)$ from $-d(w)$ to $-d(v)$. Returning through that band gives
\[
 -d(v)+R D_{jx}=(R\cos d_0-\cos k_0)d(m)-R\,d(j).
\]
The coefficient of $d(m)$ is positive, so squaring gives the largest norm at an endpoint, where it is one. The remaining sums are $-d(j)$ down to $u$ and finally $(-1,0)$. As in the first two rows, the two half budgets add to the full length. Refining the directional subdivisions gives $tM$ by the chord estimate. This proves (5) for arbitrary rectifiable paths throughout row~3, with both junctions included.

\subsubsection{Two algebraic directions inside the measure calculation}
Here are examples where the two measures in (2) can be written down without taking a limit. Let $z=p/2$, $k=2\cos\alpha$, $r=1/k$, $R=k/(1+k)$, $\kappa=(k-1)/(k+1)$, $a=2\alpha$, $m=\sin a$. Use $b$ for the half-width. Define
\[
 \begin{aligned}
 B(v)&=(\sin v-t\cos v)/(1-r),\\
 T(v)&=bB(v)+(1+r)[(1-tD)\cos v-(b-D)\sin v].
 \end{aligned}
\]
A prescription of $T(a)$ determines $D$ since its coefficient is $(1+r)(\sin a-t\cos a)>0$. In the following lists $D$ is the atom of $\mu$ at zero, so the full top has length $2D$ in height units. Each dual has an atom $m$ at $\pi$. All unlisted masses and densities vanish.

With $Y=t_4^2$, determine $j,d$ in the first quadrant by
\[
 e(j)=\left(\frac{1-Y}{2(1+Y)},\frac{3+Y^2}{4t_4(1+Y)}\right),\qquad
 e(d)=e(j)+[e(p-a)-e(p-j)]/k.
\]
Write $x=j-z$, $v=d-z$, $w=z-a$, $\tau=\tan((w-v)/2)$ and put
\[
 U(u)=C\cos u+l\sin u,\qquad C=(1-\kappa l\sin x)/\cos x .
\]
Use $bB(d)=1+k-kU(v)$ and $T(a)=U(w)$. Take either $l=0$ or the unique root of the affine equation
\[
       \zeta(l)=\frac{kU'(v)+bB'(d)}{k+1}-\tau=0.
\]
Add to $\mu$ density $k$ on $[j,d]$ and the following atoms.
\[
\begin{array}{c|ccc}
 \text{Bearing}&a&j&d\\\hline
 \text{Mass}& R[-U'(w)-T'(a)]&
 R[(1+k)C\sin x-(k-1)l\cos x]& k(\tau+\zeta)
\end{array}
\]
Add to $\lambda$ density $k$ on $[p-d,p-j]$. This gives $L=t_4[m+k(d-j)]$. The two half-widths $\int\cos\beta\,d\mu$ are $0.45604743635\ldots$ and $0.48816022427\ldots$. Feasibility and equality of masses persist under convex combinations of these two primal measures. The endpoint distance changes strictly, hence these are a continuum of noncongruent optimal paths. The argument gives no uniqueness assertion for this family.

The upper row of Figure 3 displays two representative optimal paths at the common junction \(\alpha=\theta_3=30.72938674398\ldots^\circ\). Their half-widths are different, but both attain the same unit-base escape length \(L=0.6746510050\ldots\). The two illustrated paths are members of a continuum of noncongruent optimal constructions obtained through convex combinations of the corresponding primal measures.

\label{page:harm}A second exact example occurs at the harmonic angle.

Take the unique root $c\in(.85028,.85029)$ of
\[
 16c^4+4c^3-14c^2-2c+1=0,\qquad
 \alpha=\arccos c=31.75695091608\ldots\dd.
\]
Put $d=p-a$, $b=1/B(d)$, $T(a)=1$. Both measures have density $R$ on $[a,d]$. The additional primal atoms at $a,d$ have masses $-RT'(a),RbB'(d)$ respectively. This gives one arc on each arm and $L=t[m+R(d-a)]$.

The lower-left panel of Figure 3 illustrates the harmonic configuration at \(M_*=31.75695091608\ldots^\circ\). At this isolated angle, the minimizing path consists of five straight links and two circular arcs, with only one circular arc on each arm.

Here is a direct construction and comparison at this isolated angle. It avoids taking a limit through either sequence of contact patterns. Use $s=\sin\alpha$, $u=2\alpha$, $v=\pi-3\alpha$, $p=u+v$, $R=2c/(1+2c)$ and $S=\sin u$. In height units take $F=(-b,0)$, $T=(b,0)$, $P=(-D,H_*)$, $C=(X-b,Y_0)$, where
\[
\begin{aligned}
 8sb&=-24c^3+2c^2+19c-1,&8sD&=-8c^3-6c^2+11c+1,\\
 4sX&=8c^3+2c^2-7c+1,&4Y_0&=-16c^3+4c^2+16c-5,\\
 H_*&=1-tD,& J(\theta)&=C+R n(\theta).
\end{aligned}
\]
path from $F$ to $J(v)$, along $J$ down to $u$, then to $P$ and the midpoint of $PP^*$. Reflect and reverse to finish. The two oblique displacements are $l_1d(v)$ and $l_2d(u)$, with
\[
 l_1=\frac1{4s},\qquad l_2=\frac{(1-c)(2c-1)(4c+3)}{8s},
 \qquad l_1+l_2+D=S.
\]
Thus the length is $t[S+R(v-u)]$. The construction uses the following contact and balance identities.
\[
\begin{aligned}
 X-R\sin v&=l_1\cos v,&Y_0+R\cos v&=l_1\sin v,\\
 X-R\sin u+l_2\cos u&=b-D,&Y_0+R\cos u+l_2\sin u&=H_*,\\
 (b+D)\sin u+H_*\cos u&=1,&cY_0&=sX,\\
 2c(2b-X)&=cX-sY_0,&2c b(\sin v-t\cos v)&=2c-1 .
\end{aligned}
\]
For each equality multiply by $8sc(1+2c)$ after replacing $\sin u,\cos u,\sin v,\cos v$ by $2sc,2c^2-1,s(4c^2-1),c(3-4c^2)$. Reducing $s^2$ to $1-c^2$ and $16c^4$ to $-4c^3+14c^2+2c-1$ gives zero difference. The quartic has opposite signs at the isolator ends and positive derivative there and throughout. Direct bounds are
\[
 .437\le b\le .44,\quad .259\le D\le .262,\quad
 .837\le H_*\le .84,\quad .618\le t\le .62,\quad .629\le R\le .631 .
\]
Here $.52631\le s\le.52634$. We have $0<u<v<\pi/2$ by the displayed trigonometric values and $v-u\le.39$, since $\sin(v-u)\le .997(.447)-.091(.894)<\sin(.39)$.

For positive headings until $u$ use the first two triples of the caliper test, splitting at $\alpha$. The common half-work at $\alpha$ is $c+bs>1$. From $u$ to $v$ use $(J(\theta),T,J(p-\theta)^*)$. In centred coordinates the test becomes
\[
 2c[n(\theta)\cdot J(\theta)+b\sin\theta]
 +n(p-\theta)\cdot J(p-\theta)-b\sin(p-\theta)\ge2c .
\]
The balance equations for $X,Y_0$ cancel both variable coefficients. The constant is $(1+2c)R=2c$. Tangency gives the same work with $(F,T,P^*)$ at $v$. Keep this triple to $\pi/2$, where the original work is $3b+D+tH_*\ge2.08$. For negative headings through $\pi/4$ use $(F,P^*,P)$ with half-work $b\sin\theta+\cos\theta$. Then use $(F,T,P^*)$ with work
\[
 (3b+D+tH_*)\sin\theta+(bt+H_*-tD)\cos\theta.
\]
The second coefficient is at least $.94$. Endpoint tests and sine interpolation prove all the required inequalities.

For the lower bound the exterior seven-load estimate applies with cap $13/5$, since $9(.62)^2+49/16<(13/5)^2$. Its length bound is $15t/13$ and $S+R(v-u)\le .896+.631(.39)<15/13$. For the remaining orders choose an arbitrary subdivision of $[u,p/2]$ and complete it by reflection about $p/2$. For each chord $f=d(j_2)-d(j_1)$ its reflected chord $f'$ satisfies
\[
 A(Rf)=(1-R)f'.
\]
Indeed the bearing changes to $p-(j_1+j_2)/2$ and $R/(2c)=1-R$. The support value is homogeneous for nonnegative multiples of a ray, so these loads and the primary loads $Rf'$ can be collected as single chords $f'$ without changing the total work. The list on the left after $(0,-S)$ is therefore
\[
 (B_1(Rf))_{\uparrow},\qquad (f)_{\downarrow},\qquad S(-t,1).
\]
The high bearings exceed $\pi/2>v$ and all bearings decrease. Before $F$ any allowed subset has norm at most $2(v-u)<1$. For the first group the component magnitudes increase to those of $-d(v)$, since
\[
 (0,-S)+B_1\bigl(R[d(v)-d(u)]\bigr)=-d(v).
\]
This identity follows by the same polynomial reductions. The next group traces $-d(j)$ down to $u$, and the last load ends at $(-1,0)$. Applying the two half budgets and refining the half subdivision gives $t[S+R(v-u)]$ for the unrestricted lower bound. This proves row~4e independently of the accumulating branches.

At a folded angle $\gamma$, $f=\sin\gamma\cos\beta+[\sin(\beta-\gamma)]_+$. Integrating an interval of constant density gives a constant plus a linear combination of sine and cosine between consecutive breakpoints. For the primal these breakpoints are the atom and interval endpoints, their negatives, $0,\pi$, translated by $0,\pm p$ and folded. For the dual push each heading atom and band through the same three maps. Split at the resulting endpoints in $[0,\pi/2]$. If a margin has form $C+v\cdot e(u)$, test both endpoints. When $-v$ lies strictly in the sector, also test $C\ge0$ and $C^2\ge v\cdot v$. This exhausts all possible minima.

For reproducibility, in $X=\tan(\alpha/2)$ the two defining polynomials, in order, are
\[
\begin{aligned}
 9X^{12}-138X^{10}+263X^8-204X^6+263X^4-138X^2+9,&\quad .2747<X<.2748,\\
 X^8-48X^6+130X^4-72X^2+5,&\quad .2844<X<.2845.
\end{aligned}
\]
Represent $e(z)$ by $(X,1)/\sqrt{1+X^2}$, absorbing the reciprocal square root into $C,l$. Thus all sign tests are rational polynomial tests at a root. A zero is certified by a vanishing remainder. Nonzero signs use interval evaluation after 450 rational bisections and a derivative test of root uniqueness. The first example uses 14 primal and six dual sectors for each choice, the second nine and four. The sector tests give nonnegative masses, equal atom totals and equal band lengths, so weak duality proves both results.
\subsubsection{The second four-arc solution}
\begin{lemma}\label{lem:lowerfour}
There is a second four-arc construction for $t_4\le t\le t_D$. Its last slope is
\[
 t_D=0.60054563508875273595\ldots,\qquad
 \arctan t_D=30.98673819553088987887\ldots\dd .
\]
With the parameters below its exact length is
\[
                L=t\,[m+kv-(k-1)y-x]. \tag{5a}
\]
The last slope gives the pair
\[
 L(t_D)=0.68065543808184321874\ldots,\qquad
 \Area(t_D)=0.32406444608790148847\ldots .
\]
\end{lemma}

\begin{proof}
Keep $a=2\alpha$, $z=p/2$, $m=\sin a$, $k=2\cos\alpha$, $r=1/k$, $R=k/(1+k)$, $\kappa=(k-1)/(k+1)$ and the functions $B,T$ used in the two examples of algebraic directions. Set
\[
 w=z-a,\quad
 d=\alpha+\arccos\left(\cos\alpha\left[1-\frac{(3-t^2)(1-tm)}4\right]\right),
 \qquad v=d-z .
\]
Define two coordinates and a scalar residual by
\[
 \begin{aligned}
 C(x)&=\frac{k\cos v-\cos w+(1-r)\cos x}{k-r},\\
 S(x)&=\frac{k\sin v-\sin w-(1+r)\sin x}{k-r},\qquad
 F(t,x)=C(x)^2+S(x)^2-1,\\
 C_0^-&=\arctan t_D,\qquad F(t_D,0)=0 .
 \end{aligned}\tag{5c}
\]
The exact endpoint $t_D$ is the root of $F(t,0)=0$ in $(.60054,.60055)$. Use the unique $x\in[0,.03]$ with $F(t,x)=0$, and $y=\arcsin S(x)$. The equation for $\tan(x/2)$ is obtained by multiplying $F(t,2\arctan X)$ by $(1+X^2)^2$. In particular the selection is algebraic in directions.

We record the interval bounds and give the method of verification at the end of the proof. On $[.59445,.60055]\times[0,.03]$ we have $F_x,F_t<0$, $C,S>0$ and $F(t,.03)<0$. The signs of $F(t,0)$ at $.60054,.60055$ are $+,-$. At $t_4$ the angle $j$ of the first endpoint example gives $x=y=j-z$. Indeed the equation for $e(d)$ there gives
\[
        e(w)-ke(v)+(k-r)e(y)+re(x)-e(-x)=0
\]
after rotation by $-z$. The same $d$ satisfies $4(1-\cos d-t\sin d)=(3-t^2)(1-tm)$ and $0<j-z<.03$. These facts and strict decrease prove existence and uniqueness. On the solution $x'=-F_t/F_x<0$, $S_t-S_x F_t/F_x>0$. Thus $0\le x\le y<v<w$, with $x=y$ only at entry.

Put
\[
 \begin{aligned}
 l&=\frac{\cos x-\cos y}{\sin y\cos x+\kappa\sin x\cos y},&
 A&=\frac{1+\kappa l\sin x}{\cos x},&
 U(u)&=A\cos u+l\sin u .
 \end{aligned}
\]
Solve the linear equations $bB(d)=1+k-kU(v)$ and $T(a)=U(w)$, in that order, for $b,D$. Set $H=1-tD$. One has $U(y)=1$ and $U(-x)=1+r-rU(x)$. In particular $l\ge0$, $U(x)\ge1$ and $U'(y)<0$. Specify a continuous function $f$ on $[0,\pi/2]$ by
\[
\begin{array}{rll}
 f(s)=T(s)&0\le s\le a,&\\
 f(z-u)=U(u)&-x\le u\le w,&\\
 f(z+u)=1+r-rU(u)&x\le u\le y,&\\
 f(z+u)=1+k-kU(u)&y\le u\le v,&\\
 f(s)=bB(s)&d\le s\le\pi/2.&
\end{array}
\]
In height units the half-path travels along decreasing bearings. Start at $(-b,0)$. Traverse straight lengths $R$ times the four entries below, at the indicated bearings. Between $d$ and $z+y$ follow an arc of radius $k$, and between $z+y$ and $z+x$ one of radius one. A sweep from $u$ to $u'$ of radius $\rho$ adds $\rho[n(u')-n(u)]$.
\[
\begin{array}{c|l}
d&bB'(d)+kU'(v)\\
z+y&(r-k)U'(y)\\
z+x&(1+r)A\sin x+(1-r)l\cos x\\
a&-U'(w)-T'(a)
\end{array}
\]
Add the horizontal top of length $2D$ and the reversed reflection. 

The right panel of the second row of Figure 2 shows the second four-arc construction at \(\alpha=30.85^\circ\). Although both four-arc constructions contain two circular arcs on each arm, they differ in the order of their straight and curved pieces. In particular, the corner occurring between the circular pieces in Four arcs I is replaced by a corner after the circular pieces in Four arcs II.

To verify the endpoint, let $\ell=R(f''+f)$ in the open tangent interval, including jumps. Its atoms are precisely these four lengths and its densities are the stated radii. Hence
\[
 R(f(s)-bB(s))=\int_{\beta>s}\sin(\beta-s)\,d\ell(\beta).
\]
Both sides have the same second derivative plus value in distributions and vanish beyond $d$. Comparing sine and cosine coefficients below $a$ gives horizontal displacement $b-D$ and vertical displacement $H$. Thus $\mu=D\delta_0+\ell$ in (2).

Here are the heading checks. Write $h(s)=\int f_0(s,\beta)\,d\mu(\beta)$, where $f_0$ denotes the original maximum in (2). For $0\le s\le\pi$,
\[
 h(s)=b\sin s+\int_{\beta>s}\sin(\beta-s)\,d\ell(\beta).
\]
In particular $h(s)=D\sin s+H\cos s$ below $a$. On $[a,p-a]$ the response in (2) is $R[f(s)+rf(p-s)]$, by substitution and $R[B(s)+rB(p-s)]=2\sin s$. For $u\in[v,w]$ the two responses at $z\mp u$ are $(kU(u)+bB(z+u))/(k+1)$ and its interchange. The first equals one at $v$ and exceeds one at $w$. Sine interpolation proves the inequality throughout. Since $U\le1$ there, the interchanged expression is at least as large. On $[y,v]$ the responses are $1,k-(k-1)U$, and on $[x,y]$ they are $1+(1-r)(U-1),1$. These satisfy the tests since $U$ decreases after $y$ and is at least one between $x$ and $y$ by interpolation. On the central interval $[-x,x]$ both responses are sinusoids with sufficient endpoint values.

For $[0,\alpha]$ test the top point and the bottom endpoints. The endpoint responses are $1+t(b-D)$ and $\cos\alpha+b\sin\alpha$. On $[\alpha,a]$ and $[p-a,\pi/2+\alpha]$ use the same contact formulas as at the nearer end of the paired range, extended by the top point below $a$ and by the bottom above $d$. At $\pi/2+\alpha$ the bottom value in the high companion is at least the top value since $b>D$. From here to $p$, and from $p$ to $\pi$, use the bottom for the main term and the two top contacts for the companions. The resulting endpoint values at $\pi/2+\alpha,p,\pi$ are respectively
\[
 b\cos\alpha+r[D+D\cos a+H\sin a],\qquad
 b\sin\alpha+r[H+D\sin a+H\cos a],\qquad 1 .
\]
The middle value equals $\cos\alpha+b\sin\alpha$. Sine interpolation finishes these intervals.

For the reverse inequality use mass $m$ at $\pi$ and a continuous part $\lambda$ of densities $k$ on $[z-v,z-y]$ and one on $[z+x,z+y]$. Put $\nu=\lambda+r(p-\cdot)_\#\lambda$, where the second term uses reflection, $S_1=\int\sin u\,d\lambda$ and $C_1=\int\cos u\,d\lambda$. On $[a,z+x]$ the density of $\nu$ is successively $0,k,r,0$, with breaks $z-v,z-y,z-x$. The vector identity above says exactly that the sine and cosine moments of $d\beta-d\nu$ vanish across this gap, by integration of $e'$. On $[z+x,d]$ the density is one. Thus
\[
 (3S_1+tC_1)/2=\cos a-\cos d,\quad
 (C_1+tS_1)/2=\sin d-m,\qquad 2S_1=1-tm .
\]
The last equality follows by subtraction and the equation for $d$. The dual response at $\beta$ is
\[
 K(\beta)=2S_1\cos\beta+m\max(t\cos\beta,\sin\beta)
       +\int_{s<\beta}\sin(\beta-s)\,d\nu(s).
\]
It is $\cos\beta$ up to $\alpha$ and $\cos(\beta-a)$ up to $a$. Hence $1-K$ has zero value and derivative at $a$ and, by the two moments, at $z+x$. Integrate $(1-K)''+(1-K)=1-\nu'$ inward from either end to the band of density $k$. The sine kernel is nonnegative. Inside that band $1-K+k-1$ is sinusoidal and at least $k-1$ at both ends, so $K\le1$. On $[z+x,d]$ it is identically one and beyond $d$ it is $\cos(\beta-d)$. Every charged heading is tight, as is the dual response on the support of $\mu$. Interchanging integrals proves equality in (2) and gives (5a).

The interval verification splits the stated slope rectangle into 1,600 equal slabs, tests the derivative signs, then intersects the $x$ interval with six successive interval Newton images. Every zero survives each intersection by the mean value theorem. The checked strict inequalities on these smaller boxes are $v>y$, $w>v$, $d<\pi/2$, $0<D<b$, $H>0$, $b>\tan(\alpha/2)$, $A>0$, $U'(y)<0$, positivity of the first and last listed jumps, $kU(w)+bB(z+w)>k+1$ and the first of the three final endpoint values exceeding one. The equality at $t_4$ is checked by polynomial reduction. The other two jumps have their signs from $r<1<k$, $x,l\ge0$ and $U'(y)<0$.
\end{proof}

The endpoint in Lemma~\ref{lem:lowerfour} is specified by a polynomial of degree 21 in $Y=\tan^2(\alpha/2)$. In descending order its coefficients are
\[
\begin{aligned}
 (&49,-4299,211314,-4837710,60251729,-468314019,\\
 &2481374072,-9309143496,24353210434,-40884849302,\\
 &32513902988,21918200012,-92970919286,120918657698,\\
 &-90711628360,42860607480,-12878883347,2410212609,\\
 &-268208686,16247890,-438587,2401).
\end{aligned}
\]
Select $.2771<\sqrt Y<.2773$ and take $\alpha=2\arctan\sqrt Y$. Indeed $F(t,0)=0$ gives $\lVert ke(d)-e(p-a)+(1-r)e(z)\rVert^2=(k-r)^2$. Use $e(z)=(\sqrt Y,1)/\sqrt{1+Y}$ and the displayed cosine for $d-\alpha$. Clearing the two square roots by multiplying conjugates and removing factors with no root in the interval gives the polynomial above. Exact real-root counting by Sturm division verifies that just one root survives in the isolator.

\begin{figure}[p]
\centering\includegraphics[width=.99\linewidth]{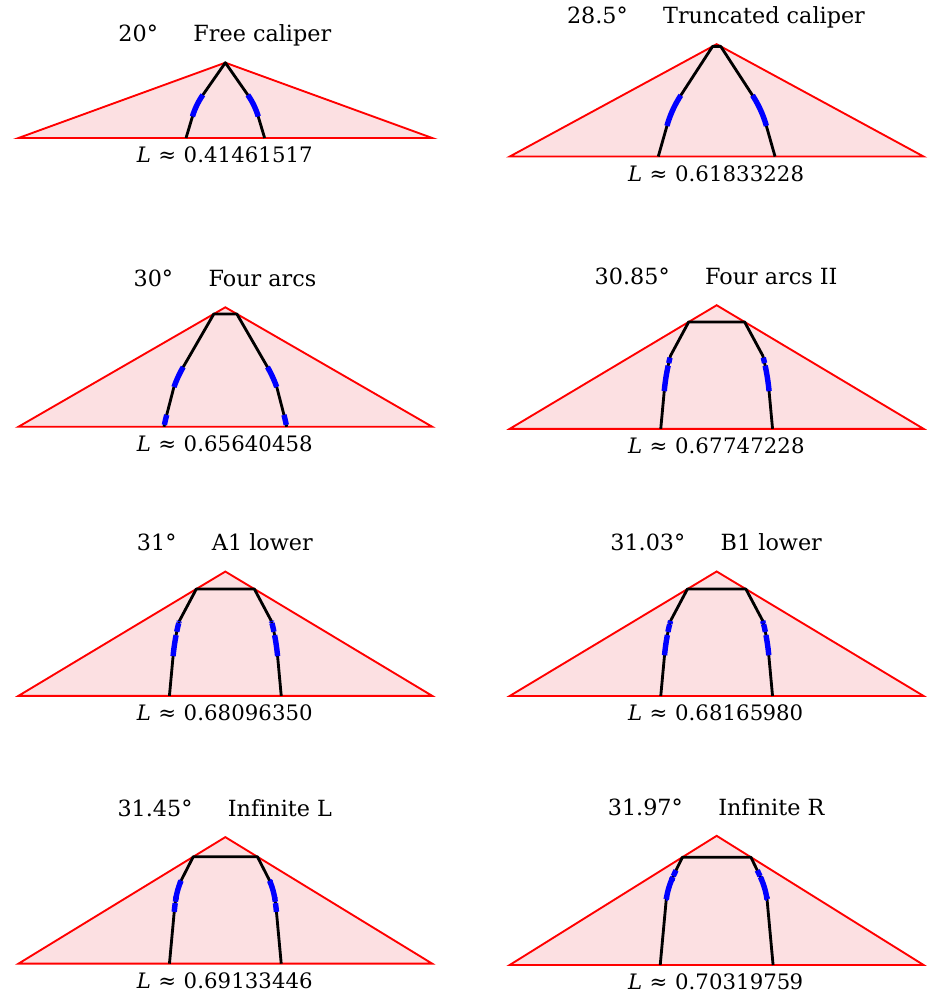}
\caption{The calipers, two four-arc constructions and four members of the contact family. The last two rows illustrate $A_1^-,B_1^-,\mathcal L,\mathcal R$. Blue portions are circular, black portions straight. }\label{fig:atlas1}
\end{figure}

\begin{figure}[ht]
\centering\includegraphics[width=.99\linewidth]{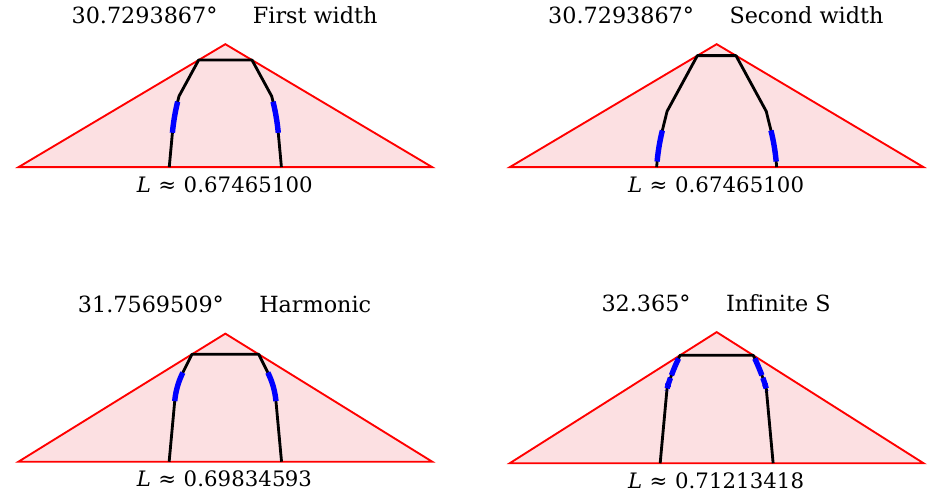}
\caption{The first row gives two optimal widths at $\theta_3$. Below are the harmonic path and a member of the infinite family with a positive outer arc.}\label{fig:special}
\end{figure}

\subsection{The two sequences of contact changes}\label{app:contacts}
A single angle interval in the length comparison (2) contains two infinite sequences of different optimal constructions. We give one system for all their members. The subscripts $-$ and $+$ indicate the lower and upper sequences. The symbols $F_*,M_*,X_*,S_*$ denote angles, in that order. The symbol $F$ without a star still denotes a vertex. We use $A_N^\pm,B_N^\pm$ for the two ways in which a sequence of $N+1$ layers can end. A layer consists of a vertex and the circular pieces required by the two tests at opposite offsets from the middle bearing.

\begin{theorem}\label{th:cascade}
On $[\theta_3,\theta_4]$ the order of the constructions in Table~\ref{tab:law} is strict after shared ends are identified. For $N\ge1$,
\[
 C_{N-1}^-<R_N^-<C_N^-\ \longrightarrow F_*,
 \qquad C_{N-1}^+>R_N^+>C_N^+\ \longrightarrow S_* .
\]
Every row attains the unrestricted infimum. From $F_*$ to $S_*$, except at $M_*$, every optimizer has infinitely many exposed circular subarcs. At every $R_N^\pm$, $N\ge1$, both $L(\tan\alpha)$ and $\Area(\tan\alpha)$ fail to be real analytic. In particular no finite partition into intervals of real analyticity gives either graph.
\end{theorem}

\subsubsection{Geometry and the cost of a layer}
Use height units, $k=2\cos\alpha$, $r=1/k$, $R=k/(k+1)$, $\kappa=(k-1)/(k+1)$, $p=\pi-\alpha$, $z=p/2$. Identify $e(u)$ with $\exp(iu)$, $n(u)=ie(u)$ and write $A\cdot B=\Re(\bar A B)$. Use $b$ for half the base span of the path, $D$ for half its top segment, and $M$ for a downward force. Put
\[
\begin{aligned}
 F&=0,\quad T=2b,\quad P=b-D+i(1-tD),\quad C=b(1+it)/(1-r^2),\\
 O(Y)&=T-re(-\alpha)\bar Y,\quad J(Y)=ke(-\alpha)(T-\bar Y),\quad
 K=T+e(2\alpha)(T-P).
\end{aligned}
\]
The left arm goes from $F$ to $P$ in decreasing tangent order. Cross horizontally to $T-\bar P$ and traverse the reversed reflection. If $X,Y$ are the left contacts for $u,p-u$, the two payments in (1) are
\[
 E(u)=n(u)\cdot(X-O(Y)),\qquad E(p-u)=r n(u)\cdot(X-J(Y)). \tag{C1}
\]
Indeed, insert $X,T,T-\bar Y$ in the three support projections and interchange the two left contacts for the paired heading. The high companion is on the bottom since the active bearings belong to $(\alpha,\pi/2)$. For fixed witnesses these expressions always give lower bounds.

Let $\varepsilon=-1$ on the lower sequence and the continuing infinite branch $\mathcal L$, and $+1$ on $\mathcal R,\mathcal S$ and the upper sequence. Put $\varepsilon_i=(-1)^i\varepsilon$, and set
\[
 \beta_i=z+\varepsilon_i\delta,\quad \theta_i(u)=\beta_i+\varepsilon_i u,
 \qquad \phi_i(u)=p-\theta_i(u).
\]
Here $\theta_i(u)$ is a bearing, whereas an unsubstituted $\theta_j$ in Tables~1--2 is a base angle. Take
\[
 w_i>v_i>y_i\ge w_{i+1},\quad
 U_i(u)=(1+b_i)\cos u+l_i\sin u,\quad
 G_i=C+R[(1+b_i)n(\beta_i)-\varepsilon_i l_i e(\beta_i)] .
\]
The last inequality is strict before a terminal. For a finite chain put $\delta=0$ and $(w_{N+1},v_{N+1})=(x,-x)$. At an infinite end all three offsets tend to zero. In the following array the image of an interval is used irrespective of the order of its endpoints.
\begin{center}\small\strutrow
\begin{tabular}{@{}lll@{}}\hline
Bearings on the left arm & Contact or centre & Radius\\\hline
$[c,d]$ if $c<d$ & $O(P)$ & $1$\\
$\theta_i([v_{i+1},w_i])$ & vertex $G_i$ & $0$\\
$\phi_i([y_i,v_i])$ & $J(G_i)$ & $k$\\
$\phi_i([w_{i+1},y_i])$ & $O(G_i)$ & $1$\\
$[z-\delta,z+\delta]$ if $\delta>0$ & $C$ & $R$\\\hline
\end{tabular}
\end{center}
At bearing $u$ take the centre plus the radius times $n(u)$. Sort in decreasing bearing, connect adjacent points by common tangents, and delete zero spans. In unit-base length the formula is
\[
 \mathcal J=t\left[\frac{M}{2}+d-c+2R\delta+
   \sum_{i=0}^{N}\left\{ k(v_i-y_i)+y_i-w_{i+1}\right\}\right]. \tag{C2}
\]
The sum is infinite on $\mathcal L,\mathcal R,\mathcal S$, and empty at $M_*$. The suffix or superscript of $\mathcal J$ selects the same system as the path. Only the dual work, proved below, permits summing the charged angles in place of measuring all straight links.

The last two rows of Figure 2 illustrate representative members of the contact family. The finite constructions \(A_1^-\) and \(B_1^-\), at \(31^\circ\) and \(31.03^\circ\), contain six and eight circular arcs, respectively. The constructions at \(31.45^\circ\) and \(31.97^\circ\) belong to the infinite branches \(L\) and \(R\). The infinite sequences of increasingly short straight and circular pieces are necessarily truncated in the graphical representations.

\subsubsection{The equations inside the arm}
For every layer impose the two real equations
\[
 e(w_i)-e(v_{i+1})=r[e(y_i)-e(w_{i+1})]+k[e(v_i)-e(y_i)]. \tag{C3}
\]
For $i\ge1$ impose the following identity of two sinusoidal coefficients,
\[
 U_{i-1}+kU_i=(k+1)Q_i,\qquad
 Q_i(u)=\frac{\cos(u-(w_i+v_i)/2)}{\cos((w_i-v_i)/2)}. \tag{C4}
\]
It says that the fixed contacts $G_i,G_{i-1}$ give unit payment at the two ends $v_i,w_i$. For an ordinary layer and for terminal B impose $U_i(y_i)=1$, $l_i<\sin y_i$. In fact $O(C)=J(C)=C$, and direct substitution gives
\[
 n(\phi_i(u))\cdot(O(G_i)-J(G_i))=(k-1)U_i(u).
\]
The contact at $y_i$ therefore selects the change of radius, and $U_i'(y_i)=(l_i-\sin y_i)/\cos y_i<0$ determines the direction of the connecting link.

At a finite end write $V_*(u)=(1+b_N)\cos u+\kappa l_N\sin u$. In type B let $\sin x=\xi\sin y_N$, $0\le\xi\le1$, and impose $V_*(-x)=1$. In type A put
\[
 \eta=\arcsin(k\sin h),\quad x=y_N=(\eta-h)/2,\quad
 w_N=(3\eta+h)/2,\quad v_N=(\eta+3h)/2,\quad V_*(x)=1. \tag{C5}
\]
For type A, (C3) holds because the two chords have a common middle bearing and the ratio of their half-span sines is $k$. For $0\le\xi\le1$ the two terminal parametrizations are
\[
\begin{array}{c@{\qquad\quad}c}
 \mathrm{A}\ (N\ge1),\quad x=y_N&
 \mathrm{B}\ (N\ge0),\quad \sin x=\xi\sin y_N\\[5pt]
 \displaystyle l_N=\frac{(\xi-1)\sin y_{N-1}}{k(1+\cos y_{N-1})}
 &\displaystyle l_N=\frac{\cos x-\cos y_N}
 {\sin y_N\cos x+\kappa\sin x\cos y_N}.
\end{array}\tag{C5a}
\]
On A the parameter fixes $l_N$ and the equation $V_*(x)=1$ fixes $1+b_N$. In particular $l_N<0$ for an interior parameter. The depth-zero A branch is parametrized separately by $h$ in (7). On B the equations are
\[
 (1+b_N)\cos y_N+l_N\sin y_N=1,\qquad
 (1+b_N)\cos x-\kappa l_N\sin x=1 .
\]
Multiply by $\cos x$ and $\cos y_N$, respectively, and subtract. This gives precisely the B quotient in (C5a). Its denominator is positive for $0\le x\le y_N<\pi/2$, $y_N>0$, and the numerator is positive for $x<y_N$. Thus the unit arc is present on B for $\xi<1$. The two signs needed for feasibility follow without a numerical test,
\[
 U_N(x)-1=
 \begin{cases}
 (1-\kappa)l_N\sin x\le0&\text{on A},\\
 (1+\kappa)l_N\sin x\ge0&\text{on B}.
 \end{cases}
\]
At $\xi=1$ both types have $l_N=0$. At $\xi=0$ the B terminal agrees with the collapsed A terminal at the next depth. More explicitly, writing each branch symbol as a function returning its base angle,
\[
 R_N^\pm=A_N^\pm(1)=B_N^\pm(1),\quad
 C_N^\pm=B_N^\pm(0)=A_{N+1}^\pm(0)\qquad(N\ge1).
 \tag{C5b}
\]
The second identity also holds for $N=0$. Appendix~\ref{sec:numerics} proves the matching of the selected solutions.

The first members of the indexed junction sequences \(C_N^\pm\) and \(R_N^\pm\) are listed numerically in Table 2. The \(C_N^\pm\) junctions correspond to the closing of a central gap, whereas the \(R_N^\pm\) junctions mark a change of terminal type. Equation (C5b) specifies these junctions for every depth, including those beyond the explicitly tabulated numerical entries.

Figure 4 illustrates the successive finite-layer constructions generated by the terminal equations (C5)–(C5b). In the lower sequence, the paths \(A_2^-\) and \(B_2^-\), illustrated at \(31.043^\circ\) and \(31.046^\circ\), contain ten and twelve circular arcs, respectively. The number of circular pieces increases without bound as the lower sequence approaches \(F_*\).

\subsubsection{Outer contacts and the four intervening angles}
Write $A=\theta_0(v_0)$, $\tau=\tan((w_0-v_0)/2)$ and set
\[
 \begin{array}{c|ccc}
 &G_{-1}&a& c\\\hline
 - & F &\theta_0(w_0)=2\alpha &\phi_0(v_0)=d\\
 + & P &\phi_0(v_0)&\theta_0(w_0)
 \end{array}
 \qquad Q=G_0-O(G_{-1}).
\]
In both cases require $n(A)\cdot Q=1$. The remaining conditions are
\[
\begin{array}{ll}
 -: & n(a)\cdot(P-G_0)=0,\quad \sigma=-\varepsilon e(A)\cdot Q-\tau\ge0,\\
 \mathcal R: &a=2\alpha,\quad c=d,\quad n(d)\cdot G_0=0,\quad \sigma\ge0,\\
 \mathcal S,\text{ upper finite}:&
 G_0=O(P)+n(A)-\tau e(A),\quad n(d)\cdot O(P)=-1 .
\end{array} \tag{C6}
\]
Here $\sigma$ has the same definition in both signs. The vector equation includes the first scalar equation. For force balance define
\[
\begin{aligned}
 C_p&=e(p-c)-e(p-d),\quad J_*=e(d)-e(a)+r C_p,\quad
 I=\frac{J_*+r e(p)\overline{J_*}}{1-r^2},\\
 0&=e(d)-iM/2+r e(\alpha)\bar I,\qquad
 0=1-\cos a-Mt/2+r\Re C_p . 
\end{aligned}\tag{C7}
\]
For $a=2\alpha,c=d$ take $M=2\sin a$. Substitution reduces the balances to
$\cos d+t\sin d-\tfrac12+\cos(4\alpha)/k^2=0$.
For $B_0^-$ these are precisely the equations of Lemma~\ref{lem:lowerfour}, with $m=M/2$. For $B_0^+$ use (C3), (C6), (C7) and the B end with no preceding layer. Its exit $R_0^+=\theta_4$ has $l_0=0$ and agrees with the terminal (7). In (7) the upper tangent bearing is denoted by $b$ instead of $d$ and the half-width by $B$. Indeed (C5) gives the same $a,c$ and the fixed central test at $x$. Here $e(z)\cdot(G_0-O(G_0))=-\kappa l_0$, so $\chi=0$ is exactly the joining condition.

On the infinite negative side $\mathcal L$ the input is $q=\sin w_0$ with $\delta=z-2\alpha-w_0$. On $\mathcal R$ use the same input and $\delta=z-2\alpha-v_0$. On $\mathcal S$ take $q=\sin\delta$. The following prescriptions include the accumulation angles.
\[
\begin{array}{rll}
 F_* & \delta=0\text{ on }\mathcal L & q=0.214375655127\ldots\\
 M_* & q=0\text{ on }\mathcal L,\mathcal R & d=p-2\alpha\\
 X_* & \sigma=0\text{ on }\mathcal R & q=0.186819360817\ldots\\
 S_* & \delta=0\text{ on }\mathcal S & \sin w_0=0.187363375561\ldots
\end{array}\tag{C8}
\]
At $M_*$ all offsets vanish. Substitution gives $(2c_0+1)\cos(3\alpha)+\cos(4\alpha)+c_0=0$ for $c_0=\cos\alpha$. Hence
\[
 M_*=\arccos c_0,\qquad
 16c_0^4+4c_0^3-14c_0^2-2c_0+1=0,\quad .85028<c_0<.85029.
\]
Substituting the vanishing offsets into (C2) gives
\[
 L(\tan M_*)=\tan M_*\,\big[\sin(2M_*)+R_c(\pi-5M_*)\big].
 \tag{C8a}
\]
The polynomial for $c_0$ increases through zero on the indicated interval. At $X_*$ equality in the slack implies $n(c)\cdot Q=1$ as well. The equation $n(c)\cdot G_0=0$ now gives $n(d)\cdot O(P)=-1$ with $d=c$. Thus the new arc has zero initial width and $\sin\delta=0.002701302764\ldots$.

The lower-right panel of Figure 3 illustrates the infinite branch \(S\) at \(\alpha=32.365^\circ\). Beyond \(X_*\), an additional outer circular arc has positive angular span, distinguishing this construction from the preceding infinite branch \(R\).

The remaining rows of Figure 4 illustrate the finite constructions on the upper side of the accumulation angle \(S_*\). As the base angle increases away from \(S_*\), the displayed sequence passes through \(B_2^+\), \(A_2^+\), \(B_1^+\), \(A_1^+\), and \(B_0^+\), with fourteen, twelve, ten, eight, and six circular arcs, respectively. The two examples of \(B_0^+\), at \(32.55^\circ\) and \(32.74^\circ\), illustrate the continuous variation of the geometry within the same construction branch.

\begin{figure}[p]
\centering\includegraphics[width=.99\linewidth]{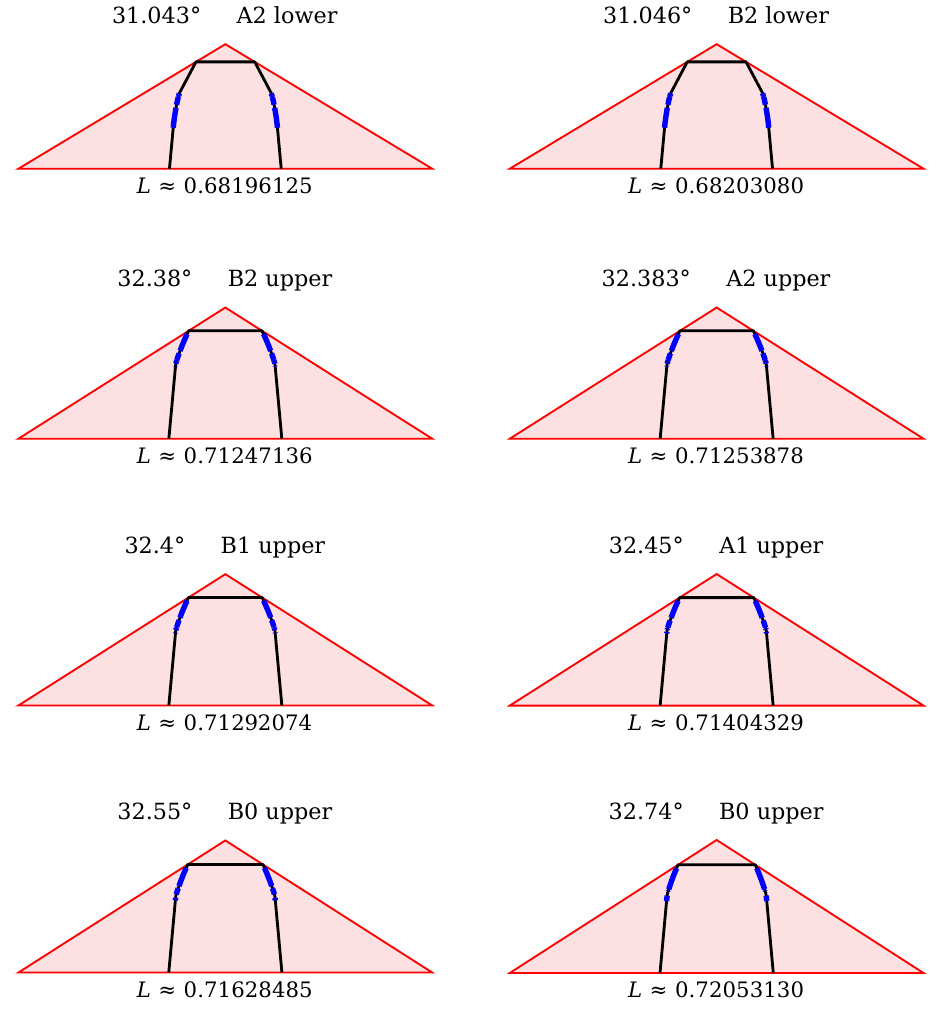}
\caption{Finite layers near the two accumulations. The first row shows ten and twelve arcs. In the remaining rows the number decreases as the base angle increases. A pair of very short arcs may appear as one line at this scale.}\label{fig:deep}
\end{figure}

\subsubsection{Feasibility and matching work}
The interval proof in Appendix~\ref{sec:numerics} establishes the orders and signs used here. For $v_i\le u\le w_i$ let $P_i,S_i$ be the two payments from $G_i,G_{i-1}$ with $P_i$ at $\theta_i(u)$. By (C1),
\[
 kP_i-S_i=(k-1)U_i,\qquad
 P_i=\begin{cases}Q_i&i\ge1,\\
 \cos(u-v_0)+(\tau+\sigma)\sin(u-v_0)&i=0 .
 \end{cases}
\]
Use $\sigma=0$ on the outer-arc branch. Thus $P_i\ge1$. The inequality $U_i<1$ above $y_i$ follows from the switch derivative and the short span. In terminal A, $U_N(x)-1=(1-\kappa)l_N\sin x\le0$ and $U_N$ decreases thereafter. Hence $S_i\ge1$. On the radius-$k$ piece the two tests are $1$ and $k-(k-1)U_i$. On the unit piece they are $1$ and $1+(1-r)(U_i-1)$. At its inner end (C4) gives $U_i(w_{i+1})=k+1-kU_{i+1}(w_{i+1})\ge1$. At the B end use $U_N(x)-1=(1+\kappa)l_N\sin x\ge0$. Sine interpolation gives the required sign throughout. The central test $V_*$ passes at $\pm x$ by the sign of $l_N$ and hence between them. The common arc has two equalities since $O(C)=J(C)=C$. On $[c,d]$ the companion inequality is $n(u)\cdot(O(P)-J(P))\ge k-1$. At $c$ this follows from the adjacent fixed tests, and at $d$ it is one of the endpoint bounds.

The proposed contacts have the asserted order on the hull. At each change of radius the signed tangential separation is $-(k-1)U_i'(y_i)$. At $w_i,v_i$ the slopes of $Q_i$ have magnitudes $\tan((w_i-v_i)/2)$. Differentiating the two projections in (C1) gives the two link lengths equal to this number and $k$ times this number. At $v_0$ use $k(\tau+\sigma)$ and the other outer links have the positive projections in Appendix~\ref{sec:numerics}. At the finite central gap the derivative of the tight central test into the gap is nonnegative by its endpoint inequalities. The derivative jump equals the length of the tangent times its weight in the moving test, since $n'=-e$. This verifies also the final link. Closing by the bottom now gives one monotone turn. At infinite depth successive sine scales decrease by a factor below $.13$ after the first step. Thus the links and arc lengths are summable, and $G_i$ on the two subsequences tends to $C+Rn(z\pm\delta)$. Closure and the support relations pass to the limit.

For the third moving window at $\pi+\alpha-u$ it suffices to test $n(u)\cdot(P-K)\ge k$ at $a,d$ and interpolate. These witnesses are valid lower bounds even if another contact gives larger support. Every remaining fixed interval has sinusoidal payment, with additional possible breaks $0,\alpha,p,\pi$. The corresponding lower bounds are $1+t(b-D),\cos\alpha+b\sin\alpha,\cos\alpha+b\sin\alpha,1$. They suffice because $b>D$ and $b>\tan(\alpha/2)$. This proves (1).

Give the positive headings the density $\lambda$ below and place mass $M/2$ at $\pi$ in the dual of (2).
\[
\begin{array}{c|cccc}
\text{band}&[c,d]&\theta_i([y_i,v_i])&\phi_i([w_{i+1},y_i])&[z-\delta,z+\delta]\\\hline
\lambda&1&k&1&R
\end{array}
\]
Zero spans contribute nothing. All these tests are tight. Put $\rho(u)=\lambda(u)+r\lambda(p-u)$, extending by zero. On $[a,d]$ the density $\rho$ is one on the circular intervals. On a vertex interval its successive values in increasing offset are $0,r,k,0$ with breaks $w_{i+1},y_i,v_i$. By (C3) the moments of $(1-\rho)n$ integrate to zero across each entire vertex interval. The additional band $[p-d,p-c]$ has density $r$ when $d>c$. Consequently $\int n(u)\lambda(u)\,du=I$ by (C7), since its moment minus $r e(p)$ times its conjugate is $J_*$. Absolute convergence justifies grouping all complete intervals.

Let $Y$ be one minus the dual response at tangent $\beta$. With $S_1=-\Re I$ the kernel gives, for $0\le\beta\le\pi/2$,
\[
 1-Y=2 S_1\cos\beta+\frac M2\max(t\cos\beta,\sin\beta)
                  +\int_{u<\beta}\sin(\beta-u)\rho(u)\,du .\tag{C9}
\]
Indeed $f(u,\beta)=\sin u\cos\beta+[\sin(\beta-u)]_+$ on the folded interval. The high companion contributes only its first term. The real balance at $d$ gives $Y(d)=Y'(d)=0$ together with the imaginary balance, and the last equation in (C7) gives $2S_1+Mt/2=1$ by substitution. Hence $Y=1-\cos\beta$ below $\alpha$, and $Y=1-\cos(\beta-d)$ above $d$. On $(\alpha,d)$ it solves $Y''+Y=1-\rho$. Both data vanish on circular intervals and are restored at the opposite end of every complete gap by (C3). This holds through accumulation points by absolute convergence. Integrating with the positive sine kernel from the two ends gives $Y\ge0$ on the outer zero and $r$ portions. On the intervening $k$ portion, $Y+k-1$ is sinusoidal with endpoints at least $k-1>0$. It exceeds $k-1$ in the interior. Thus $Y>0$ inside every open gap. On $(\alpha,a)$ integrate backwards from $a$ with $\rho\le r$.

The dual inequality is proved and equality holds on every arc and straight tangent, including the top. The primal and dual integrals agree by interchange of integration. This gives (C2) and, by the unrestricted comparison of Section~\ref{sec:arch}, global optimality.

\subsubsection{What equality forces on arbitrary paths}
For clarity we prove the stronger assertion about all optimal paths. Reflect the positive density onto negative bearings, give $\pi$ mass $M$ and denote the resulting measure by $\nu$. Write $\omega$ for the sum of its translates by $0,p,-p$ with weights $1,r,r$. With $P_*=2\mathcal J/t$ and $\mu_K=h''+h$ on the bearing circle, we have
\[
 \operatorname{per}K-P_*=\int Y\,d\mu_K+\int(E-1)\,d\nu .\tag{C10}
\]
To see this, let $S(\beta)$ be the sum of the left forces with bearings above $\beta$, including half the bottom force. Extend $Y=1+e(\beta)\cdot S(\beta)$ to $0<\beta<\pi$ and reflect evenly. This agrees with (C9) by vertical balance. Above $d$ the high forces are in the third quadrant of force directions. Deleting them decreases both component magnitudes from $S(d)=-e(d)$, hence $Y>0$ there and $Y(\pi)=1$. Differentiation gives $Y''+Y=1-\omega$ as distributions, including the jumps at $\pm\alpha$ and $\pi$. For polygons $\mu_K$ puts each edge length at its bearing. Inscribed approximation gives weak convergence of these measures by uniform convergence of supports, first testing against smooth functions and using the bounded total masses $\int h$. In particular $\mu_K$ is positive, with total mass the perimeter and atom at a face equal to its length. Test the distribution identity against $h$ by smoothing on the circle and passing to the limit to obtain (C10).

Approximate an optimal path by the perturbed, reordered polygons of Section~\ref{sec:reduction}. The small cut has a strict cost surplus. For the other cut, exterior prefixes have norm at most $(1+2r)\int\lambda < .66$, since $I\cdot n(z)/.94<.30$ and $t<.66$. They exclude the $\alpha$ atom and the bottom load. Applying (3) shows that the combined exterior length $s_j$ satisfies $.34s_j\le\ell_j-P_*$ and tends to zero, where $\ell_j$ is the height-one traversal length. Align the cuts and pass to a convergent subsequence of rigid motions and bottom lengths $W_j\to W$. Each skipped block lies in a disk of radius $s_j$ about its bottom endpoint. Its boundary chain has length at most $2\pi s_j$ by perimeter monotonicity, and changing the adjacent chord costs at most $s_j$. Thus $\operatorname{per}K-W=P_*$ and $\mu_K(\{\pi\})\ge W$ for the aligned limiting hull. Equation (C10) forces equality in the latter inequality, zero curvature in each open gap and $E=1$ on the support of $\nu$.

On a charged open interval, applying $1+\partial_u^2$ to (1) at equality yields
\[
 d\mu_K(u)+r\,d\mu_K(u+p)+r\,d\mu_K(u-p)=du .
\]
The high companion has zero curvature. On a $k$-band the direct bearing is in a gap, so the opposite moving contact has density $k$. On a unit band the companion lies in the gap, forcing density one. The two equations on the common band force both densities to be $R$. Where $h''+h=\rho_0$ with constant density, $h=\rho_0+n\cdot C_0$, so every point of the exposed arc is a unique supporting point. Compactness of the trace forces it to visit that point. Alternate indices on one side of the central band give infinitely many positive radius-$k$ arcs separated by open gaps. A finite concatenation of circles and segments has only finitely many support pieces, since its finitely many endpoint and circle expressions have finitely many pairwise crossings after identical expressions are merged. This proves the asserted necessity of infinitely many arcs away from $M_*$.

The increasing geometric complexity illustrated by Figures 2 and 4 is therefore not merely an artifact of the chosen construction. Within the infinite-contact interval, except at the harmonic angle \(M_*\), every minimizing path must contain infinitely many exposed circular subarcs. Consequently, no fixed finite number of straight links and circular arcs suffices to describe all minimizing paths in this interval.

The finite and infinite component counts associated with these constructions are summarized in Table 3. The equality conditions established above show that the infinite arc counts on \(L\), \(R\), and \(S\) are necessary for every optimizer in the corresponding angle intervals.

\subsubsection{Why the two graphs cannot have a finite analytic partition}\label{sec:obstruction}
Fix a sign and a finite $N\ge1$. The nonsingular local systems and the simultaneous inverse bound in Appendix~\ref{sec:numerics} give a real analytic continuation of type A in $\xi$ through $1$. By the nonzero slope derivative we may use the slope itself as a local coordinate. Write $\lambda_A,M_A$ for the continued charges and
\[
 D_A(t)=t\left(M_A/2+\int\lambda_A(u)\,du\right)
\]
for their value. Here $\lambda_A$ denotes only the continuous part. At the junction $x=y_N>0$. Immediately beyond it (C5a) makes $l_N>0$. We use no primal feasibility of the continued path.

Dual feasibility after continuation.
For a fixed depth the positive spans and the separating strict inequalities at the join persist on a sufficiently small neighborhood. The equality $y_N=w_{N+1}=x$ holds identically on the continued A branch. Thus its last unit band remains empty. The density table before (C9) still defines a nonnegative measure, as $M_A>0$. We verify the slack anew, since continuity of a function that vanishes on intervals would not give its sign.

Put $\rho_A(u)=\lambda_A(u)+r\lambda_A(p-u)$ as before. On the vertex interval of layer $i$ pull back by $\theta_i$ to the increasing offset $v_{i+1}\le u\le w_i$. The successive density values are $0,r,k,0$, with separating offsets $w_{i+1},y_i,v_i$. For $f_i(u)=1-\rho_A(\theta_i(u))$ the complex moment is
\[
 \begin{aligned}
 i_{\mathbb C}\int_{v_{i+1}}^{w_i} f_i(u)e(u)\,du
 &=e(w_i)-e(v_{i+1})-r[e(y_i)-e(w_{i+1})]\\
 &\quad-k[e(v_i)-e(y_i)]=0 ,
 \end{aligned}\tag{C11}
\]
where $i_{\mathbb C}=\sqrt{-1}$. This is (C3), with no use of the sign of $l_N$. Rotation and, for a reversed offset, complex conjugation give both zero real moments on the physical interval. The density equals one on the remaining circular intervals of $[a,d]$. The only additional contribution is $r$ on $[p-d,p-c]$ when $d>c$. In this case $\alpha<p-d<p-c<a$, because $d<\pi/2$, $2\alpha<\pi/2$ and $w_0>v_0$ on the upper branch. If $I_A=\int n(u)\lambda_A(u)\,du$, summing (C11) gives
\[
  I_A-r e(p)\overline{I_A}
   =\int n(u)\rho_A(u)\,du=e(d)-e(a)+r C_p=J_* .
\]
Since $0<r<1$, solving this real linear equation gives exactly $I$ in (C7). In particular $S_1=-\Re I_A$ still satisfies $2S_1+Mt/2=1$ with $M=M_A$. Also
\[
 2S_1+J_*+i_{\mathbb C}M/2
       =-r e(\alpha)\overline{I_A}+i_{\mathbb C}M/2=e(d).
\]
The first equality uses $2r\cos\alpha=1$ and the second is (C7). Above $d$ the cosine and sine coefficients of the response in (C9) are the real and imaginary parts of this last vector. Hence $Y=1-\cos(\beta-d)$ there, giving $Y(d)=Y'(d)=0$. Below $\alpha$ the response is $\cos\beta$.

On $(\alpha,d)$, $Y''+Y=1-\rho_A$, with $Y,Y'$ continuous. Starting at $d$, zero data propagate across each interval of density one. Across a gap $[l,h]$ with $f=1-\rho_A$, zero data at $h$ give
\[
 Y(\beta)=\int_\beta^h\sin(u-\beta) f(u)\,du,\qquad
 Y'(\beta)=-\int_\beta^h\cos(u-\beta) f(u)\,du .
\]
Both integrals vanish at $l$ by (C11). Induction through the finitely many intervals therefore gives zero data at both ends of every gap. The same formulas from the left use $\sin(\beta-u)$ on $[l,\beta]$.

In increasing offset write $Z(u)=Y(\theta_i(u))$. A useful explicit evaluation of the two endpoint conditions is obtained by putting
\[
 (\ell,w,y,v,h)=(v_{i+1},w_{i+1},y_i,v_i,w_i),
 \qquad K_s(u)=1-\cos((u-s)_+).
\]
On this gap the left-hand integral equals
\[
 Z(u)=K_\ell(u)-K_h(u)-r[K_w(u)-K_y(u)]-k[K_y(u)-K_v(u)].\tag{C12}
\]
Indeed, $K_s$ is continuously differentiable, with derivative $\sin((u-s)_+)$, and $K_s''+K_s$ equals the indicator of $u>s$ away from $s$. Thus (C12) has the prescribed forcing and zero initial data. Its contribution is zero for $u\le\ell$. For $u\ge h$ both the expression and its derivative vanish by expanding the trigonometric differences and using the two components of (C3). This also handles coincident breaks. In the terminal A layer $w=y=x$ and $\ell=-x$, so the entire $r$ term disappears.

The differential equation is unchanged under reversal. From the left endpoint to $y_i$ the source is $1$ then $1-r$, and from the right endpoint back to $v_i$ it is $1$. On each side the appropriate sine kernel is positive for positive distances less than $\pi$. Thus $Z\ge0$ on these two parts. On $[y_i,v_i]$ the function $Z+k-1$ solves the homogeneous equation. Write $P=Z+k-1$ and $s=v_i-y_i$. For $0\le h\le s$,
\[
 P(y_i+h)=\frac{\sin(s-h)P(y_i)+\sin h\,P(v_i)}{\sin s}
 \ \ge\ (k-1)\frac{\sin(s-h)+\sin h}{\sin s}\ \ge\ k-1 .
\]
The last step follows from sine addition and $0<s<\pi$.

In particular the last gap has endpoints $-x,w_N$ in offset coordinates. Its moment equation is
\[
 e(w_N)-e(-x)=k[e(v_N)-e(x)] .
\]
Here the end solutions are $Z(u)=1-\cos(u+x)$ on $[-x,x]$ and $Z(u)=1-\cos(w_N-u)$ on $[v_N,w_N]$. On $[x,v_N]$ use the same homogeneous interpolation for $Z+k-1$. This checks the terminal gap even though the continued $l_N$ has changed sign. Finally on $(\alpha,a)$ the source is at least $1-r$ and the data at $a$ vanish. Backward sine integration completes the proof of $Y\ge0$ in (C9).

Strict separation of the values.
On the other side of the junction the selected optimizer is B of the same depth, with a new unit band of positive length. Weak duality in (2) compares $D_A$ directly with the feasible B arm. In particular, this comparison requires no assumption about the continuation of an optimal visit order.

Suppose $L(\tan\alpha)$ were analytic at the junction. The A charge equals $L$ on the A side and is analytic through the junction, since its finitely many endpoint differences are analytic. The identity theorem would give $D_A=L$ on the B side also. Write $\mu_B$ for the measure of one B arm in (2), $\Lambda_A=\lambda_A\,du+(M_A/2)\delta_\pi$, and $K_t\mu_B$, $K_t^*\Lambda_A$ for its two responses. The equality would imply
\[
 0=\|\mu_B\|-\|\Lambda_A\|
   =\int(1-K_t^*\Lambda_A)\,d\mu_B+
               \int(K_t\mu_B-1)\,d\Lambda_A .
\]
Both terms are nonnegative. In particular B must have tight payment almost everywhere on every continued A band.

In $(\alpha,\pi/2)$ the tight headings of B, up to a null set, are just its own charged bands. On a $k$ piece the other test has strict surplus by $U_i<1$. On a unit piece, the endpoint inequalities for $U_i$ and strict sine interpolation give $U_i>1$ in the interior. The extra outer arc uses the same strict interpolation with positive threshold $k-1$. On a fixed-contact interval a sinusoid cannot equal one except at isolated points. The third moving window lies outside this quadrant. There is no common central arc at finite depth.

At the junction the old positive bands are separated from one another and from the new point $\phi_N(x)$. Indeed $\theta_i,\phi_i$ lie on opposite sides of $z$ at positive offsets. On each side successive charged bands are separated by the intervals with $w_i>v_i$, and the two terminal bearings are separated by $2x>0$. For fixed $N$ take disjoint neighborhoods of these finitely many closed sets. For nearby slopes every continued band can therefore fit only in the corresponding B band. Its density is the same $1$ or $k$ at the common slope. Consequently $\lambda_A\le\lambda_B$ almost everywhere, strictly on the new B band.

On the lower sequence $M_A=M_B=2\sin(2\alpha)$, contradicting equal masses. On the upper sequence inclusion of the outer interval gives $d_A\le d_B$. The real part of (C7) gives for each charge
\[
    \cos d=r\int\sin(u-\alpha)\lambda(u)\,du .
\]
The weight is strictly positive on the bands. Thus $\cos d_A<\cos d_B$, impossible since the bearings lie in $(0,\pi/2)$. This proves nonanalyticity of $L$. A positive analytic area would give analytic length by $L=\sqrt{t/(4\Area)}$. The strict ordering in Appendix~\ref{sec:numerics} gives infinitely many different such junctions. This proves Theorem~\ref{th:cascade}. It precludes a finite partition into analytic pieces. It does not preclude a single representation that encodes infinitely many singularities.

\subsection{The terminal and four stationary arches}
\label{sec:charts}We now construct the paths for rows 5 through 9.

\subsubsection{The three support inequalities on an arm}
Here $j=1+t^2$, $H=\sqrt j$, $k=2/H$, $r=1/k$, $p=\pi-\alpha$ and $d(u)=e(u)$. In height units $B$ is half the bottom width and $D$ half the horizontal top. Put $F=0$, $T=(2B,0)$, $P=(B-D,1-tD)$ and reflect about $x=B$. Use $\rot_u$ for rotation by $u$. For $X=(x,y)$ set
\[
 \begin{aligned}
 O(X)&=T+\tfrac12(-x+ty,tx+y),\\
 J(X)&=\tfrac2j(2B-x+ty,y-t(2B-x)),\\
 K&=T+\rot_{2\alpha}(T-P).
 \end{aligned}
\]
At bearing $u$ a circle with center $O$ and radius $s$ supplies $O+s n(u)$. The left arm turns from $b$ down to $a$ with $2\alpha<a<b<\pi/2$. Finish with the top and the reversed reflected arm. The checked signs include $0<D<B$, $1-tD>0$, $B\ge t/(1+H)$ and $p-b>\alpha$.

Let $X$ be the left contact for $u$. Let $Y$ be the left contact at $p-u$, extended by $P$ below $a$ and $F$ above $b$. On $u,p-u,\pi+\alpha-u$ respectively the tests from (1) use
\[
 n(u)\cdot(X-O(Y))\ge1,\qquad
 n(u)\cdot(X-J(Y))\ge k,\qquad n(u)\cdot(X-K)\ge k. \tag{6}
\]
In the second test the payment has been multiplied by $k$. For instance $k n(u)\cdot(X-O(Y))=n(p-u)\cdot(Y-J(X))$. The last inequality uses the reflected $P$ since $0<u-2\alpha<a$. Outside the moving windows the possible further breaks are $0,\alpha,p,\pi$ with payments $1+t(B-D),(1+tB)/H,(1+tB)/H,1$. On fixed spans of length below $\pi$ use positive sine interpolation. Reflection finishes the circle.

\subsubsection{A terminal with two radii}
We first treat the terminal in row 5.

Let $z=p/2$, $q=\sin h$, $\eta=\arcsin(kq)$, $x=(\eta-h)/2$, $\tau=\tan x$ and
\[
 f=z-x,\quad g=z+x,\quad a=f-2h,\quad u=g+2h,\quad c=f+2\eta .
\]
The extra free bearing is $b$.  Write $O=O(P)$ and define
\[
 G=O+n(c)+\tau d(c)=O+n(u)-\tau d(u),\quad I=d(b)-d(f),
 \qquad m_0=\sin b+(tI_x-I_y)/2.
\]
The equality for $G$ uses $c-u=2x$. Solve for $q,\tan(b/2),B,D$ using
\[
 \begin{aligned}
 \cos b+(I_x+t I_y)/2&=0,\\
 1-\cos a-tm_0+(\cos b-\cos c+t(\sin c-\sin b))/2&=0,\\
 n(b)\cdot O&=-1,\qquad n(g)\cdot(G-O(G))=1.
 \end{aligned} \tag{7}
\]
Start at $\chi=d(z)\cdot(G-O(G))=0$. Stop at $q=0$. In the interior $\chi,q>0$ and $a<f<g<u<c<b$. The half-length law is
\[
                 Q_0=m_0+b-c+2kh,\quad L=tQ_0,\qquad
 \chi(\theta_4)=0,\quad q(\theta_5)=0. \tag{7a}
\]

Go from $F$ to $O+n(b)$, around that unit circle to $c$, then straight to $G$. At $f$ leave $G$ for $J(G)+k n(f)$, follow its radius-$k$ arc to $a$ and finish along $d(a)$ to $P$. The central equation gives $n(f)\cdot(G-J(G))=k$ by pairing. The length of the departing link is $d(f)\cdot(J(G)-G)>0$. The last link has length $k\tau$. Indeed the test of $G$ against $O(P)$ at $u$ equals one and has tangential component $-\tau$. Pairing at $p-u=a$ gives $P-J(G)=k(n(a)+\tau d(a))$. The first link is positive by $d(b)\cdot O>0$. All these checks allow deletion of zero pieces at a boundary. The tangent order and reflection produce a convex boundary when closed.

The upper-left panel of Figure 5 illustrates the terminal construction \(A_0^+\) at \(\alpha=33^\circ\). Each arm contains a unit-radius arc and a radius-\(k\) arc joined by straight links, giving four circular arcs and nine straight links in the complete path. As the angle approaches \(\theta_5\), the short terminal component collapses, yielding the first stationary arch.

\subsubsection{Verifying the short terminal}
On $[f,g]$ both contacts are $G$. The first test in (6) is one at $g$, and exceeds it at $f$ by $2\chi\sin x$. Interpolate. On $[a,f]$ the second test is tight. The first holds at $f$ by the central test. It continues to hold since
$d(v)\cdot(J(G)-O(G))>0$ at $v=a,f$ and hence throughout. Pairing handles $[g,u]$.

On $[u,c]$ the first test uses $G,P$ and holds with equality at both ends. For the second test at $u$ use the first test at $a$ by pairing. At $c$ one needs $n(c)\cdot(O-J(P))\ge k-1$. This follows by interpolating the same inequality from $u$ and $b$. At $u$ use the first equality there and the second test just proved. At $b$ use the interval check. The same interpolation proves the second test for the unit arc $[c,b]$. Its first test is tight. For the third window it suffices to check the fixed $P$ against $K$ at $a,b$ since actual supporting contacts have at least that projection.

For the lower bound assume $V\ge\alpha$.

Use bottom mass $2m_0$ at $\pi$, split equally, and positive bearing densities $1$ on $[c,b]$ and $k$ on $[g,u]$ together with their reflections. The chord identity
\[
        d(c)-d(f)=k[d(u)-d(g)]
\]
follows from $\sin\eta=k\sin h$ and equality of the mid-bearings. Thus the direct positive resultant is $I$. Before $F$ any subset of exterior forces has norm at most $(1+H)(b-c+2kh)<1$. The bottom companion at $\alpha$ cannot precede $F$. The high companions at $\pi+\alpha-v$ lie in the second quadrant of bearings. Their forces have nonpositive coordinates. Their total with the bottom share is
\[
   (0,-m_0)+\tfrac12(I_x+tI_y,tI_x-I_y)=-d(b).
\]
Hence all stages after the bottom until this sum is reached have norm at most one, including cases where part of the high group was paid early.

It remains to control the gap in the force band.

\subsubsection{The gap in the force band}
If a cut is inside the arm some of the ensuing forces may already have been applied before $F$. In the middle, the cumulative force through a given bearing includes exactly all forces above it on that side, plus the bottom share. Consequently it suffices to bound the cumulative force in decreasing bearing order, and to use the subset bound on the exterior.

On the arc $[c,b]$ the running sum is $-d(v)$. It stays at $-d(c)$ until $u$. From $u$ down to $g$ it is
\[
       -d(c)+k[d(u)-d(v)]=A-kd(v),\qquad
       A=k d(u)-d(c).
\]
With $m'=(u+g)/2=(c+f)/2$, one has $A=(k\cos h-\cos\eta)d(m')$ with positive coefficient since $k>1$. The squared norm is largest at the two ends. The endpoint vectors are $-d(c)$ and $-d(f)$, both unit. The sum stays at $-d(f)$ down to $f$ and follows $-d(v)$ down to $a$ by the reflected companion of density $kr=1$.

The only further band before $\alpha$ runs from $p-c$ down to $p-b$ with density $r$. The scalar product of its incoming sum with the next unit force $n(v)$ equals
\[
       \sin(v-a)+r\sin(p-c-v)\le0,
\]
because $p-c\le a$, $a-v<\pi/2$, and $r<1$. Thus the norm cannot increase. The last atom $2rm_0 n(\alpha)$ ends at $(-1,0)$ by the second equation of (7) and vertical balance. The right side follows from the complementary suffix. At a highest vertex one may split coincident charges.

All charged orientations attain equality on the path. On each straight link the cumulative vector is the negative unit tangent. It has that value at every moving contact on a circular part as well. Integrating (3) along the path, or taking Riemann sums, gives equality and the length $tQ_0$. The small-cut alternative was handled in the argument beginning on page~\pageref{page:small}.

We next derive the equations for rows 6 through 9.

\subsubsection{A stationary system for the four arches}
Here $2a\ge p$, so $Y=P$ throughout the moving arm. Write $O=O(P)$ and $J=J(P)$. The half-length function is
\[
 \begin{split}
 \ph={}&D+d(a)\cdot P+[d(m)-d(a)]\cdot O\\
       &+[d(b)-d(m)]\cdot J+(m-a)+k(b-m).
 \end{split} \tag{8}
\]
Define $\Delta(v)=n(v)\cdot(O-J)+1-k$, $w=t/(1+H)$. In each row substitute the constraint first, then equate all free partial derivatives to zero.

\begin{center}\small\strutrow
\begin{tabular}{@{}llll@{}}\hline
Chart & Free coordinates & Substitution & Selection\\\hline
I &$B,D,a,b$ & $m=b$ & $2a\ge p,\ \Delta(a),\Delta(b)\ge0$\\
II &$B,D,a,b,m$ & none & $a\le m\le b$\\
III &$B,D,a,b$ & $m=a$ & $\Delta(a)\le0,\ B\ge w$\\
IV &$D,a,b$ & $m=a,\ B=w$ & $\Delta(a)\le0,\ \ph_B\ge0$\\\hline
\end{tabular}
\end{center}
On the selected stationary solutions the changes are
\[
 \begin{array}{ll}
  \theta_6:\ \Delta(b)=0\text{ on I},&
  \theta_7:\ m=a\text{ on II},\\
  \theta_8:\ B=w\text{ on III},&
  \theta_9:\ F_-(t)=0\text{ on IV, as in (10)--(11)} .
 \end{array}\tag{8a}
\]
On IV the derivative $\ph_B$ in the guard is taken before fixing $B$. The conditions are local selectors. Global minimality will follow from charges, without any inference from stationarity alone.

Let $(E,\rho)$ denote $(O,1)$ on I--II and $(J,k)$ otherwise. Let $(G,\sigma)$ denote $(O,1)$ on I and $(J,k)$ otherwise. The angular equations are
\[
 \begin{array}{rl}
 n(a)\cdot(P-E)=\rho,& n(b)\cdot G=-\sigma,\\
 n(m)\cdot(O-J)=k-1&\text{on II only}.
 \end{array}
\]
The tangential projections of $P-E,G,O-J$ at their respective bearings are strictly positive when used. Thus a straight link from $F$ reaches the first arc at $b$. Descend the $J$ circle to $m$ if present. On II the common tangent of length $d(m)\cdot(O-J)$ goes from $J+kn(m)$ to $O+n(m)$. Descend the unit circle to $a$ if present. The last tangent ends at $P$. Formula (8) sums the projected link lengths, arc lengths and half-top.

Figure 5 illustrates the four stationary arches I–IV at \(36^\circ\), \(38.8^\circ\), \(40^\circ\), and \(42.1^\circ\), respectively. Arch I uses the circle centered at \(O(P)\) on each arm. In Arch II, a second circular piece enters, and the contact transfers between the circles centered at \(J(P)\) and \(O(P)\) at bearing \(m\). Arch III retains only the radius-\(k\) circular piece on each arm, while Arch IV additionally attains the active width constraint \(B=t/(1+H)\).

\subsubsection{Feasibility and the two position derivatives}
For the first two tests in (6) the necessary projection is the larger of $n(v)\cdot O+1$ and $n(v)\cdot J+k$. On I the endpoint signs and sine interpolation of $n(v)\cdot(O-J)$ prove the required inequality throughout. On II--IV the positive projections of $O-J$ onto $d(a),d(b)$ make $\Delta$ strictly decreasing. The selected arc is therefore sufficient. The third test follows from $n(v)\cdot(J-K)>0$ at $a,b$ and interpolation. This also checks IV directly, without inferring its sign from its predecessor.

We now derive the two balance equations.

Abbreviate $\cos v,\sin v,\cos(v+2\alpha),\sin(v+2\alpha)$ by $c_v,s_v,P_v,Q_v$. Direct differentiation gives
\[
 \begin{aligned}
 A_x&=c_b-\tfrac12(c_a-c_m+t(s_a-s_m))+P_b-P_m,\\
 A_y&=s_b+\tfrac12(s_a-s_m-t(c_a-c_m))+Q_b-Q_m,\\
 E_x&=1-c_a-tA_y+\tfrac12(c_m-c_a+t(s_a-s_m))\\
    &\hspace{19mm}+2(c_b-c_m+t(s_m-s_b))/j .
 \end{aligned}
\]
The identities $\ph_B=A_x$, $\ph_D=E_x$ and
\[
 \ph=A_y+BA_x+DE_x+(m-a)+k(b-m)
\]
also hold before stationarity. Define $z_0=0$ on I--III, $z_0=A_x/t$ on IV, $\lambda=Hz_0$ and $m_0=A_y-z_0$. The interval tests give $m_0>0$ and $\lambda\ge0$ on the selected interval. Since $wt=H-1$, the following identity holds.
\[
          \ph=m_0+\lambda+(m-a)+k(b-m),\qquad L=t\ph .\tag{8b}
\]
It converts the force length to the metric length. No tolerance on a numerical match is needed.

\subsubsection{Global sharpness of the arches}
For $V\ge\alpha$, take mass $2m_0$ at $\pi$, mass $\lambda$ at each of $\pm\alpha$, density one on $[a,m]$ and $k$ on $[p-b,p-m]$ with reflected copies. The $\pi$ mass splits equally. A companion bottom force from each side mass is assigned at the corresponding foot. The magnitude of an arbitrary pre-$F$ subset is bounded by
\[
          r\lambda+(1+H)(m-a)+(2+k)(b-m)<1 .
\]
The forces of magnitude at most $\alpha$ in bearing are central. For the high group add the bottom, the companion at $\pi-2\alpha$, and the bands at $\pi+\alpha-v$ for $a\le v\le m$ and $2\alpha+v$ for $m\le v\le b$ of densities $r,1$. The vectors have nonpositive components. Their sum plus $d(b)$ is
\[
             (A_x-tz_0,A_y-m_0-z_0)=(0,0).
\]
Consequently all post-bottom prefixes through that group have norm at most one. The combined arm density is one and the sum on it is $-d(v)$.

In decreasing bearing, the density is $r$ from $p-a$ to $p-m$ and $k$ from $p-m$ to $p-b$. The projection of the current sum on the next normal at $v$ equals
\[
 \sin(v-a)+r\sin(p-a-v)+(k-r)\sin(\max\{0,p-m-v\}).
\]
Through $p-m$ it is nonpositive since $0\le p-a-v\le a-v<\pi/2$. On the other portion both positive terms together are bounded by $k\sin(b-a)$, whereas the first is at most $-\sin(2a-p)$. Their combined upper bound is verified strictly negative on II--IV. On I this last portion is empty. Therefore the norm does not increase.

Adding $(2rm_0+\lambda)n(\alpha)$ gives $(-1,0)$ by $E_x=0$ and vertical balance. The complementary suffix proves the other side by reflection. Equation (3) now pays $2\ph$ in height units. No competitor symmetry was required. For completeness the short terminal mass is denoted $m_0$ only within its own calculation.

\subsubsection{Validation between sampled slopes}
\label{page:round}Here we give the rounding rules for certifying a numerical starting point. Use the integer unit $P_*=10^{180}$. A pair $[l,h]$ represents $[l/P_*,h/P_*]$. Products and reciprocals round outwards by integer division. A square root uses integer square root and one extra upper unit. Pole crossings stop the calculation. For an inverse tangent halve the angle until the reduced argument has magnitude at most $1/8$, then use 125 alternating terms. The first omitted term is smaller than one unit. The local span routine instead uses seven terms and error $1/(15\cdot8^{15})$ before doubling. Machin's identity gives $\pi$. Floats in progress messages carry no decision.

Write $F(t,X)=0$ for (7) or the stationarity equations of (8). Each angular variable is stored as $\tan(v/2)$, including both bearings in I, while (7) uses $q$ and $\tan(b/2)$. On a closed slope interval $T_0$ take midpoint $t_0$, a proposed vector $C$ and an approximate inverse $A$ of the coordinate Jacobian. For a box $X_0$ form
\[
 \begin{aligned}
 G&=I-AF_X(T_0,X_0),\\
 Y&= C-AF(t_0,C)-AF_t(T_0,C)(T_0-t_0)+G(X_0-C).
 \end{aligned}
\]
The verifiers require $\|G\|_\infty<1$ and strict interior inclusion $Y\subset\operatorname{int}X_0$. By the mean-value theorem the map $X\mapsto X-AF(t,X)$ is a contraction of $X_0$ into itself for every $t\in T_0$. The norm test also proves $A$ and the true Jacobian invertible. Thus each slope has a unique root in this box and it lies in $Y$. At each shared boundary a separately contracted root lies strictly inside both parent boxes. The continued solution is analytic locally by the implicit function theorem.

For a derivative bound set $V=-AF_t(T_0,Y)$. Start with $\|X'\|_\infty\le\|V\|_\infty/(1-\|G\|_\infty)$, then enclose $X'$ repeatedly by $V+(I-AF_X(T_0,Y))X'$. This uses the fixed approximate inverse throughout.
\subsubsection{How the branches are identified}

\begin{center}\small\strutrow
\begin{tabular}{@{}llll@{}}\hline
System & Closed verification range & Entry equation & Dimension\\\hline
Short & $[.64334,.65880]$ & $\chi=0$ & 4\\
I & $[.65879,.78364]$ & $2a=p$ & 4\\
II & $[.78363,.82244]$ & $m=b$ & 5\\
III & $[.82243,.89263]$ & $m=a$ & 4\\
IV & $[.89262,.91]$ & $B=w$ & 3\\\hline
\end{tabular}
\end{center}
The short system has 64 cells, 63 common boundaries and 1,984 sign checks. The four arches use 232 cells, 228 common boundaries and 4,652 sign checks. These ranges overlap only for validation. The entry roots cut out the actual phases. 

On the short terminal $q$ falls to zero. Then $a=c=f=g=u=z$. Substitution gives I with $2a=p$. In the other direction the I solution at $2a=p$ solves (7) with $q=0$ since $n(z)\cdot(P-O)=1$ and the paired test at $z$ coincides. More explicitly $G=O+n(z)$ and $G-P$ is parallel to $d(z)$, so $n(z)\cdot(G-O(G))=1$ by the pairing identity or substitution. The embedded point belongs to the short box.

At the next boundary $\Delta(b)=0$ adds the missing angular equation for II with $m=b$. At $m=a$ add the two coincident angular derivatives to obtain III. At $B=w$ restrict III to IV, retaining $\ph_B=0$ at the boundary. The change of dimension is therefore exact. One checks embedding in a box of uniqueness at each switch. Length overlap alone would be insufficient.

Both endpoints of the isolated slope bracket are tested on the original, unsquared guard. At any cell on which an entering guard cannot be shown positive the test requires positive total derivative, and for an outgoing guard it requires negative derivative. Thus it cannot cross back. On I $\Delta(a)$ vanishes at entry by pairing. The same positive-derivative alternative handles it. At the final crossing one bounds the derivative of the length difference on $[.9,.91]$.

One value permits comparison with an independent special case.

For $\alpha=36\dd$, $4\cos^2\alpha-2\cos\alpha-1=0$. Inserting $t=\sqrt{5-2\sqrt5}$ in I gives $L=0.792737380288\ldots$ for a unit base, or $1.282676025459\ldots$ for unit equal sides. The latter is the normalization used for comparison with \cite{Gnomon}.

\begin{figure}[p]
\centering\includegraphics[width=.98\linewidth]{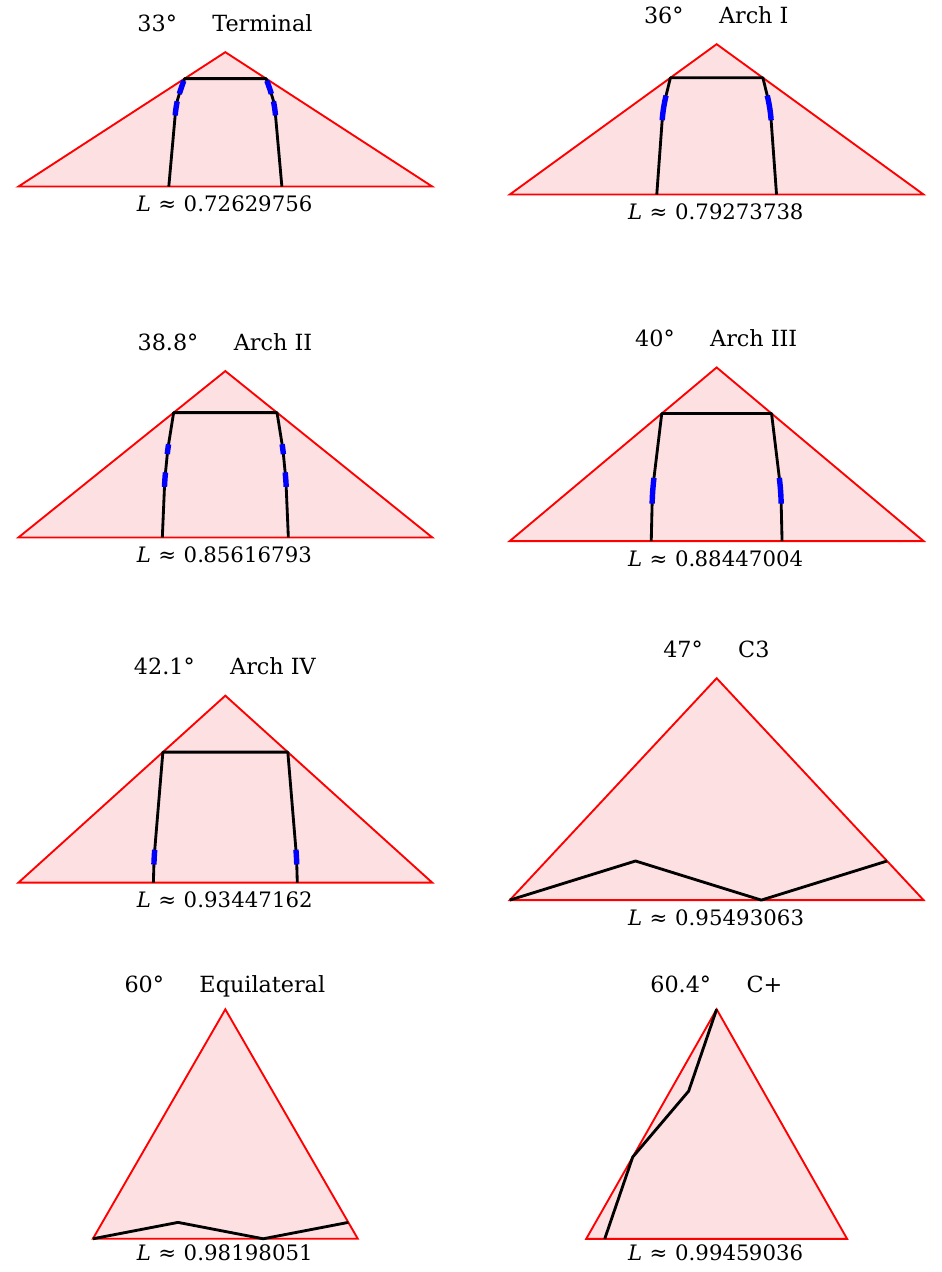}
\caption{The terminal, arches I--IV and the central zigzag. At $60\dd$ the longest side of the forest changes, with a continuous change of path.}\label{fig:atlas2}
\end{figure}

\subsection{Zigzags and paths with four or five links}
\label{sec:polygon}The $C_3$ and $C_+$ paths use the four vertices
\[
 \frac{t\max(1,\sqrt J/2)}{1+9t^2}\big[(0,0),(3t,1),(6t,0),(9t,1)\big].
\]
With $D_z$ as in Section~2.2, the three zigzag lengths and the equilateral selector are
\[
 C_3=\frac{3t}{\sqrt{1+9t^2}},\quad C_+=\frac H2 C_3,\quad
 Z=\frac{3t}{\sqrt{D_z}},\quad H(\tan\theta_{10})=2.\tag{Z}
\]
Their upper tests are given on page~\pageref{page:c3} and page~\pageref{app:w}. Within the W formulas, $V$ is a scalar local to the construction.

The final three panels of Figure 5 illustrate the three-link zigzag at \(47^\circ\), the equilateral configuration at \(60^\circ\), and the scaled zigzag \(C_+\) at \(60.4^\circ\). The change at the equilateral angle modifies the scale of the construction because the longest side of the forest changes from the base to the equal sides, while the three-link geometric pattern is preserved continuously.

The next three constructions have four or five links.

\subsubsection{Four and five links}
Set $j=1+t^2$, $H=\sqrt j$. Writing support on vectors, the unit-base escape condition becomes
\[
 2h(e)+h(-e+t\rot_{\pi/2}e)+h(-e-t\rot_{\pi/2}e)\ge t|e| .
\]
For the W and Z paths below coordinates are divided by $H$, so the required right side becomes $t|e|/H$. Write $h_0=2\arctan q$, $(c,s)=d(h_0)$, $(C,S)=d(2h_0)$ and
\[
 \begin{aligned}
  \sigma&=tc+s,&G&=s/c+8(\sigma-t)/j,& \zeta&=S+C/t-j/(4t),\\
  V&=1+t^{-2},& x&=(\sqrt{V-\zeta^2}+\zeta/t)/V,& y&=x/t-\zeta.
 \end{aligned}
\]
Here $x^2+y^2=1$. Minimize the following actual unit-base lengths on the given closed guards.
\[
\begin{array}{c|ccc}
 \text{Law}&t\text{ checked}&1000q&\text{Objective}\\\hline
 W_4&[1.768,2.465]&[25,58]&tH\sqrt{1+G^2}/(2\sigma)\\
 W_A&[2.46,3.415]&[35,58]&tH(C+GS)/(2\sigma)\\
 W_B&[3.404,3.61]&[39,68]&H[1-4q(C-x)/(t+q)]/2
\end{array}\tag{W}
\]
The vertices in the scaled coordinates are $(-X,Y),(-P,0),(-D,A),(D,A),(P,0),(X,Y)$. Put $l=s/c$. For $4,A$ use $X=t/(4\sigma)$, $Y=t(1-4X)/j$. On 4 set $g=G,D=0$. On A set $g=S/C,D=X-2Y/(g-l)$. Then $A=Y+l(X-D)$, $P=D+A/g$ and $\beta=g$. The scaled half-length is $D+(X-D)\sqrt{1+g^2}$. The sign of $D$ on A is that of $S/C-G$, since $X(G-l)=2Y$.

On B set $g=S/C$, $\beta=y/x$, $e_0=tq/[(t+q)(t+\beta)]$, $Y=e_0\beta$, $X=(1-jY/t)/4$, $P=X-e_0$, $v=(Y+le_0)/(g-l)$, $D=P-v$, $A=gv$. For the half-length the exact identity is
\[
 \frac{x}{e_0}\left(D+\frac{e_0}{x}+\frac vC-\frac14+
               \frac{q(C-x)}{t+q}\right)=1-x^2-y^2-y(x/t-y-\zeta).
\]
Both defining relations for $(x,y)$ enter the cancellation. This explicitly checks the simplification in the length formula.

The first three panels of Figure 6 illustrate \(W_4\), \(W_A\), and \(W_B\) at base angles of \(64^\circ\), \(71^\circ\), and \(74^\circ\), respectively. The four-link construction \(W_4\) has a pointed middle vertex. At \(\theta_{12}\), a horizontal middle segment of initially zero length appears, leading to the five-link construction \(W_A\). The subsequent construction \(W_B\) has different outer and inner inclinations, distinguishing it geometrically from \(W_A\) despite having the same number of links.

\subsubsection{Orientation tests and strict scalar minima}
For each W hull use the normals $(0,-1),(\beta,-1),(-l,1),(0,1)$ and their vertical-axis reflections. The upward test remains harmless for $D=0$. The checked signs $X>P>D$, $A>Y>0$, $\beta>0$ and $D\ge0$ give the stated boundary. For every normal $v$ test $e=v,-v\pm t\rot_{\pi/2}v$. These are all possible break rays up to positive scaling. The support sum on an intervening cone is linear. The two boundary tests and the triangle inequality suffice.

Write $\rho=2t/j$, $\mu=1-2/j$, $U=\rho c-\mu s$, $V=\mu c+\rho s$ and $P_0=\rho c+2s/j$. The bottom oblique tests give $2\rho X+Y=\rho/2$ after normalization. At $v=(-l,1)$ with the minus rotation the same target is met by $2P_0X$ on 4 and A, or $2P_0X+VY-Ue_0$ on B. To see the second expression, rotate $((0,1),(-\rho,-\mu),(\rho,-2/j))$ through $h_0$ and use the left outer point, left foot and right outer point. For 4 and A use the left outer point again in place of the foot. The identities follow by substitution. The other nine non-reflected inequalities are checked strictly by taking the maximum of lower endpoints of dot products. The A construction is invoked only on the side $D\ge0$.

We turn to the steep zigzag.

Use $K_0=j/(2t)$, $\xi=(\sqrt{4K_0^2-9}-K_0)/3$ and $a=K_0-\xi$. With $b=1/[2(1+a/\xi+K_0a)]$, $d_0=ab$, $c_0=d_0/\xi$, visit
\[
 0,\quad (b,d_0),\quad (b+c_0,0),\quad(2b+c_0,d_0).
\]
Because $1+a^2=4(1+\xi^2)$ the unscaled length is $Z=H/(2\sqrt{1+\xi^2})$ after restoring $H$. Central symmetry reduces the normals to $(0,-1),(a,-1)$. For $e=(t,1)$ the identity is $\rho(b+c_0)+d_0=\rho/2$. The five remaining tests pass strictly on $[3.6,3.89]$.

The right panel of the second row of Figure 6 illustrates the steep zigzag \(Z\) at \(\alpha=75^\circ\). Unlike the central three-link zigzag, this construction has a middle link whose length differs from those of the two end links. It becomes optimal after the crossing with \(W_B\) at \(\theta_{14}\).

\begin{figure}[p]
\centering\includegraphics[width=.85\linewidth]{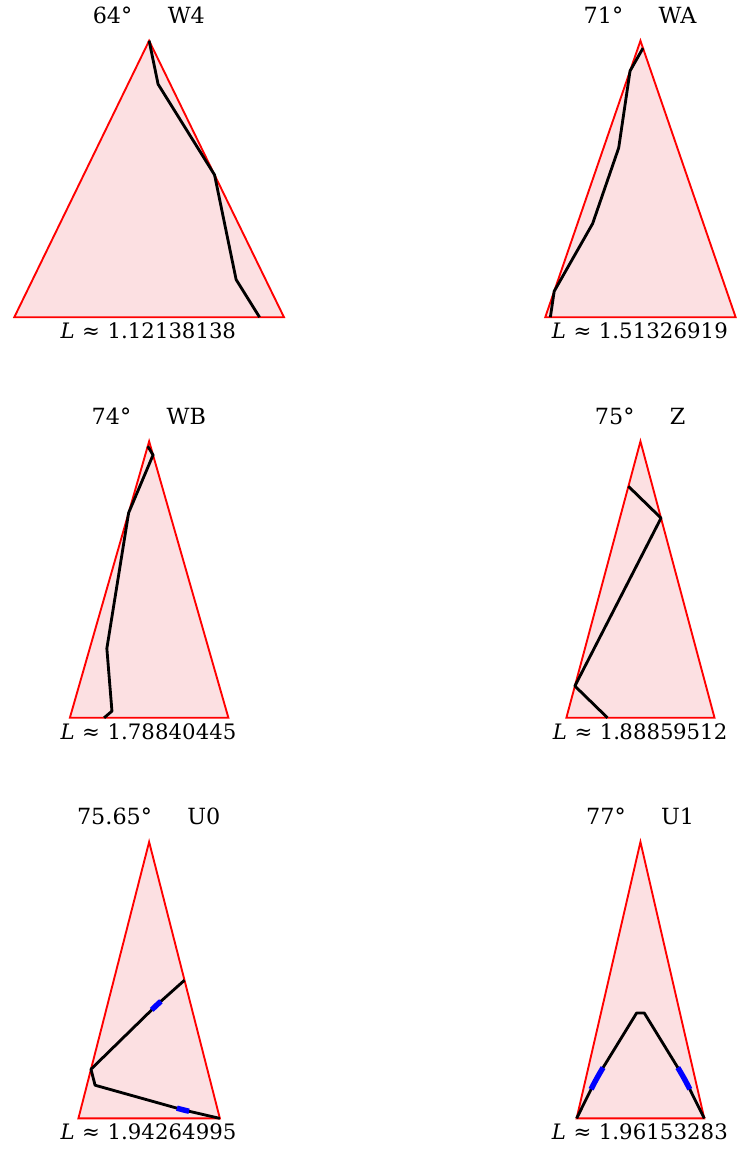}
\caption{Four links, the two five-link solutions, the steep zigzag and the free and constrained shoulders. The middle segment in $W_A$ starts with length zero.}\label{fig:atlas3}
\end{figure}

\subsubsection{Continuous selection and crossings}
Interval arithmetic encloses derivatives of each actual W objective $F$  above. In each slope cell it checks $F_q<0$ on the left, $F_q>0$ on the right and $F_{qq}\ge\mu>0$ over the whole guard. This proves a unique interior minimum. For a proposed center $q_0$ the root lies within $\sup|F_q(t,q_0)|/\mu$. Intersect this enclosure with the mean-value update using $F_{qq}$ over the enclosure. Thus the support checks cover the minimizing path at every slope.

The four endpoints of these comparisons are selected by
\[
\begin{array}{ll}
 \theta_{11}:\ C_+=W_4,&\theta_{12}:\ GC=S\ \text{on }W_A,\\
 \theta_{13}:\ W_A=W_B,&\theta_{14}:\ W_B=Z .
\end{array}\tag{W1}
\]
At the 4/A transition follow $S/C-G$ on each selector. On $[2.46,2.465]$ its total derivative is positive by $q'=-F_{tq}/F_{qq}$, with $F_{tq}$ from polarizing the second derivative. The signs away from that bracket are checked on the appropriate side. Equality of the two selectors at the switch follows from
$1+G^2-(C+GS)^2=(GC-S)^2$ and strict stationarity. For the three other length comparisons the derivatives of the differences are positive on $[1.768,1.78]$, $[3.404,3.415]$ and $[3.60,3.61]$, respectively. Interval differentiation checks the envelope derivative on 24 subintervals and signs at the isolators.
\begin{center}\strutrow\small
\begin{tabular}{@{}lrrr@{}}\hline
Equation & $t$ & Degrees & Length\\\hline
$C_+=W_4$ &1.769957554508&60.5341901684&0.9988983628\\
$S/C=G$ &2.460359717851&67.8809804469&1.3068947183\\
$W_A=W_B$ &3.410084860411&73.6563391782&1.7527926243\\
$W_B=Z$ &3.607688292036&74.5073814815&1.8437528490\\
$Z=U_0$ &3.888299001193&75.5771303689&1.9415223288\\\hline
\end{tabular}
\end{center}

Figure 8 illustrates four exact changes of optimal geometry: Arch IV to \(C_3\) at \(\theta_9\), \(C_+\) to \(W_4\) at \(\theta_{11}\), \(W_A\) to \(W_B\) at \(\theta_{13}\), and \(W_B\) to \(Z\) at \(\theta_{14}\). In each row, the two distinct constructions attain the same escape length at the indicated junction angle. These equal-length crossings should be distinguished from transitions such as \(\theta_{12}\), where the four-link construction continuously develops a nonzero middle segment.

For the last tie put $\epsilon=\pi/2-\alpha$ and
\[
 U_0=t[2\sin(3\epsilon-\pi/6)+\pi/3-4\epsilon].
\]
The derivative of $Z-U_0$ is positive on $[3.88,3.89]$, with opposite signs of the difference at the ends. The comparison through the larger overlap is included in the calculations on page~\pageref{app:late}. The resulting angle is used on page~\pageref{sec:valleys}.

\subsection{Shoulders, paired arcs and the strip}
\label{sec:steep}Use unit-base coordinates. Put $\epsilon=\pi/2-\alpha$, $s=\sin\epsilon$, $c=\cos\epsilon$, $\rho=2sc$, $\mu=1-2s^2$, $\kappa=\alpha$, and $p=\pi/2+\epsilon$. Equation (1) becomes
\[
          2s h(\theta)+h(\theta+p)+h(\theta-p)\ge c. \tag{9}
\]
The direct lower comparison here is for $V\ge2\epsilon$. Page~\pageref{app:late} handles the remaining orders. Write $u_c=2\arctan t_c$ and $v_c=\arccos(\cos u_c/2)$.

\subsubsection{Shoulder parameters and coordinates}
Write $R=t/2$, $A=\pi/2-3\epsilon$, $u=a-A$, $b=\kappa-2\arctan q$, and set
\[
 \begin{aligned}
 q_1(a)&=\frac{1-2c\rho+R(1-\cos u)/\sin a}{2c\mu-R\sin u/\sin a},\\
 f(a,q)&=(1-4s^2)\sin(a-\epsilon)+2s\mu-\frac{1-q^2}{1+q^2}.
 \end{aligned}
\]
On the free shoulder use $a=\pi/3$, $q=\tan(u/2)$. On the constrained shoulder take the unique solution of $f(a,q_1(a))=0$ in $.53<\tan(a/2)<.585$, and use $q=q_1(a)$. On the pointed shoulder take $a=A$ and $q=q_1(A)$.

Start at $F=(0,0)$ and use the following physical coordinates.
\[
\begin{aligned}
 C&=-R[n(\kappa)+q d(\kappa)],& Q&=(X,Y)=c(\rho+q\mu,\mu-q\rho),\\
 D&=\frac{R(1-\cos u+q\sin u)}{2\sin a},&
 h_*&=R(\sin u+q\cos u)-2D\cos a,\\
 P&=Q-(2D,0),& W&=2(X-D),\qquad T=(W,0).
\end{aligned}
\]
The first segment ends at $J(b)$, where $J(y)=C+R n(y)$. Follow the circle down to $J(a)$, go to $P$ and across to $Q$, then finish with reflected reversal about $x=W/2$. In fact
\[
 J(b)=Rq d(b),\qquad P-J(a)=h_* d(a),\qquad 2sC=-\rot_p Q .
\]
Substitution gives the common length
\[
 \begin{aligned}
 L_S&=2[R(q+b-a)+h_*+D],\\
 U_0&=t[2\sin(3\epsilon-\pi/6)+\pi/3-4\epsilon].
 \end{aligned}\tag{S}
\]
The equation $W=1$ is precisely $q=q_1(a)$ since the denominator is positive. On the pointed branch $D=0$. On the free branch $f=0$ identically, and $q(1+\cos u)=\sin u$ gives $L_S=U_0$ in the transition table. Therefore the free and constrained choices agree when the width reaches one. At $f(A,q_1(A))=0$ the constrained choice agrees with the pointed one. The guards below ensure that the coincident solutions lie inside the uniqueness windows.

The bottom row of Figure 6 illustrates the free shoulder \(U_0\) at \(75.65^\circ\) and the constrained shoulder \(U_1\) at \(77^\circ\). Both constructions contain five straight links and two circular arcs. Their principal distinction is the span condition: the span varies freely on \(U_0\), whereas the constraint \(W=1\) is active on \(U_1\). The transition occurs at \(\theta_{16}\). The upper-left panel of Figure 7 illustrates the pointed shoulder \(V\) at \(\alpha=79.4^\circ\). This construction arises when the horizontal top segment of the constrained shoulder disappears at \(\theta_{17}\). The complete pointed path therefore contains four straight links and two circular arcs.

\subsubsection{Escape at every orientation}
On all three shoulders the verified inequalities imply
\[
 0<2\epsilon<p-b\le p-a<a\le b<\kappa,\qquad
 a+2\epsilon\le\pi/2,\quad a\ge A,\quad W\ge1 .
\]
A star denotes reflection in the central vertical. The entries are witnesses for the three terms of (9). It suffices to show that their payments meet the threshold, whether or not a particular witness maximizes.
\begin{center}\small\strutrow
\begin{tabular}{@{}lllll@{}}\hline
Interval & Primary & $+p$ & $-p$ & Argument\\\hline
$[0,p-b]$&$P$&$F$&$T$&Fixed\\
$[p-b,p-a]$&$P$&$F$&$J(p-\theta)^*$&Reflection\\
$[p-a,a]$&$P$&$F$&$Q$&Fixed\\
$[a,b]$&$J(\theta)$&$F$&$Q$&Center relation\\
$[b,\kappa]$&$F$&$F$&$Q$&Fixed\\
$[\kappa,p]$&$F$&$T$&$Q$&Fixed\\
$[p,p+a]$&$F$&$T$&$P$&Fixed\\
$[p+a,\pi]$&$F$&$T$&$F$&Fixed\\\hline
\end{tabular}
\end{center}
At zero the sum is $2sY+cW$. The center relation gives $2sR=c$ on the primary arc. Tangency permits changing witnesses at $a,b$. At $\kappa$ use $n(-2\epsilon)\cdot Q=c$, and at $p$ use $Y+\rho W\ge c$. At $p+a$, $W\sin(a+2\epsilon)\ge c$ since $\kappa\le a+2\epsilon\le\pi/2$. Also $n(a)\cdot P=R[1-\cos(\kappa-a)-q\sin(\kappa-a)]\ge0$ since $b\ge a$. At $\pi$ the sum is $cW$.

For $y=p-\theta$ on the reflected arc the sum is $R+n(y)\cdot V_0$, where
\[
 V_0=C-T+2s(sP_x-cY,-cP_x-sY).
\]
The derivative $-d(y)\cdot V_0$ is positive at $a,b$, hence throughout. At $a$ the excess is
\[
 2s\sin(2a-p)\left[h_*-R\tan((2a-p)/2)\right]\ge0.
\]
These two endpoints permit $Q,T$ by tangency. Apply sine interpolation on each fixed range and reflect the half-circle.

\subsubsection{The shoulder lower bound}
Assume $V\ge2\epsilon$. Weight (9) with density $1/(2s)$ on $[a,b]$ and its reflection and masses $\lambda$ at each of $\pm\kappa$, $\nu$ at $\pi$. Set
\[
\begin{aligned}
 \lambda&=\frac{\sin a-(\cos(a-\epsilon)-\cos(b-\epsilon))/(2s)}{\mu},\\
 g&=\frac{\cos b-(\sin(b+\epsilon)-\sin(a+\epsilon))/(2s)}{c},
 \quad \nu=g-2s\lambda,\qquad X_c=1-\frac{f}{2s\mu}.
\end{aligned}
\]
The free case gives $\nu=0$, $\lambda=\sin u/s$, $g=2\sin(\kappa-b)$. On all branches $\nu\ge0$, $\lambda>0$, $0<X_c\le1$, $0<g\le 2\sin(\kappa-b)$.

Divide the bottom force equally. After the share $-(\lambda+s\nu)n(0)$ collect the band $[p+a,p+b]$ in decreasing order with density $1/(2s)$. Both components are nonpositive. Adding $g n(\kappa)$ gives $-d(b)$, so just before addition the norm squared is $1+g[g-2\sin(\kappa-b)]\le1$. A partial atom also obeys the bound by convexity. The unit density down to $a$ gives $-d(a)$. On $[p-b,p-a]$ the running vector dotted with the incoming $n(y)$ is
\[
 \sin(y-a)+\sin(p-a-y)/(2s).
\]
Its endpoint signs are negative. Interpolation gives norm decrease. Add $\lambda n(2\epsilon)$ to end at $(-X_c,0)$.

Before $F$ any subset of exterior forces has component magnitudes at most
\[
 X_c-\lambda\rho,\qquad gs+[\cos(a+\epsilon)-\cos(b+\epsilon)]/(2s).
\]
The first omits the central atom. The second counts the downward band plus $(\lambda+s\nu)-\lambda\mu=gs$, so by vertical balance covers either sign. Their squared sum is below one. After $F$ the spent exterior is an initial block in the displayed spatial order, by the cut lemma. Reflection and complements settle the right side.

Finally $L_S-c[2\lambda+\nu+(b-a)/s]=2D(1-X_c)+c\nu(W-1)=0$. Equation (3) with (9) gives the matching lower bound for these orders.

\subsubsection{An independent comparison at $80\dd$}
\label{sec:eighty}At $\alpha=4\pi/9$ set $e=\pi/18$, $s=\sin e$, $c=\cos e$, $t=c/s$, $d=1/s$ and $m=\sqrt3/2$. Here $d$ is a scalar. In unit-base coordinates the two segments join $F=(-1/2,0)$ to $Y=(0,m)$ and then to $T=(1/2,0)$. Each has length one. The upper-right panel of Figure 7 shows the limiting two-link construction at \(\alpha=80^\circ\). At this isolated angle the circular arcs disappear, leaving two unit-length straight segments meeting at an angle of \(60^\circ\). The resulting unit-base escape length is exactly two. We give a comparison which also treats visits outside the two cuts.

Apply (Z1) at $(-\sin w,\pm\cos w)$ for $0\le w\le\pi/2$. The table lists the triple and the coefficients of $\sin w$ and $\cos w$ in its work. Write $x=\pi/3-2e$.
\[
\begin{array}{cclcc}
 \text{Sign}&w&\text{Triple}&\sin w&\cos w\\ \hline
 + &[0,x]&(Y,F,T)&0&2m+t\\
 + &[x,\pi/3]&(Y,F,Y)&tm-1/2&m+t/2\\
 + &[\pi/3,\alpha]&(F,F,Y)&tm+1/2&t/2-m\\
 + &[\alpha,\pi/2]&(F,T,Y)&tm+3/2&-t/2-m\\
 - &[0,2e]&(F,T,F)&1&t\\
 - &[2e,\pi/2]&(F,T,Y)&tm+3/2&t/2+m
\end{array}
\]
At the internal endpoints both adjacent expressions give $t$. To verify this, substitute $\sin(2e)=2sc$, $\cos(2e)=1-2s^2$ and use
\[
 m=c(1-4s^2),\quad m^2=3/4,\quad 8s^3-6s+1=0.
\]
The first and third equations are the triple-angle identities at $3e=\pi/6$. The works at $0,\pi/2$ are at least $t$, since $t\le5.68$ and $m>.866$. Interpolation and reflection prove escape.

For a competing ordered list retain $F,T$ for its two base supports and $Y$ for its highest vertex. Use the same choice at each occurrence of a support. Denote the left normals by
\[
 A=(-2t,t^2-1),\quad B=(-t,1),\quad K=(-2t,1-t^2),\quad D=(-t,-1).
\]
Write $h$ for the maximum scalar product and $h^*$ for the same function after replacing the horizontal coordinate by its negative. Put $y_0=F_y=T_y$ and $y_1=Y_y$. The tests at $(-t,1),(t,1)$ together, the bottom test, and the test at $(t,-1)$ give respectively
\[
\begin{aligned}
 2dt&\le2[h(B)+h^*(B)]+h(A)+h^*(A)-2(t^2+1)y_0,\\
 t&\le h(B)+h^*(B)-2y_0,\\
 dt&\le2h^*(D)+h(K)+(t^2+1)y_1 .
\end{aligned}
\]
All four left supports occur by $Y$ since their normals have negative first component. Apply summation by parts to each half with origin $Y$. Thus a half with resultant $Q$ has work at most its length plus $Q\cdot Y$ in its own coordinates whenever every running sum has norm at most one.

Suppose first that the visit for $A$ is at or after $F$ on both halves, reading the second half in reflected reversal. Then $B$ is visited by $A$ by Lemma~\ref{lem:orders}. Let
\[
 z=\frac{s}{2c},\qquad k=\frac m{t^2-1}.
\]
We have $.088\le z\le .089$ and $0<k\le .028$. Use the first two tests with weights $k,z-2k$. On each half the loads are $(0,-m-z)$ at the base, $zB$ and $kA$. Before $A$, the possible sums besides zero are $(0,-m-z)$, $(-1/2,z)$, $(-1/2,-m)$. Each has norm at most one. After $A$ the sum is $(-2kt-1/2,0)$, also of norm at most one. The two resultants cancel in common coordinates, giving the lower bound
\[
 2kdt+(z-2k)t=2.
\]
To check the last equality multiply by $t^2-1$, use $zt=1/2$ and the triple-angle identities above.

Otherwise reflect and reverse if necessary so that $A$ is visited by $F$. Put $r=2/(3dt)$ and use the first and third tests with equal weight $r$. On both halves place $(0,-W)$ at the base and apply $rA,2rB$, where
\[
 W=r(t^2+1),\qquad V=r(t^2-1),\qquad Z=2r,\qquad V+Z=W.
\]
Also apply $rK$ on the left and $2rD$ on the reflected right. The extra term $Wy_1$ in the tests is exactly the correction for the two resultants, whose horizontal components cancel and whose vertical components sum to $-W$.

Every horizontal partial sum lies in $[-6rt,0]$. The left vertical contributions are $-W,V,Z,-V$. Since $V$ is present whenever $-W$ is present, every such sum is in $[-W,W]$. On the other half the contributions are $-W,V,Z,-Z$ and even an arbitrary subset has sum in $[-W-Z,W]$. To bound the resulting rectangle, the triple-angle cubic decreases on $[0,1/2]$ and isolates $.17364<s<.17365$, giving $.9848<c<.9849$. Thus
\[
 6rt=4s\le.695,\qquad W=\frac{2}{3c}\le.6771,\qquad
 Z=\frac{4s^2}{3c}\le.041,\qquad .695^2+.7181^2<1.
\]
This covers complete visits also when several labels coincide. The half budgets now give $3rdt=2$. By the unrestricted reduction, $L=2$ and $\Area=t/16$.

The exterior comparison extends to an entire interval of steep slopes. For $t\ge5.67$ put $J=1+t^2$, $d=\sqrt J$ and keep the four normals $A,B,K,D$ above. On each half select one support for $A$. We claim that any strict ordered obstruction with a selected visit at or before its foot has length at least
\[
             \frac{230t}{99\sqrt J}\ge2.28>D_\infty .
\]
The first numerical inequality follows by squaring at $t=5.67$ and monotonicity, and the last follows from the strip estimate. Thus, to prove any lower bound up to $D_\infty$ in this range it suffices to treat the orders in which both selected visits occur strictly after the feet when measured towards $Y$.

Arrange the early visit on the left by reversal and reflection. Since $K$ has lower rank than $A$ unless they support the same vertex, its visit is also by $F$. Use (Z1) at $(-t,1),(t,1),(t,-1)$ with respective weights $63,86,81$, dividing all loads by $99J$. Before division the left forces are
\[
     (0,-68J),\quad86A,\quad126B,\quad81K ,
\]
and on the reflected right they are
\[
     (0,-81J),\quad63A,\quad172B,\quad162D .
\]
The two base contributions total $-149Jy_0$. The term $81Jy_1$ is again the correction at $Y$. This gives the claimed payment provided the partial sums meet the norm bound.

For an explicit check, let $f,i,j,k\in\{0,1\}$ indicate the presence of the four respective terms after a complete visit. On the left impose $f\le i,k$, meaning $f\le i$ and $f\le k$. No restriction is needed on the right. A partial sum before division is $(-2tX,Ut^2+V)$ with
\[
\begin{array}{c|ccc}
 & X& U& V\\ \hline
 \text{Left}&86i+63j+81k&-68f+86i-81k&-68f-86i+126j+81k\\
 \text{Right}&63i+86j+81k&-81f+63i&-81f-63i+172j-162k .
\end{array}
\]
Set $b=5.67^2$. For $q=t^2-b$ the difference of squared norms is $Pq^2+Qq+H$ where
\[
 P=99^2-U^2,\qquad Q=2bP+2(99^2-UV)-4X^2,\qquad
 H=99^2(1+b)^2-4bX^2-(Ub+V)^2.
\]
For $f=0$ use all eight triples. For $f=1$ use $(1,j,1)$ on the left and all eight triples on the right. Direct substitution gives the following integer lower bounds.
\[
\begin{array}{c|rrrr}
 &\text{Cases}&P&Q&H\\ \hline
 \text{Left}&10&2405&78554&47940\\
 \text{Right}&16&3240&104868&27471
\end{array}
\]
Each polynomial is positive for every $q\ge0$. This proves the claim by summation by parts. It removes the exterior cases in particular for both paired-arc branches, independently of the moving-contact estimates.

\subsubsection{The paired arcs for angles at least 80 degrees}
We now take $80\dd\le\alpha\le90\dd$ and use two arcs on each arm.

For $W\ge1$ let $B=W/2$. Here $u,v,w$ denote the actual arc bearings. Define
\[
\begin{aligned}
 m&=\sqrt{W^2-c^2},& h_*&=(B-c\rho)/\mu,& Y_P&=(c-B\rho)/\mu,\\
 J&=3-8s^2,& X&=c-sB/c,& Y&=s+JB,\qquad Q=\sqrt{X^2+Y^2},\\
 u&=2\arctan(B/Y_P),& v&=\arg(X+iY),& w&=\pi/2-\arctan(m/c)-2\epsilon .
\end{aligned}
\]
Take $W=1$ for $\Psi(1)\ge0$, and otherwise solve $\Psi(W)=0$ at $.12<m<.32$, where
\[
 \Psi(W)=2\mu m/W-\frac{c^2-h_*^2}{c^2+h_*^2}
                 +\rho\left(J\sin v-(s/c)\cos v\right).
\]
On $W\ge1$ the first term increases strictly, the second increases since $h_*>0$, and the last is $2\rho\,dQ/dW$, nondecreasing by convexity. Thus the selected root is above one when $\Psi(1)<0$. The interval tests give existence. At the switch $m=s$ lies in the uniqueness window.

The following construction uses two circle centres on each arm.

Set $P=(B,Y_P)$, $T=(W,0)$, $F=0$, $C_1=P+\rot_{2\epsilon}(T-P)$, $C_2=\rot_{-2\epsilon}T$. Follow the tangent from $F$ to $C_2+c n(w)$, sweep to $v$, transfer along the common tangent to $C_1+c n(v)$, sweep to $u$, and take the tangent to $P$. Reflect and reverse. Indeed
\[
 \begin{aligned}
 C_2+c n(w)&=m d(w),\qquad C_1-C_2=(\rho/\mu)(X,Y),\\
 P-C_1-c n(u)&=h_*d(u).
 \end{aligned}
\]
The length is
\[
 L_P=2[m+h_*+\rho Q/\mu+c(w-u)].\tag{P}
\]

At $80\dd$, $3s-4s^3=1/2$, $W=1$, $u=v=w=\pi/3$. The pointed shoulder has $a=b=\pi/3$ and $q=\tan(\pi/18)$. Substitution gives two unit segments in both descriptions. The steep-angle selectors in the table are
\[
\begin{array}{ll}
 \theta_{16}:\ W=1\text{ on }U_0,&
 \theta_{17}:\ a=A\text{ on }U_1,\\
 \theta_{18}=4\pi/9,\quad L=2,&
 \theta_{19}:\ \Psi(1)=0 .
\end{array}\tag{S1}
\]

The middle row of Figure 7 illustrates the fixed-span and free-span paired-arc constructions at \(81^\circ\) and \(86^\circ\), respectively. Each arm contains two circular arcs of equal radius but different centers, separated by a nonzero common tangent. The fixed-span construction satisfies \(W=1\), whereas the free-span construction uses the selected solution \(W_*>1\) of \(\Psi(W)=0\). The lower-left panel provides a detailed view of the paired-arc geometry near the strip limit at \(89^\circ\).

\subsubsection{Paired-arc feasibility}
The guards give $0<u\le v\le w<\kappa$, $2\epsilon<p-w\le p-u<u$. Also $u=4\epsilon+2\arctan(h_*/c)$ by tangent addition, and $h_*\ge s$ since $B\ge\sin3\epsilon$. Thus $u\ge6\epsilon$.

Use $J(\phi)=C_1+c n(\phi)$ on $[u,v]$ and $C_2+c n(\phi)$ on $[v,w]$. At $v$ either endpoint of the transfer may be used. Two moving ranges suffice.
\begin{center}\small\strutrow
\begin{tabular}{@{}lllll@{}}\hline
Bearing & Primary & $+p$ & $-p$ & Sum\\\hline
$p-\phi$ &$P$&$F$&$J(\phi)^*$&$n(\phi)\cdot(J(\phi)-C_1)$\\
$p+\phi$ &$F$&$T$&$J(\phi)$&$n(\phi)\cdot(J(\phi)-C_2)$\\\hline
\end{tabular}
\end{center}
Both sums are at least $c$ since $n(\phi)\cdot(C_1-C_2)=(\rho Q/\mu)\sin(v-\phi)$. All remaining ranges have fixed witnesses.
\begin{center}\small\strutrow
\begin{tabular}{@{}llll@{}}\hline
Range & Primary & $+p$ & $-p$\\\hline
$[0,p-w]$ &$P$&$F$&$T$\\
$[p-u,p-u+2\epsilon]$ &$P$&$F$&$P$\\
$[p-u+2\epsilon,\kappa]$ &$F$&$F$&$P$\\
$[\kappa,p+u]$ &$F$&$T$&$P$\\
$[p+w,\pi]$ &$F$&$T$&$F$\\\hline
\end{tabular}
\end{center}
The ends $0,\pi$ give $2sY_P+cW,cW$. Tangency permits the indicated endpoint replacements. At $-2\epsilon$ and $2\epsilon-u$ the projection of $P$ equals $c$. At the internal change $\theta=p-u+2\epsilon$ its companion uses $2\epsilon-u$, and the primary $P$ has nonnegative projection since $\theta\le\pi/2-u/2$. At $\kappa$ the primary vanishes and the companion uses $-2\epsilon$. All fixed spans now follow by sine interpolation.

\subsubsection{Paying for the paired arcs}
Again suppose $V\ge2\epsilon$. Take unit density on $[p-v,p-u]$ and $[p+v,p+w]$ and both reflected bands, and use the same three atom locations as in the shoulder bound with
\[
 \lambda=\frac{\sin u-2s[\cos(u-\epsilon)-\cos(v-\epsilon)]}{\mu},\qquad
 \nu=\frac{\Psi}{c\mu},\qquad g=2s\lambda+\nu.
\]
Both weights are nonnegative. Use the same bottom share. Taking all three forces from each term of (9) gives the following bands before $\kappa$ in decreasing spatial order, with overlapping densities added.
\[
\begin{array}{cc}
\text{Bearing range} & \text{Density}\\
{}[p+v,p+w] &2s\\
{}[2p-v,2p-u]&1\\
{}[\pi-2\epsilon-w,\pi-2\epsilon-v]&1
\end{array}
\]
They are in the quadrant with both normal components nonpositive by the bearing bounds. Adding $g n(\kappa)$ brings the sum to $-d(w)$. Use $g\le2\sin(\kappa-w)$ exactly as in the shoulder bound. The unit band from $w$ to $u$ takes it to $-d(u)$. In the low band $[p-v,p-u]$ the dot product with the new normal is
\[
 \sin(y-u)+2s\sin(p-u-y).
\]
Its two endpoint values are negative. Add $\lambda n(2\epsilon)$ at the end. The final sum is $(-X_c,0)$ with
\[
 X_c=\cos u+2s[\sin(v-\epsilon)-\sin(u-\epsilon)]+\lambda\rho<1 .
\]
The exterior absolute component bounds are
\[
 X_c-\lambda\rho,\qquad gs+\sin w-\sin u+
             2s[\cos(u-\epsilon)-\cos(v-\epsilon)].
\]
The second sums the downward bands and adds $gs$ as before. Their squared sum is below one. This covers every prefix as in the shoulder bound. The exact identity
\[
 L_P-c[2(w-u)+2\lambda+\nu]=c\nu(W-1)=0
\]
gives the lower bound. The validation below specifies the identity and sign checks.

There is a direct proof of the strip constant which also gives an error estimate at finite slopes. Put
\[
 u_c=2\arctan t_c,\qquad v_c=\arccos(\cos u_c/2),\qquad
 D_\infty=2(\sin u_c+v_c-u_c).
\]
The free caliper in height units has length $D_\infty$ and width at least one in every direction, by Section~\ref{sec:caliper}. Conversely, any strip escape, scaled by $t_c/2$, escapes the unit-base triangle of slope $t_c$, since that triangle has height $t_c/2$. The lower bound in row 1 proves minimality among all strip escapes.

For $t>\sqrt3$ one has, without using the paired paths,
\[
 \frac{D_\infty t}{t-\sqrt3+2D_\infty}\le L(t)\le D_\infty .
 \tag{E1}
\]
Indeed let an escaping curve have length $\ell$. For each heading choose a triple satisfying (R1). In its work replace $t$ by $\sqrt3$ at the same heading and points. The resulting three forces balance and all have norm two. Subtracting the position of the middle visit bounds the new work by $2\ell$ in every visit order, including ties. The difference of the two works is $(t-\sqrt3)\Re(u(b-c))$. If $t>2\ell$, the width in every direction is at least $(t-2\ell)/(t-\sqrt3)$. Rescaling to width one gives $\ell\ge D_\infty(t-2\ell)/(t-\sqrt3)$. This inequality is immediate when $t\le2\ell$. The strip trial gives the upper bound, proving (E1) and convergence.

For precision, the following rational enclosures suffice to round the limit in Table~\ref{tab:law}.
\[
\begin{aligned}
 .52179505479749&<t_c<.52179505479750,\\
 .82025831358232&<\sin u_c<.82025831358237,\\
 .3135103485466&<\sin(v_c-u_c)<.3135103485469,\\
 .318887507137&<v_c-u_c<.318887507139,\\
 2.27829164143&<D_\infty<2.27829164145 .
\end{aligned}
\]
Use the signs of $P_c$, the double-angle formulas and $\sin(v_c-u_c)=\cos u_c(\sin v_c-\tfrac12\sin u_c)$. To check the fourth line, divide each proposed endpoint by $3^8$ and use $|\sin x-x+x^3/6|\le5x^4/96$ for $0\le x\le1$. Apply the increasing map $y\mapsto3y-4y^3$ on $[0,1/2]$ eight times. The two resulting intervals lie respectively below and above the preceding sine enclosure.

The lower-right panel of Figure 7 shows the limiting optimal path for a strip of width one. As \(\alpha\) tends to \(90^\circ\), the two circle centers on each arm coalesce and the intervening tangent disappears. The limiting escape length is
\[
D_\infty=2(\sin u_c+v_c-u_c)
=2.2782916414\ldots.
\]
The strip is understood as the limiting case of the isosceles family, rather than as a nondegenerate triangle at \(\alpha=90^\circ\).

At $s=0$ the last selector becomes $2m/W=(1-B^2)/(1+B^2)$, $m=\sqrt{W^2-1}$. On writing $B=x_*$, squaring gives $3x_*^6+9x_*^4+x_*^2-1=0$. The positive root in $(.521,.522)$ satisfies the unsquared test. Substitution gives $2(\sin u_c+v_c-u_c)$ from the shallow law. A fixed unit-base triangle at $90\dd$ is not part of this limit argument.

\begin{figure}[p]
\centering\includegraphics[width=.88\linewidth]{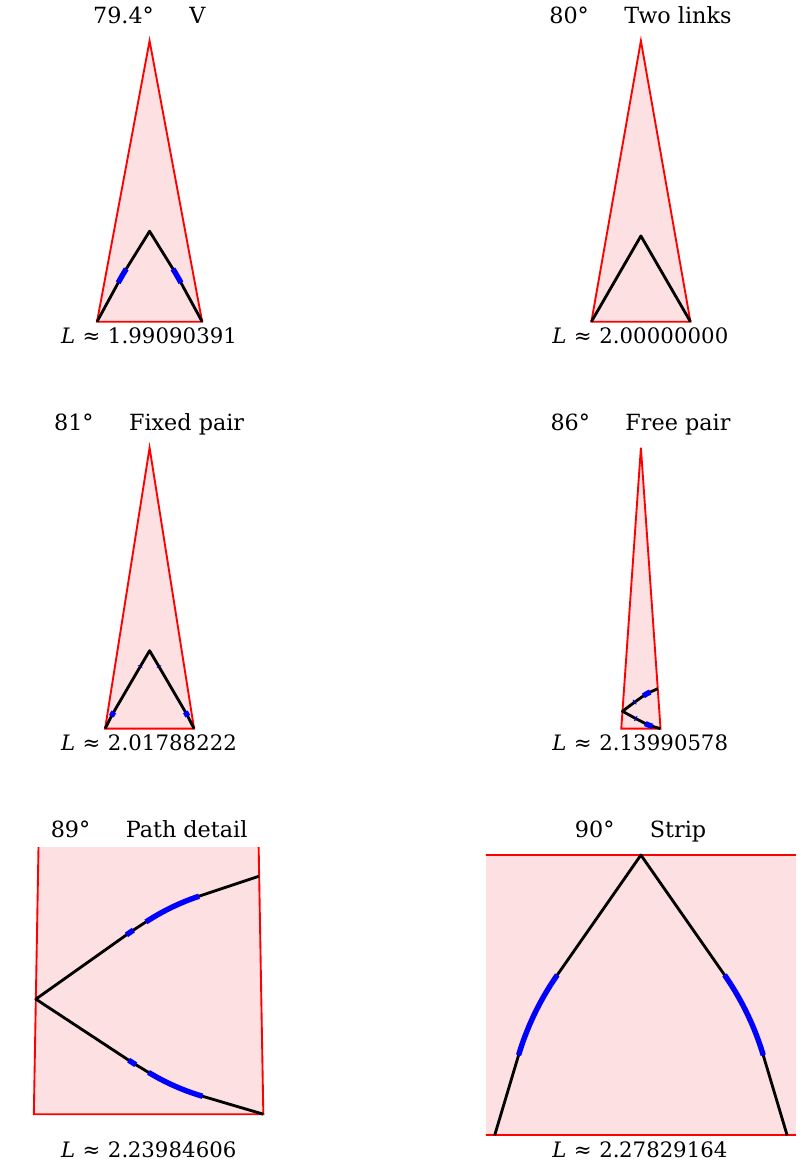}
\caption{The pointed shoulder, two equal links, the paired arcs and the limiting path for a strip of width one. At $80\dd$ the arcs disappear.}\label{fig:atlas4}
\end{figure}

\subsubsection{Symbolic and interval checks}
There are 30 scalar identities to verify. Work over rational functions with $x=\tan(\epsilon/2)$. For the shoulder adjoin $y=\tan(a/2)$ and $q$ as indeterminates. Apply the rotation
\[
 d(2\arctan y)=((1-y^2)/(1+y^2),2y/(1+y^2))
\]
to form angles by multiplication. For the three free-branch identities reduce the numerator modulo $z^2-3$ with $\sin a=z/2$. For the pair instead set $m=2yc/(1-y^2)$, $W=c(1+y^2)/(1-y^2)$ and write $(\cos v,\sin v)=z(X,Y)$ with $z=1/Q$. In the length identity replace $Q$ by $(X^2+Y^2)z$. All resulting numerators vanish.

For example the integral on a decreasing list of bearings from $h$ to $l$ contributes $d(h)-d(l)$ per unit density. Adding these differences to the initial bottom share, then adding $g n(\kappa)$ and $d(w)$, gives two zero residuals on the pair. The analogous shoulder residual uses $d(b)$. These vector identities, the low-band terminal vectors and both total lengths are checked in the same ring.

The interval comparison uses $s=\cos\alpha$ in $[0,.25767]$. It isolates the last four switches in intervals of radius $.00001$ around $.24512,.19411,.17365,.13195$, respectively. It checks the derivative sign throughout each isolator, then bisects with opposing endpoint signs. Width is increasing in $s$ on the free chart. $\Psi(1)$ is increasing in $s$ on the two paired charts. The pointed test $f(A,q_1(A))$ stays positive on its selected side.

\begin{center}\small\strutrow
\begin{tabular}{@{}lrrl@{}}\hline
Chart & Cells & Start in $t$, approximately & Root coordinate\\\hline
Free &30&3.750000&Explicit\\
Constrained &1,180&3.955167&$\tan(a/2)$\\
Pointed &43&5.053743&Explicit\\
Fixed pair &89&5.671282&Explicit\\
Free pair &266&7.512568&$m$\\\hline
\end{tabular}
\end{center}

\subsubsection{Checks at the boundaries}
On the implicit charts write $R(s,x)=0$ for the selector. Each cell starts with the full stated $x$ interval. Verify $R_x>0$ and form $x_0-R(s,x_0)/R_x(s,I)$ at the interval midpoint. Intersection with a slightly padded image retains every possible root. Strict inclusion of an image proves existence for every $s$ in the cell by the scalar interval Newton argument. Uniqueness already holds on the full initial interval. Differentiate with $x'=-R_s/R_x$.

The endpoint comparison uses integer endpoints in units $10^{-180}$. The indicator $+1$ or $-1$ selects a zone of adjacent cells at the lower or upper cosine end. For the following expressions that vanish at a junction the test in that zone is a derivative into the chart. Everywhere else use the value.
\begin{center}\small\strutrow
\begin{tabular}{@{}lll@{}}\hline
Chart & Lower $s$ end & Upper $s$ end\\\hline
Free shoulder &$W-1$&\\
Constrained &$\sin(a-A)$&$\nu,\ 2\sin(\kappa-b)-g$\\
Pointed &$\sin(b-a)$, reflected bracket&$f$\\
Fixed pair &&$\sin(v-u),\sin(w-v)$\\\hline
\end{tabular}
\end{center}
The first three coincidences follow by the shoulder substitutions. At $80\dd$ the reflected bracket is $R[\tan(\pi/18)-\tan(\pi/18)]$. The bracket in the heading test, the two reflected derivatives, bearing order, lengths, multiplier signs, exterior squared slack and the small-cut comparison are all included.  The indicated bounds are obtained separately on each cell.

\begin{figure}[p]
\centering\includegraphics[width=.99\linewidth]{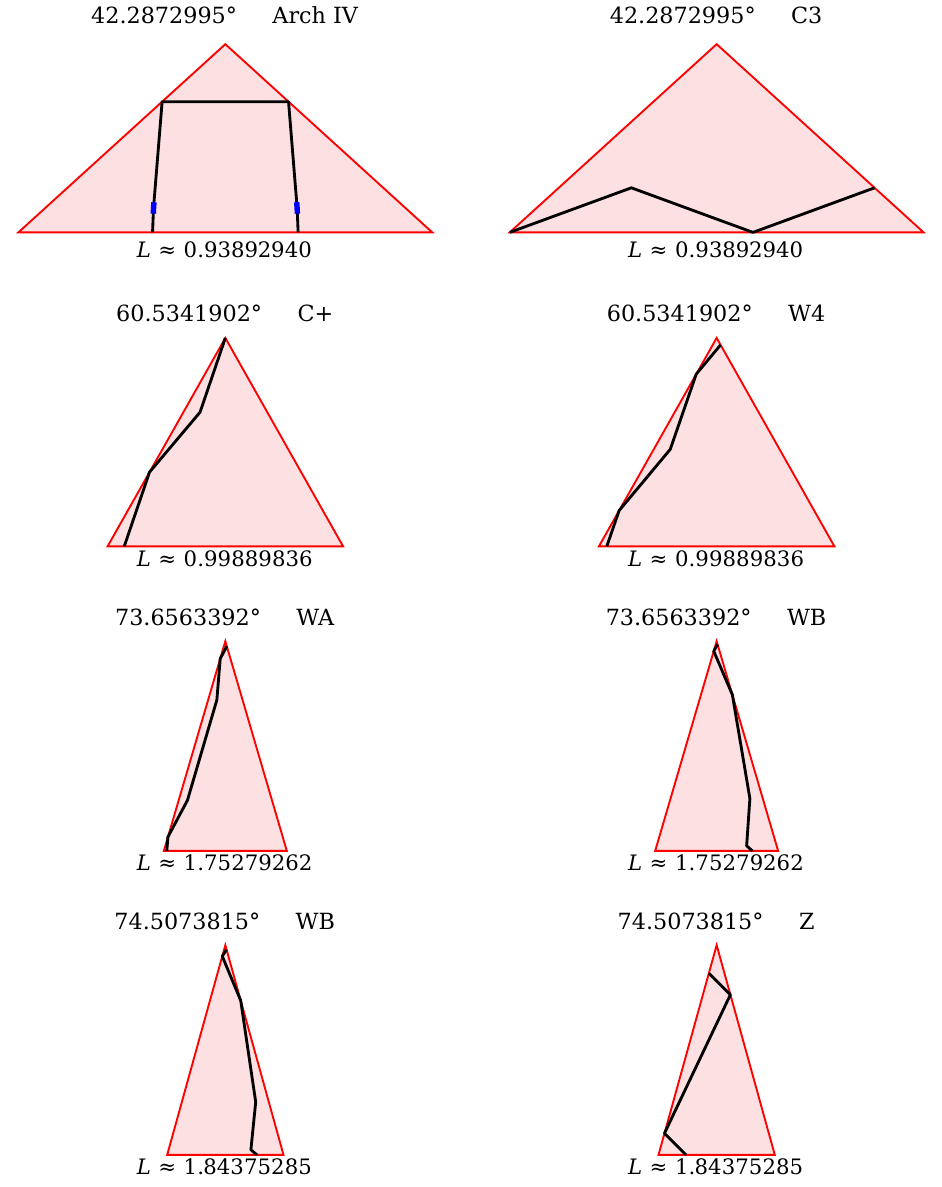}
\caption{Pairs of optimal paths at four exact changes of geometry. Read each row from left to right. The upper pair occurs at the first local minimum of area.}\label{fig:ties}
\end{figure}

\subsection{The two low corners of the worm area graph}
As shown in Figure 1, the covering-area function has two prominent low corners near \(42.28730^\circ\) and \(75.57713^\circ\). Both occur at changes in the geometry of the minimizing escape path, rather than at stationary points within a single smooth branch. Their exact locations and corresponding areas are determined below. The first local minimum of the covering area occurs at the crossing between Arch IV and the central zigzag \(C_3\), whose two optimal geometries are displayed in the upper row of Figure 8.

\begin{figure}[H]
\centering\includegraphics[width=.99\linewidth]{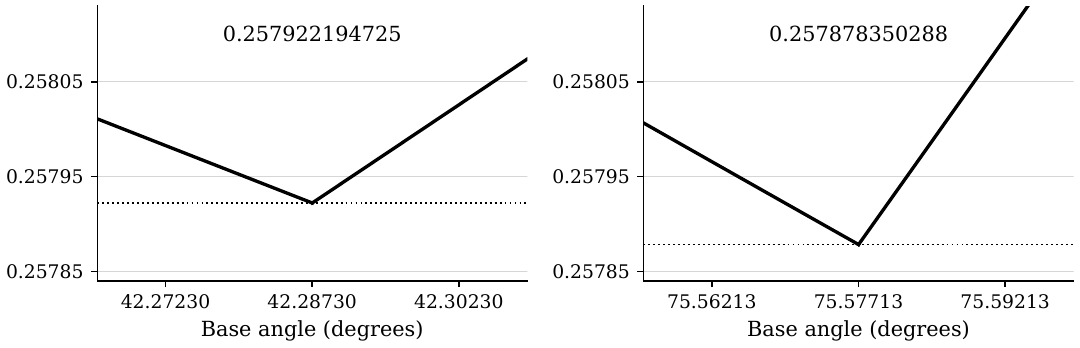}
\caption{The first and second area minima with identical vertical scales. Each dotted line is the corresponding minimum level. On either side of a crossing, the smaller length gives the larger area.}\label{fig:minima}\label{sec:valleys}
\end{figure}

Figure 9 presents enlarged views of the covering-area function near its two local minima, using identical vertical scales to facilitate direct comparison. The first minimum occurs at \(\alpha=42.2872995473\ldots^\circ\), with area \(0.257922194725\ldots\), whereas the second occurs at \(\alpha=75.5771303689\ldots^\circ\), with area \(0.257878350288\ldots\). Both minima are associated with crossings of competing escape-length branches. The second is smaller by approximately \(4.3844437532\times10^{-5}\), a difference that requires sufficiently precise evaluation to resolve reliably.

To derive both small areas directly in unit-base coordinates, put $r=t$, $J=1+r^2$, $c=1/\sqrt J$, $s=rc$. Write $C_v=(1-v^2)/(1+v^2)$ and $S_v=2v/(1+v^2)$ in the next calculation only. On the selected arch IV set
\[
 p=\tan((\pi/2-b)/2),\qquad q=\tan((\pi/2-a)/2).
\]
The following expressions involve only $p,q,r$.
\[
\begin{aligned}
 d &= (1-c)/(2c),\\
 x &=\frac{Js-r^2 C_p+r S_p-2(C_p+rS_p)d}
                  {-2(r^2-1)C_p+4r S_p},\qquad y=r/2-rx,\\
 O_x&=\frac{(r^2-1)(2x+d)-r^2}{J},\qquad
 O_y=\frac{r(1-4x-2d)}{J},\\
 B_0&=\frac{(r^2-1)C_q+2C_p+2r(S_p-S_q)}{J},\\
 \rho_0&=\frac{2S_p-2rC_p+2rC_q-(1-r^2)S_q}{2r}.
\end{aligned}
\]
Use the two equations
\[
\begin{aligned}
 1-S_q-rC_q-\tfrac2J[2r(C_p-C_q)-(1-r^2)(S_p-S_q)]&=0,\\
 (x-O_x)C_q+(y-O_y)S_q-s&=0 .
\end{aligned} \tag{10}
\]
In particular $p$ and $q$ are algebraic functions on the isolated IV branch. Let
\[
\begin{aligned}
 F_-(r)&=rB_0+4s(\arctan q-\arctan p)+2s(1-c)\rho_0
                        -\frac{3r}{\sqrt{1+9r^2}},\\
 D_z(r)&=5(1+r^2)-4\sqrt{r^4-7r^2+1},\qquad \epsilon=\pi/2-\arctan r,\\
 F_z(r)&=\frac3{\sqrt{D_z(r)}}-2\sin(3\epsilon-\pi/6)-\pi/3+4\epsilon .
\end{aligned} \tag{11}
\]
The first slope $t_-$ is the unique zero of $F_-$ on $I_-=[.90,.91]$ with (10) on IV. The second slope $t_z$ is the unique zero of $F_z$ on $I_z=[3.88,3.89]$. In the first system the selected solution has $0.0198<p<0.0199$ and $0.0404<q<0.0405$ at the zero. With $D_-(r)=1+9r^2$, the two exact minimum triples are
\[
 {\displaystyle
  (\alpha_i,L_i,\Area_i)=
  \left(\arctan t_i,\ \frac{3t_i}{\sqrt{D_i(t_i)}},\
                 \frac{D_i(t_i)}{36t_i}\right),\quad i\in\{-,z\}.} \tag{12}
\]
The word minimum here refers to area. The length is evaluated at the same angle.

To prove these identities, transform an arch point $(X,Y)$ to $(d-rX/2,rY/2)$. Since $B=r/(1+\sqrt J)$ on IV, $d=rB/2$. The top contact becomes $(x,y)$, with $x=rD/2$, and $J(P)$ in the earlier notation maps to $(O_x,O_y)$. The radius becomes $s$. The first endpoint tangency is $(d-O_x)C_p-O_y S_p=s$. Solving for $x$ gives the displayed quotient. Its denominator is positive on the indicated branch. The other tangency is the second equation of (10). Substituting $m=a$, $(\cos b,\sin b)=(S_p,C_p)$ and $(\cos a,\sin a)=(S_q,C_q)$ in the two position derivatives gives
\[
 A_y=B_0,\qquad A_x=2r\rho_0/J,\qquad
 rBA_x=2s(1-c)\rho_0.
\]
The equation $E_x=0$ is the first line of (10). Finally $b-a=2(\arctan q-\arctan p)$, so (8) gives $F_-=r\Phi_{\rm IV}-C_3$. The steep law gives $rF_z=Z-U_0$. Substitution in (T) proves (12).

There is also a specification by a definite integral without an unknown crossing in either limit. Define $\mathbf1_{<0}(x)$ to be one for $x<0$ and zero otherwise. If $l_i$ is the left endpoint of $I_i$, then
\[
                 t_i=l_i+\int_{I_i}\mathbf1_{<0}(F_i(r))\,dr. \tag{13}
\]
The strict signs of the two length differences on either side of their unique zeros imply (13) immediately. Thus (12) gives closed expressions in the two selected roots, and (13) is an exact quadrature for each root. This does not establish elementary expressions for the roots themselves.

For an independent check apply the contraction test to (10)--(11) in dimensions three and one. Let $f$ denote the residual vector, $z$ a rounded centre, $A$ a rounded inverse Jacobian at $z$ and $X$ the closed maximum-norm box of radius $10^{-136}$ about $z$. With outward-rounded arithmetic one obtains in each case
\[
 \|Af(z)\|_\infty<10^{-155},\qquad
 \sup_{v\in X}\|I-Af'(v)\|_\infty<10^{-120}.
\]
Consequently $v\mapsto v-Af(v)$ maps $X$ strictly into itself and is a contraction. Its derivative bound implies that $Af'(z)$, hence $A$, is invertible. The fixed point is a unique zero in the box. Recomputing (12) on the boxes gives intervals inside the independently obtained crossing intervals. The following comparison extends the conclusion from these local calculations to the entire angle range.

\begin{theorem}\label{thm:valley}
The unique global minimum of $\Area$ is attained at $t_z$. The smaller-angle corner at $t_-$ is a strict local minimum. The indicated decimals are truncated.
\[
\begin{array}{c|cc}
 & t_- & t_z\\\hline
 t &0.90952487285872529717\ldots &3.88829900119322916919\ldots\\
 \alpha &42.2872995472958643\ldots\dd&75.5771303689185794\ldots\dd\\
 L &0.93892939701076359637\ldots&1.94152232884468679860\ldots\\
 \Area &0.25792219472527362467\ldots&0.25787835028774164332\ldots
\end{array}
\]
In particular $\Area(t_-)-\Area(t_z)=0.00004384443753198134518\ldots$.
\end{theorem}
\begin{proof}
An initial exclusion follows from the three direct comparisons without any slope subdivision. Write $\tau=.90986615$ and $A_0=(1+9\tau^2)/(36\tau)=\Area(\tau)$. Every global minimizer belongs to
\[
       (.74673,\tau]\ \cup\ (3.63342,5.35664).                   \tag{M0}
\]
Indeed $L(t)\le D_\infty\min(t/2,1)$ by (N), row 1 and the strip trial. Thus $\Area(t)\ge\max(1/t,t/4)/D_\infty^2$. The upper bound $2.27829164145$ for $D_\infty$ gives strict exclusion at both outer ends by rational comparison with $A_0$. On $(\tau,\sqrt3]$ the area in (Z2) is strictly increasing. For $\sqrt3\le t\le3.63342$ the scaled zigzag yields
\[
 \Area(t)\ge\frac{1+9t^2}{9t(1+t^2)}
 \ge\frac{1+9(3.63342)^2}{9(3.63342)(1+(3.63342)^2)}>A_0.
\]
The middle inequality follows by differentiation for $t\ge1$. This proves (M0). Finer comparisons are required within the two surviving intervals.

For $a\le t\le b$ with $a>0$ take any upper bounds $A,B$ for $L(a),L(b)$. Equation (N) gives
\[
 \Area(t)\ \ge\ \max\left\{\frac{a^2}{4t A^2},\frac{t}{4B^2}\right\}
 \ \ge\ \frac{a}{4AB}.
\]
Use the upper bounds at consecutive tenths of a degree except for the four intervals making up $[42.2,42.4]$ and $[75.4,75.6]$ in degrees. Next to either degenerate endpoint use the strip construction, $L\le2.28\min(t/2,1)$. The 896 rational comparisons from these bounds exceed $.25800725$, strictly above both corner areas. This part uses only feasible paths.

On a smooth portion the derivative of the area has the sign of $L-2tL'$. In the first neighborhood this expression is negative on IV by the implicit derivative bounds on 26 cells. For $C_3$ its sign is that of $9t^2-1$, positive here. On $[3.83,3.90]$, containing the second neighborhood, the tests by direct differentiation give negative sign for $Z$ and positive sign for $U_0$ on 700 cells each. Use each expression on its selected side. The strict crossing comparisons now give the two local minima and exclude equality anywhere else at the lower value. Evaluating the enclosing intervals in (12) gives the displayed truncations.
\end{proof}

The corner-shaped profiles in Figure 9 reflect the change in the sign of the area derivative across the two branch crossings. The area decreases on Arch IV and increases on \(C_3\) near the first crossing; similarly, it decreases on \(Z\) and increases on \(U_0\) near the second crossing. Neither minimum is obtained by imposing a zero derivative within an individual smooth branch.

Figure 10 illustrates two geometrically distinct minimizing escape paths at the globally optimal base angle \(\alpha_z=75.5771303689185794\ldots^\circ\). The steep zigzag \(Z\) consists of three straight links, whereas the free shoulder \(U_0\) contains five straight links and two circular arcs. At the exact crossing \(Z(t_z)=U_0(t_z)\), both constructions attain the common unit-base escape length \(L=1.9415223288446868\ldots\), corresponding to the least unit-worm covering area \(\mathcal{A}=0.2578783502877416\ldots\). Thus, although the globally minimizing base angle is unique, the minimizing escape-path geometry at that angle is not unique.

The scale of this difference illustrates (R8). Use the last row of the theorem with outward rounding. For $m=109$ and $n=108$,
\[
 (1+109^{-2})^2\,(0.25787835028774164333)
 <0.257921763<0.25792219472527362467 .
\]
Thus $C_nY_n(t_z)\le C_n^2\Area(t_z)<\Area(t_-)\le Y_n(t_-)$.
This calculation bounds the resolution needed to separate these two slopes. It uses the proved crossing enclosures and does not require solving the large finite programs.

\begin{figure}[t]
\centering\includegraphics[width=.9\linewidth]{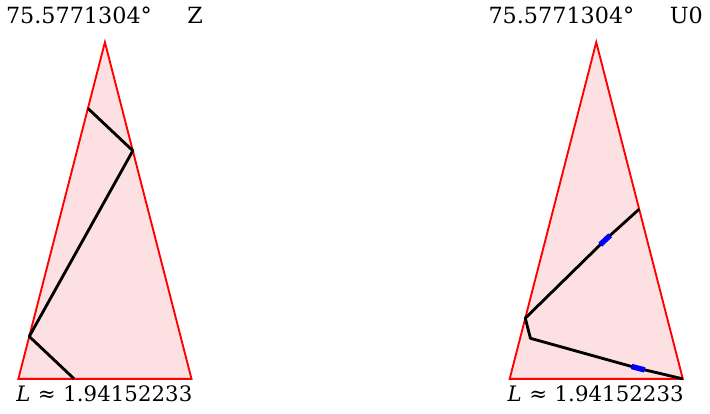}
\caption{Two geometrically distinct optimal escape paths at the unique base angle minimizing the unit-worm covering area in the isosceles family. Both the steep zigzag \(Z\) and the free shoulder \(U_0\) attain the same unit-base escape length at \(\alpha=\arctan t_z\).}\label{fig:tie}
\end{figure}
\subsubsection{Comparison with Gibbs}\label{sec:gibbs}
Gibbs \cite[pp.~3--16]{Gibbs} proposed eleven phases. We use the angles in the headings of version~1 and the more precise estimates on p.~16. His search starts with random unit polylines of up to about eight vertices and compares the scales required to fit them. The curved paths are subsequent geometric conjectures. Gibbs expressly distinguishes these conjectures from proofs. Two issues have to be separated. Even an exact computation of the scale of one path leaves open the supremum of the required bases over all unit paths. Moreover, two very close values of that scale can correspond to different numbers, radii and orders of contacts.

We compare shapes independently of rigid motion and reversal of traversal. Count maximal nonzero straight links and maximal circular arcs on the entire open path. Never count the closing chord of the hull. Merge adjacent collinear links with the same direction and adjacent arcs of the same circle turning in the same sense. Table 3 summarizes the numbers of maximal straight links and circular arcs in the minimizing constructions associated with the angle law of Table 1. In addition to the component counts, the table identifies geometric distinctions that cannot be inferred from the number of pieces alone, such as the different positions of the corners in the two four-arc constructions, the different circle centers in the paired-arc paths, and the activation of width constraints in the stationary arches and shoulders. The indexed contact families have component counts that increase with the layer depth, while the branches \(L\), \(R\), and \(S\) contain infinitely many pieces. These counts describe the constructed minimizing paths and do not, by themselves, constitute a general assertion of uniqueness. The exact subdivision, including the indexed angles, is that of Tables~1 and~2.

\begin{table}[htbp]
\centering\small
\caption{Straight links $l$ and circular arcs $a$ of the minimizing paths. Counts refer to interiors, except for the two singleton rows. At a junction use the surviving pieces of each tying construction. The last column identifies a change that a drawing can obscure.}\label{tab:pieces}
\renewcommand{\arraystretch}{1.14}
\setlength{\tabcolsep}{4pt}
\begin{tabular}{@{}llccl@{}}\hline
Row&Family&$l$&$a$&Geometric distinction\\\hline
1&Caliper&4&2&Pointed summit\\
2&Truncation&5&2&Horizontal top\\
3&Four arcs I&9&4&Corner between the arcs\\
4a&Four arcs II&9&4&Corner after the arcs\\
4b&$A_N^-$&$6N+7$&$4N+2$&Short terminal\\
4c&$B_N^-$&$6N+9$&$4N+4$&Second terminal radius\\
4d&$\mathcal L$&$\infty$&$\infty$&Lower infinite branch\\
4e&$M_*$&5&2&Only the common circle per arm\\
4f&$\mathcal R$&$\infty$&$\infty$&Upper infinite branch\\
4g&$\mathcal S$&$\infty$&$\infty$&Additional outer arc\\
4h&$B_N^+$&$6N+11$&$4N+6$&Outer arc and long terminal\\
4i&$A_N^+$&$6N+9$&$4N+4$&Outer arc and short terminal\\
4j&$B_0^+$&11&6&Three arcs per arm\\
5&$A_0^+$&9&4&Two arcs per arm\\
6&I&5&2&Centre $O(P)$\\
7&II&7&4&Transfer at bearing $m$\\
8&III&5&2&Centre $J(P)$\\
9&IV&5&2&Width bound attained\\
10, 11&$C_3,C_+$&3&0&Scale law changes at $60\dd$\\
12&$W_4$&4&0&Pointed middle\\
13, 14&$W_A,W_B$&5&0&Outer inclinations differ\\
15&$Z$&3&0&Unequal middle and end links\\
16, 17&$U_0,U_1$&5&2&Span becomes constrained\\
18&$V$&4&2&No horizontal top\\
18a&$4\pi/9$&2&0&Two unit links\\
19, 20&Paired arcs&6&4&Two centres per arm\\\hline
\end{tabular}
\end{table}

\begin{figure}[htbp]
\centering\includegraphics[width=.94\linewidth]{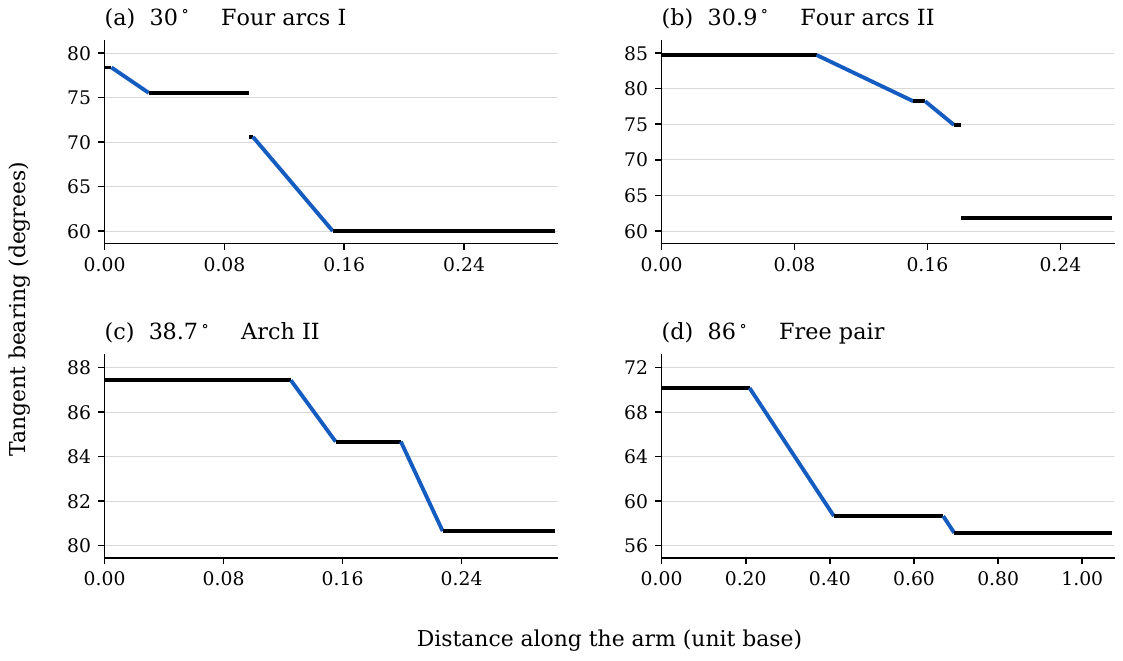}
\caption{Bearing along one arm up to $P$, excluding any horizontal top. A horizontal black interval is a link. Each blue interval is an arc, with slope $-1/r$ in radians per unit length for its unit-base radius $r$. A jump is a corner. In (c) the two slopes differ. In (d) they agree but a nonzero tangent separates the circles.}\label{fig:bearings}
\end{figure}

\emph{Calipers and the proposed tunnel (phases 1--3).}
Truncation begins at $\theta_1$, already before $28\dd$. A second arc enters each arm at $\theta_2$, inside Gibbs's truncated range. To distinguish two four-arc paths write $S$ for a link and $C_r$ for a circle piece of radius $r$ in height units. From $F$ to the top point $P$ the two orders are
\[
 \begin{array}{ll}
 \theta_2<\alpha<\theta_3 &: S\, C_k\, S\, S\, C_1\, S,\\
 \theta_3<\alpha<C_0^- &: S\, C_k\, S\, C_1\, S\, S .
 \end{array}
\]
The first corner is $I$ in Section~2.5, the second is $G_0$ in Section~2.6. The two orders differ by the position of a jump in tangent bearing. Moving the whole triangle cannot interchange them. At $\theta_3$ two widths tie. Figure ~\ref{fig:bearings} provides a complementary representation of selected curved constructions by plotting tangent bearing against arclength along one arm. Straight links correspond to horizontal intervals, circular arcs correspond to intervals of constant nonzero slope, and corners appear as discontinuities in tangent bearing. This representation distinguishes differences in radii, circle centers, and component order that may be difficult to identify directly from the geometric drawings.

Gibbs's tunnel uses one circular piece per arm. His reciprocal-altitude sum gives radius $k/(1+k)$ when the altitudes used are $1,k$ in height units. This is exactly the common radius in (C2), but the other terms there need not vanish. For example the constructions at $31\dd$, $31.03\dd$ and $31.5\dd$ have six, eight and infinitely many circular pieces, respectively. At $M_*$ the common arc alone remains on each arm. At $32.37\dd$ an additional outer arc is present. The return through $B_N^+,A_N^+$ is followed by $B_0^+$ and $A_0^+$. Even at $36\dd$, where the count agrees with the tunnel, the radius is $1$ in height units.

Here is a direct count for the indexed rows. If the arm has $j$ circular pieces, the intervening and end tangents give $j+1$ links before accounting for corners. Each of $G_0,\ldots,G_N$ splits one link. The relevant angular gaps are positive by the strict order in (C3)--(C5). At a change of radius the separation is $-(k-1)U_i'(y_i)>0$, and at the ordinary contacts the tangent factors are $\tan((w_i-v_i)/2)>0$ and $k$ times this number. For the central link the inward derivative of the tight $V_*$ is $(1+b_N)\sin x+\kappa |l_N|\cos x>0$ in the interior. The other end projections are positive by Appendix~A. Reflection and the horizontal top give $2(j+N+2)+1$ links. There are two arcs per ordinary layer, one or two at the terminal and one more on the positive side. This gives the four affine counts in Table~\ref{tab:pieces}. At infinite depth the positive transfers persist at arbitrarily small scales. The necessity result of Section~2.6 applies to every minimizer there except at $M_*$.

\emph{The trapezium (phase 4).}
The suggested five fitted positions do not test all headings. In the part of the proposed range below $\theta_9$, arch II first has two radii, then III has just the radius $k$, and finally IV imposes $B=t/(1+\sqrt{1+t^2})$. At $38.7\dd$ the contacts exchange at $m$, giving a strictly positive transfer $d(m)\cdot(O-J)$. At $40\dd$ there is a single arc per arm and at $42\dd$ the half-width is constrained. Corollary~\ref{cor:rate} proves a strict loss for every polygon in this entire overlap, even if its vertices are chosen without symmetry. Above $\theta_9$ the three-link zigzag already attains the optimum.

\emph{Zigzags and the seagull (phases 5--7).}
The factor $\max(1,\sqrt{1+t^2}/2)$ changes at $60\dd$ while the three-link directions keep the same formula. The four-link W begins at $\theta_{11}$ and ends at $\theta_{12}$. At $71\dd$ a positive horizontal link of length $2HD$ separates the two inner arms. A second five-link construction ties the first at $\theta_{13}$. On $W_A$ the magnitudes of the outer and inner slopes both equal $S/C$. On $W_B$ they are $y/x$ and $S/C$, respectively. Thus a single rotation does not explain the change. At $74.45\dd$, already inside Gibbs's Z range, $W_B$ still wins. The steep Z starts at $\theta_{14}$ and its middle link differs in length from the two end links.

\emph{Shoulders and the approach to the strip (phases 8--11).}
The U has a free span up to $\theta_{16}$, then unit span. Its horizontal top disappears at $\theta_{17}$, so $78.6\dd$ still has five links and two arcs. At $80\dd$ we recover Gibbs's two unit links meeting at $60\dd$. The forest has apex angle $20\dd$. For every larger finite slope Gibbs describes two links and one circular piece per arm. In fact the centre changes at $v$. Between the arcs is a tangent of length $\rho Q/\mu>0$ per arm. The span is fixed up to $\theta_{19}$ and then free. For these paired arcs the centres coincide only in the strip limit. We next prove that the difference in the number of arcs is necessary.

\begin{theorem}[The two centres on each arm are necessary]\label{th:pair}
Let $80\dd<\alpha<90\dd$. Up to a rigid motion, every minimizing trace has the convex hull of the paired-arc construction in Section~2.9. In particular each arm exposes two nonempty circular arcs of the same radius with different centres. No path made of straight links and just two circular arcs can be optimal.
\end{theorem}
\begin{proof}
Use the notation of (9). We first record strict inequalities for the previously constructed charges. On both branches
\[
 \lambda>.79,\qquad c\mu[2\sin(\kappa-w)-g]>.06,\qquad
 .55<X_c<.85.
\]
Here are details for reproducing the bounds. Enclose $s$ in $[0,.174]$, $W$ in $[1,1.05]$ and $m$ in $[0,.32]$. These contain both branches since $W^2=c^2+m^2$ and on the fixed branch $m=s$. Write $(c_v,s_v)=(X,Y)/Q$, $(c_u,s_u)=(Y_P^2-B^2,2BY_P)/(Y_P^2+B^2)$. The middle expression is
\[
 2\mu(c^2s-s^2m)/W-\rho\mu\lambda+
       (c^2-h_*^2)/(c^2+h_*^2)-\rho(Js_v-sc_v/c),
\]
by $\sin(\kappa-w)=c(s+m)/W$. Divide the $s,W$ intervals from the left into steps $.005$, shortening the last one. In the resulting $350$ rectangles evaluate $c,\mu,\rho,B,J,X,Y,Q,Y_P,h_*$ in that order, then the displayed pairs, $\lambda$, the middle expression and $X_c$. Use $c_i c+s_i s$ and $s_i c-c_i s$ for the cosine and sine of $i-\epsilon$. Enclose each operation outwards on the $10^{-28}$ lattice, taking the lower square root by integer floor and the upper by floor plus one unit. The lower endpoints for $\lambda$, the middle expression, $1-X_c$ and $X_c$ exceed $.7937,.0638,.1545,.5595$, respectively.

Give the headings of (9) the measure $\tau$ in the paired-arc proof, including the reflected bands and the atoms. Thus $c\|\tau\|=L_P$. Let $\omega$ be the sum of its translates by $0,p,-p$ with coefficients $2s,1,1$. For $0<\beta<\pi$ put
\[
 S(\beta)=\tfrac12 n(\pi)\omega\{\pi\}
           +\int_{(\beta,\pi)} n(y)\,d\omega(y),
 \qquad Y_0(\beta)=1+d(\beta)\cdot S(\beta).
\]
Extend $Y_0$ evenly and continuously. At a jump the added vector is perpendicular to $d(\beta)$. The force calculation in Section~2.9 shows that $Y_0$ vanishes precisely on $[u,w]$ and its reflection. Indeed, before the $\kappa$ atom the norm increases weakly to a value strictly below one by the middle inequality and $g>0$. After the atom the vector is $-d(w)$ down to $w$, then $-d(\beta)$ down to $u$, and $-d(u)$ until the low band. A constant unit vector gives a zero only at the matching bearing. The low band decreases the norm strictly, and the final atom ends at $(-X_c,0)$. In particular $Y_0(\pi)=1$.

For an optimal path align its limiting hull $K$ as in (C10). The strict small-cut bound of Appendix~C and the strict exterior prefix bound in Section~2.9 imply that the exterior lengths tend to zero by (3). Hence $\operatorname{per}K-W'=L_P$ and $\mu_K\{\pi\}\ge W'$, where $W'$ is the limiting distance between the two bottom marks. With $E_9$ the left side of (9), the integration by parts in (C10) gives
\[
 W'=\int Y_0\,d\mu_K+\int(E_9-c)\,d\tau .
\]
Indeed $Y_0''+Y_0=1-\omega$. The first integral is at least $W'$ and the second is nonnegative. Thus $E_9=c$ throughout the support of $\tau$ and $\mu_K$ is supported on the two indicated bands and the bottom bearing.

Translate the bottom ends to $F=0$, $T=(W',0)$. In every gap the equation $h''+h=0$ fixes a single supporting point. These points are $F$ for $w<\beta<\pi$, $T$ for $-\pi<\beta<-w$, and one point $P'$ for $|\beta|<u$. The test at $\pi$ gives $W'\ge1$. Both $\kappa$ atoms have positive mass, so
\[
 \rho P'_x+\mu P'_y=c,\qquad \rho(W'-P'_x)+\mu P'_y=c .
\]
Consequently $P'=(B',(c-\rho B')/\mu)$ with $B'=W'/2$. Equality at $\phi-p$ for $u<\phi<v$ and at $p+\phi$ for $v<\phi<w$ now gives
\[
 h(\phi)=\begin{cases}
 c+n(\phi)\cdot C'_1,&u<\phi<v,\\
 c+n(\phi)\cdot C'_2,&v<\phi<w,
 \end{cases}\quad
 C'_1=P'+\rot_{2\epsilon}(T-P'),\quad C'_2=\rot_{-2\epsilon}T .
\]
For example, the fixed witnesses for the first equation are $P',T$ and for the second they are $F,T$. The reflected equations give the other arm. No symmetry of the competitor was imposed.

Continuity at $v$ requires $n(v)\cdot(C'_1-C'_2)=0$. By the centre identity in Section~2.9 this is
\[
  (c-sB'/c)\sin v=(s+JB')\cos v .
\]
Its coefficient of $B'$ after rearrangement is $(s/c)\sin v+J\cos v>0$. The constructed $B$ solves it, so $B'=B$. This fixes the full support function. The transfer length $\rho Q/\mu$ is positive, and $u<v<w$. Both left centres are to the right of the midline since $(C_2)_x=\mu W>W/2$ and $(C_1)_x>(C_2)_x$. The reflected centres are distinct from both. Each interior arc point is exposed, hence belongs to the compact trace. A line or a different circle meets its circle in at most two points. This proves the last assertion.
\end{proof}

\emph{Numerical precision and the ordering of the minima.}
Table ~\ref{tab:gibbs} compares selected transition angles and covering-area estimates reported by Gibbs \cite{Gibbs} with the values obtained from the exact construction laws and junction selectors in Tables 1 and 2. The comparisons show that several of the previously proposed phase boundaries are close to the exact transition angles, whereas others differ substantially. In particular, the free caliper ends at \(27.55533015^\circ\), rather than \(28^\circ\), and the two-arc truncated caliper ends at \(29.62456746^\circ\), rather than \(30.8^\circ\). The additional contact changes established in the present analysis have no single numerical counterpart in Gibbs's proposed subdivision.

\begin{table}[htbp]
\centering\small
\caption{Gibbs \cite{Gibbs}, version~1, and the selected equations of Tables~1 and~2. Differences are present minus printed values, in degrees for angles. The last five rows use p.~16 and (12).}\label{tab:gibbs}
\renewcommand{\arraystretch}{1.19}
\begin{tabular}{@{}lrrr@{}}\hline
Event or quantity & Gibbs & Present value & Difference\\\hline
$\theta_1$ end of free caliper &28.0&27.55533015&$-0.44466985$\\
$\theta_2$ end of truncation&30.8&29.62456746&$-1.17543254$\\
$\theta_6$ end of arch I&38.1&38.08341575&$-0.01658425$\\
$\theta_9$ central zigzag begins&42.3&42.28729955&$-0.01270045$\\
$\theta_{11}$ central zigzag ends&60.6&60.53419017&$-0.06580983$\\
$\theta_{14}$ steep zigzag begins&74.4&74.50738148&$+0.10738148$\\
$\theta_{15}$ steep zigzag ends&75.6&75.57713037&$-0.02286963$\\
$\theta_{17}$ pointed shoulder begins&78.5&78.80728882&$+0.30728882$\\
$\theta_{18}$ two equal links&80&80&0\\\hline
First minimum, angle&42.2815&42.2872995473&$+0.0057995473$\\
First minimum, area&0.257882&0.2579221947&$+0.0000401947$\\
Second minimum, angle&75.581&75.5771303689&$-0.0038696311$\\
Second minimum, area&0.257856&0.2578783503&$+0.0000223503$\\
$\Area_- -\Area_z$&0.000026&0.0000438444&$+0.0000178444$\\\hline
\end{tabular}
\end{table}

We can separate the effect of changing the angle from that of estimating the area. Write $A_{\rm deg}(d)=\Area(\tan(\pi d/180))$. Evaluating at the printed angles, before moving either point to its true minimum, gives
\[
 \begin{aligned}
 .25794558900&<A_{\rm deg}(42.2815)<.25794558902,\\
 .25793452054&<A_{\rm deg}(75.581)<.25793452055 .
 \end{aligned}
\]
For the first bound fix $r=\tan(422815\pi/1800000)$ in (10). The contraction test following (13), now in two variables, uses radius $10^{-13}$ about
$(.019655317322959499,.040464566215635740)$ and the matrix
\[
 \begin{pmatrix}
 .359366313904639&1.878519181295420\\
 -.317778282853977&.395368900808614
 \end{pmatrix}.
\]
The maximum row sum is below $7\cdot10^{-11}$ and the correction below $4\cdot10^{-19}$. Use the arch IV length in (11) before subtracting the zigzag. The second bound follows directly from row~16 with $\epsilon=14419\pi/180000$. These enclosures follow by outward evaluation, for instance with 80 decimal places and alternating series for the small angular arguments after range reduction.

The two printed areas thus fall short at their own angles by about $.0000635890$ and $.0000785205$. Moving from those angles to the two minima reduces the areas by only $.0000233943$ and $.0000561703$, respectively. The errors cannot be explained by rounding the angles alone. The printed gap $.000026$ would separate the estimates if each absolute error were known to be below $.000013$. Gibbs supplied no such guarantee. The order he suggested is correct by (12) and the global separation argument.

Two different discretizations matter. Even with exact fitting, a finite collection of unit paths yields only a lower bound on the largest necessary covering base. Testing only finitely many orientations can introduce an error in the other direction, since a better placement may be missed between tests. For a polygon, the break rays in Section~2.8 give a complete test. For a circular contact the equality can persist on an interval of headings. Finally, a fixed angular mesh misses infinitely many changes near $F_*$ and $S_*$. Increasing the number of samples alone cannot prove the transition order or give a bound on the effect of overlooked paths.

As shown in Table 4, Gibbs correctly identified the ordering of the two low-area configurations, but underestimated both minimum areas. The exact difference between the first and second minima is \(0.0000438444375\ldots\), compared with the reported difference of \(0.000026\). The discrepancy is significant relative to the small separation between the minima and cannot be attributed solely to rounding the base angles. The exact solution therefore confirms the previously conjectured ordering while refining both the transition angles and the minimum-area values.

\subsubsection{A second extremal property of the smaller corner}
The second corner has another extremal property.

\begin{corollary}
The inradius is $r_i=t/[2(1+\sqrt J)]$. The maximum of $L/r_i$ over the family occurs only at $t_z$ and equals $\mathcal M=Z(t_z)/r_i(t_z)$, with
\[
            5.00805449394269497<\mathcal M<5.00805449394269498 .
\]
\end{corollary}
\begin{proof}
Divide the area by the semiperimeter to obtain $r_i$. On an interval of slopes $a\le t\le b$ take the two upper lengths $A,B$ as in Theorem~\ref{thm:valley}. Of the bounds $tA/a$ and $B$, the first divided by $r_i(t)$ increases and the second decreases. Hence $L/r_i\le B/r_i(aB/A)$, including when their intersection lies outside the interval.

To supplement the 428 tenths from $32.8\dd$ through $75.5\dd$, use rational approximations to the symmetric arms at intermediate slopes. Sort displacements by decreasing inclination, reflect, reverse, and take the convex hull. At $t=T/D$ with $D=10^{13}$ and $R$ a quarter turn compute
\[
 A(e)=2D h(e)+h(-De+TRe)+h(-De-TRe).
\]
For every edge normal $v$ use $e=v,-Dv\pm TRv$. By interpolation as for the W paths, a valid height-one cost is $\max_e4D l|e|/A(e)$, where $l$ is the arm length. For $T=0$ the same test checks width one. This test covers 78,588 rays of 304 trials by integer square roots rounded up at scale $10^{32}$. The strip bound handles the two outer tails. The 624 comparisons give a ceiling below $5.004743$ except between anchors 755 and 757. This remaining interval lies in $[3.866,3.924]$. On 800 closed cells the derivative of $Z/r_i$ is positive and that of $U_0/r_i$ is negative. Their unique crossing gives the claimed result.
\end{proof}

\subsubsection{Why a fixed number of links can change the answer}
Let $P_N$ be the least feasible length with at most $N$ straight links. The following estimates quantify both approximation and a strict loss.

\begin{corollary}
For $m=N+1\ge6$,
\[
 \left(1-\frac{2\pi\mathcal M}{m^2}\right)P_N\le L\le P_N,\qquad
 2\pi\mathcal M<31.466535 .
\]
Moreover, no polygon attains $L$ on $0<t<t_-$. The same holds strictly above $t_z$ for finite $t$ except at $80\dd$.
\end{corollary}
\begin{proof}
Take an escaping polygon of length $l$ tending to $L$ as on page~\pageref{sec:reduction}. Its hull perimeter $P$ is at most $2l$ by closing the path and projecting onto lines. A degenerate line needs one link. On the hull distribute mass one uniformly by arclength and mass one in proportion to turning, pausing at each turn. Mark $m$ equally spaced times of this total mass two. Each intervening subchain has length $s_0$ and internal turning $\omega$ with $s_0/P+\omega/(2\pi)\le2/m$.

Move each edge mark to its nearer vertex, resolving ties consistently. The order is preserved. A partial end edge at most doubles, no internal turn is added, and marks on one edge give zero deviation. Thus the new subchain has length $s'\le2s_0$. At fractional arclength $q$ its displacement from the corresponding chord point is $s'q(1-q)$ times the difference in the two mean tangents. Its norm is at most $s'\omega/4\le\pi P/m^2$ by the arithmetic-geometric mean inequality. Visit the retained vertices in the original time order. Length is at most $l$ and the loss of any unit support is at most $2\pi l/m^2$. In base units (1) divided by the total weight has threshold $r_i$. Dilate by $r_i/(r_i-2\pi l/m^2)$, positive for $l$ sufficiently close to $L$. Passing to the limit proves the first bound.

For strictness, suppose a polygon attains the optimum. Dilate and perturb as on page~\pageref{sec:reduction}, allowing a spare mark for a straight line, and pass to a subsequence with a common cut class. On the stated open sides the smaller-cut comparisons have a strict reserve. In the steep case this follows from the finite fields, the strict comparison with $Z$ where it occurs, and the final variation bound. Thus the remaining class uses a sharp charge of positive density on at least one interval. For all of row 4 use the density preceding (C9), its reflection and the exterior estimate in the proof of (C10). All charges depend only on the selected slope.

On the limiting polygon the support sum is a sinusoid on each of finitely many subintervals between changes of maximizing vertex. A sinusoid cannot be a positive constant on an open interval. Its integral against the indicated charge therefore strictly exceeds the threshold times the charge mass. The sums on the perturbed hulls converge uniformly to that of the original polygon. Keeping the strict excess in (3) contradicts convergence to $L$.

For example from the start of (7) until $t_-$ one can retain an explicit excess. Let $\omega=b-c+2h$ on the terminal and $\omega=b-a$ on the four arches. The charged bands in height units have total span $2\omega$ and density at least one. The three support functions cut them into at most $3(N+1)+4$ pieces. On a piece of span $v$, integration of the endpoint interpolant gives excess at least $2\tan(v/2)-v\ge v^3/12$. Sum by convexity and convert to base units. For $N\ge2$ the loss is at least
\[
 \min\left\{B_*-L,\frac{t\omega^3}{3[3(N+1)+4]^2}\right\},
\]
where $B_*$ is the small-cut lower bound beginning on page~\pageref{page:small} in base units. This explains why a calculation with many straight links can still miss the exact optimum.
\end{proof}

\begin{corollary}[Order of the loss for polygonal paths]\label{cor:rate}
Fix $0<t<t_-$, or $t_z<t<\infty$ with $\arctan t\ne80\dd$. There are constants $a_t,b_t>0$ such that
\[
  \frac{a_t}{(N+1)^2}\le P_N(t)-L(t)\le\frac{b_t}{(N+1)^2}
       \qquad(N\ge1).
\]
The same order holds for the difference between the least unit-worm area and the least area that covers all unit paths of at most $N$ links in this similarity class.
\end{corollary}
\begin{proof}
Write $m=N+1$. Use the strict small-cut comparison in the preceding proof and denote its reserve, in unit-base length at this fixed $t$, by $\sigma_t>0$. In the other cut class choose a closed interval $I$ of length $0<d<\pi$ on which the sharp heading measure has density at least $c_t>0$. In the caliper calculation use a nonempty part of $[u,b]$ or $[y,x]$. In the contact range take any positive band of the density preceding (C9), including the common band at $M_*$. In (7) and the arches use one of the nonempty moving bands. In the steep range use $[a,b]$ for the shoulders or $[p-v,p-u]$ for the pair. At a common endpoint take a surviving band.

Keep the slack when applying (3). With $E$ the support sum in (1) or (9), let $(q,f)$ be $(1,t/2)$ in height units or $(c,1)$ in the steep calculation. For an aligned escaping polygon of unit-base length $l$ the resulting bound is
\[
 l-L\ \ge\ f c_t\int_I (E-q)\,du .
\]
The reduction in Section~2.3 can preserve at most $m+3$ hull vertices. For a nondegenerate polygon only a perturbation and deletion of redundant visits are needed. A segment can first be replaced by a thin rectangle visited along two short sides and a long one, after a slight dilation. The extra cost tends to zero.

Each of the three support functions changes maximizing vertex at most $m+3$ times in a full turn. Thus $I$ splits into at most $J_m=3(m+3)+1$ intervals on which $E''+E=0$. On a piece $[0,v]$ in local coordinates the endpoint bounds give
\[
 E(x)\ge q\,\frac{\sin(v-x)+\sin x}{\sin v},\qquad
 \int_0^v(E-q)\,dx\ge q[2\tan(v/2)-v]\ge qv^3/12.
\]
The last inequality follows by differentiating $\tan y-y-y^3/3$. Convexity gives $\sum v^3\ge d^3/J_m^2$. Letting the perturbations decrease to zero proves
\[
 P_N-L\ge\min\{\sigma_t,\,f c_t q d^3/(12J_m^2)\}.
\]
The preceding upper estimate gives $P_N-L\le 2\pi\mathcal M L/(m^2-2\pi\mathcal M)$ for $m\ge6$. Enlarge the constant for the remaining indices, since a segment of the diameter always escapes. Finally, the same scaling law \cite{DengProof} applies to the closed, scale-invariant class of paths with at most $N$ links, parametrized by their vertices. Its least covering area is $t/(4P_N^2)$. Subtraction and $L\le P_N\le P_1$ give the same two-sided order.
\end{proof}

\subsection{Polynomial and transcendental specifications}
\label{sec:exact}
An algebraic direction can have a transcendental angle in radians. For example, the equilateral value obeys $28L^2-27=0$ at $\alpha=\pi/3$. In these eliminations a polynomial for a direction comes with its selected real root. The angle is obtained by the indicated inverse trigonometric function. Clearing denominators or squaring on its own does not select the angle.

This section makes explicit the algebraic and transcendental selectors underlying the junction angles and length expressions summarized in Tables 1 and 2. In particular, the equations below distinguish the junctions that admit polynomial specifications from those determined by transcendental crossing conditions or infinite contact systems.

\subsubsection{Calipers and the start of the terminal}
The polynomial conditions for $t_c,t_4$ and the harmonic point appear on pages~\pageref{sec:caliper} and~\pageref{page:harm}. At $t_f$ the polynomial in $t$ is $[2J^2-(1-t^2)^2]^2-4J^3$, with the original positive sign. At the start of (7) put $Y=\tan(\alpha/2)$ and $X=\tan x$. Use
\[
 H^2=(1+Y^2)(1+X^2),\qquad
 \tan h=\frac{2X}{k-1+(k+1)X^2},\qquad
 H e(f)=(Y+X,1-YX).
\]
These follow from $\eta=h+2x$ and $k\sin h=\sin\eta$. Thus $H e(a),H e(g),H e(u),H e(c)$ are rational vectors by rotation. Solve the first two equations of (7) linearly for $(U,V)=H e(b)$, and solve
\[
        H[G-O(G)]=(1+X^2)(-1,Y)
\]
linearly for $HB,HD$. The vector equation follows from $\chi=0$ and the last test in (7). The determinants in the scaled equations are $t(t^2-7)$ and $t(3-t^2)J/4$, both nonzero. Reduce the numerators of $U^2+V^2-H^2$ and $(-V,U)\cdot HO+H^2$ modulo the displayed relation for $H^2$ to $r+sH,l+mH$. Eliminate $X$ between $r^2-H^2s^2$ and $rm-sl$, removing factors solely in $Y$ that have no zero in the bracket. The square-free resultant has degree 163. The unique root in $(.293,.295)$ lies on the degree-114 factor of this resultant selected by that interval. The original equations and the signs of $\chi$ prove existence there.

The following elimination specifies the four arch entries.

\subsubsection{The four arch entries}
Let $x=\tan(a/2)$ and use $(u,v)=(\cos b,\sin b)$. In I and III the equations $A_x=E_x=0$ are linear in $u,v$. Their determinants, respectively $t(t^2-7)/4$ and $-4t/j$, are nonzero in the brackets. Solve, then form $F$ as the numerator of $u^2+v^2-1$. Let $R_1,R_2,R_3,R_4$ be the coefficient rows in $(B,D,1)$ of
\[
 \begin{array}{ll}
 n(a)\cdot(P-O)-1,& n(b)\cdot O+1,\\
 n(a)\cdot(P-J)-k,& n(b)\cdot J+k .
 \end{array}
\]
Clear denominators within rows. Eliminate the second relation $Q$ as follows.
\begin{center}\small\strutrow
\begin{tabular}{@{}lllr@{}}\hline
Entry & System & $Q$ & $\deg_{\mathbb Q} t$\\\hline
I & I & $1-x^2-2xt/(1+H)$ & 18\\
II & I & $\det(R_1,R_2,R_4)$ & 76\\
III & III & $\det(R_3,R_4,R_1)$ & 40\\
IV & III & $\det(R_3,R_4,(1+H,0,-t))$ & 26\\\hline
\end{tabular}
\end{center}
Reduce the numerator of $Q$ modulo $H^2-j$ to $A+BH$ (letters local). Compute $\operatorname{Res}_x(F,A^2-jB^2)$ and remove repeated factors. One can independently compare this polynomial before square-free reduction to 380 specialized Sylvester determinants in total. For bidegrees $(m,d),(n,e)$ in $(x,t)$, $me+nd+1$ distinct values suffice. The actual leading degrees in $x$ are checked at each specialization.

On each isolator, substituting $t=(l+hY)/(1+Y)$ gives exactly one coefficient sign change in the full square-free polynomial. The retained factor has opposite endpoint signs. The geometric crossing also exists in this isolator by the sign tests on page~\pageref{sec:charts} and necessarily annihilates the full polynomial. Hence both roots are the same, even though the elimination took a norm. The exact angle is the principal $\arctan$ of this root. The isolating brackets are respectively $(.65879,.65880)$, $(.78363,.78364)$, $(.82243,.82244)$ and $(.89262,.89263)$.

The determinant and factor descriptions specify the polynomials without expanding their coefficients.

For the middle transitions we use resultants.

\subsubsection{The four middle changes}
In the notation on page~\pageref{sec:polygon} write $y=2L/\sqrt J$ as an independent variable, unrelated to the second coordinate used in the W construction. Let $N$ take a reduced numerator. Define
\[
\begin{aligned}
 R_4&=N((1+9t^2)(1+G^2)-9\sigma^2),\\
 R_A&=N(t[1+16(\sigma-t)sc/J]/\sigma-y),\\
 R_B&=N(x^2+(x/t-S-C/t+J/(4t))^2-1),\quad x=C+(y-1)(t+q)/(4q),\\
 R_Z&=(5J^2y^2-36t^2)^2-16J^2 y^4(J^2-9t^2).
\end{aligned}
\]
For $A,B$ take $P_i$ to be the product of distinct factors involving $y$ in $\operatorname{Res}_q(R_i,\partial_qR_i)$. Equivalently take the primitive part in $y$ and remove multiplicities. The stationary solution varies on an interval, so it lies on this primitive part by continuity even at an isolated zero of the removed content. At the $4/A$ join use
\[
 T_A=N(16(\sigma-t)C\sigma+(16tsc-J)(c-ts)),\qquad P=N(J-8cC(1-tq)).
\]
These are stationarity on A and the vanishing of the center segment. The following table specifies the full polynomial in each case by a determinant, taking the primitive square-free part in $t$.
\begin{center}\small
\begin{tabular}{@{}llrr@{}}\hline
Change&Resultant&Degree&Isolator for $t$\\\hline
$C_+/4$&$\operatorname{Res}_q(R_4,\partial_qR_4)$&52&$(1.76995,1.76996)$\\
$4/A$&$\operatorname{Res}_q(T_A,P)$&28&$(2.46035,2.46036)$\\
$A/B$&$\operatorname{Res}_y(P_A,P_B)$&415&$(3.41008,3.41009)$\\
$B/Z$&$\operatorname{Res}_y(P_B,R_Z)$&147&$(3.60768,3.60769)$\\\hline
\end{tabular}
\end{center}
Exact interpolation reconstructs the determinants using the Sylvester degree bound. Each transformed polynomial has one sign change on the positive ray.

The direction equations also give polynomials for the corresponding polygonal lengths.

For $C_3,C_+$ use $(1+9t^2)L^2=9t^2$ and $4(1+9t^2)L^2=9t^2J$, respectively. For $Z$ use
\[
       (5J L^2-9t^2)^2-16L^4(J^2-9t^2)=0.
\]
For $W_4$ use the stationary resultant in $q$ of $N(t^2(1+G^2)-\sigma^2y^2)$ and its derivative. For the two five-link paths use $P_A,P_B$. In each case take the primitive part in $y$. To give a univariate polynomial for a length at a specified algebraic slope, let $p$ be the irreducible factor for that slope, let $D(t,y)$ be the corresponding primitive equation of degree $n$ in $y$, and take
\[
 \operatorname{Res}_t\left(p(t),\ \operatorname{Res}_H
    (H^2-J,H^nD(t,2L/H))\right).
\]
Primitivity prevents all coefficients from vanishing at the same algebraic slope. The same outer resultant applied to the simpler direct equations suffices on the zigzags. Select the positive length by the unsquared formulas.

The corresponding area polynomial can be given without a further branch calculation. Let $p_0$ and $q_0$ be the nonzero slope and length polynomials just specified, stripped of factors at zero. Take the primitive integral multiple of
\[
    \prod_{p_0(u)=0}\ \prod_{q_0(v)=0}(4v^2Y-u).
\]
The coefficients are rational by separate symmetry in the two sets of roots. The paired positive roots of the original equations select $Y=\Area$. This prescription allows extraneous roots and makes no minimal-degree claim. At $60\dd$ the length and area satisfy $28L^2-27=0$ and $243Y^2-49=0$ respectively. At $80\dd$ use $L-2=0$ and $p_0(16Y)=0$ with $p_0(t)=t^6-33t^4+27t^2-3$, obtained from $\tan(3\alpha)=\sqrt3$. The degenerate length at zero satisfies $L=0$.

\subsubsection{Shoulder and paired-arc junctions}
Here the polynomial variable is $v=\tan(\epsilon/2)$, so $\alpha=\pi/2-2\arctan v$. Substitute $(s,c)=(2v,1-v^2)/(1+v^2)$ on page~\pageref{sec:steep}. At $W=1$ on the free shoulder eliminate $\sqrt3$ by its quadratic. At $a=A$ take the numerator of $f(A,q_1(A))$. The next entry is $2(3s-4s^3)=1$ and $L=2$. For the last solve $\Psi(1)=0$ by isolating the term containing $1/Q$ and squaring. The selected factor degrees are $20,10,6,40$, respectively. The unsquared tests on page~\pageref{sec:steep} select the correct roots.

\subsubsection{Which quantities cannot be algebraic?}
The Hermite--Lindemann theorem gives a useful arithmetic distinction. If $e^{i\omega}$ is algebraic and $\omega\ne0$ is real, then $\omega$ is transcendental. This applies in particular to every nonzero base angle with algebraic slope. If the slope is algebraic and an auxiliary direction is isolated by a semialgebraic system over the real algebraic numbers, its coordinates are algebraic by real quantifier elimination. On IV the isolated directions and the tangent endpoints are algebraic at an algebraic slope, so both the straight contribution and the radius are algebraic. The entire arc contribution is a positive algebraic multiple of $b-a$, whose complex exponential is algebraic. On the free shoulder the straight contribution $2t\sin(3\epsilon-\pi/6)$ is algebraic for algebraic $t$ by angle addition. The remaining term is $t(\pi/3-4\epsilon)$ with positive span in its range.
This also decides the nature of the slopes at the two lowest corners. If $t_-$ were algebraic, the positive arc contribution of IV would contradict equality with the algebraic value $C_3$. If $t_z$ were algebraic, the positive angular term $\pi/3-4\epsilon$ in $U_0$ would contradict equality with $Z$. Thus both slopes are transcendental. Each associated length and area is transcendental as well. Otherwise the zigzag equations, with $L^2=t/(4\Area)$ for area, would give a nonzero polynomial over the algebraic numbers for the slope.

The unsquared root descriptions specify these two angles exactly. This argument does not decide the arithmetic nature of the angles in radians at these transcendental slopes.

For an arbitrary finite contact junction the polynomial can be specified uniformly by elimination. Take (A1), the scale transitions, the terminal substitution and (C6)--(C7) at the endpoint parameter, using the independent residuals of Appendix~\ref{sec:numerics}. Introduce one variable for each positive radical, impose its squared equation, and clear nonzero denominators. Write the square system as $P_N(t,x)=0$ with the full vector of unknowns $(t,x)$. Multiply the denominators and the Jacobian determinant to form $D_N$. A polynomial specifying the slope is the monic generator of
\[
 \langle P_N,\ uD_N-1\rangle\cap\mathbb Q[t].
\]
Use the physical sign constraints and the product boxes to select its root. The local and simultaneous inverse bounds give a nonsingular solution. After saturation every solution is isolated by the Jacobian criterion, so the elimination ideal is nonzero. This specifies one polynomial for every index without assuming a bounded degree. In particular every such slope is algebraic, and its angle is the arctangent of that algebraic number. The argument does not apply to an infinite system.

For a finite contact endpoint with nonempty arcs, (C2) has the form
\[
 L=A+\sum_{j=1}^{m} a_j\omega_j,\qquad
 A\in\overline{\mathbb Q}\cap\mathbb R,\quad
 a_j\in\overline{\mathbb Q}\cap\mathbb R_{>0},\quad
 \omega_j>0,\quad e^{i\omega_j}\in\overline{\mathbb Q}.
 \tag{14}
\]
Indeed $A=tM/2$ is algebraic by the direction equations and (C7). The remaining coefficients in (C2) are products of the slope and the designated radii, and the ends of each span have algebraic unit vectors. Omit collapsed terms. For the harmonic point use (C8a), with $A=t\sin(2\alpha)$. Choose logarithms with $\log(e^{i\omega_j})=i\omega_j$. The sum of the circular contributions is a nonzero algebraic linear form in logarithms of algebraic numbers, hence transcendental by Baker's theorem on linear forms in logarithms \cite{Baker}. Adding $A$ preserves transcendence. Since the slope is algebraic and nonzero, (T) then gives a transcendental area as well.

The inference in (14) uses the algebraicity of the straight contribution. For example, a horizontal segment from $(\pi-4,-1)$ to $(0,-1)$ followed by the right unit semicircle to $(0,1)$ has algebraic tangent directions at the junction and algebraic endpoint radius vectors. Its length is $(4-\pi)+\pi=4$. Thus algebraic directions and radii alone give no such conclusion. The argument makes no arithmetic classification of $F_*,X_*$ or $S_*$.

\section{Conclusion}
In this paper, we solved and proved the closed-form exact shortest rectifiable path ensuring escape every the isosceles triangle forest. We listed unit-worm area and complete angle law in Table 1. We have compiled 20 distinct path construction patterns with precise angular intervals, comprising varying numbers of straight-line segments and circular arcs. The least covering area in the isosceles family is $D_z(t_z)/(36t_z)$, about $0.25787835028774\ldots$ at $75.5771303689\ldots\dd$. It occurs where the steep zigzag and the free rounded shoulder have equal length. The smaller-angle minimum exceeds it by $0.00004384443753198134518\ldots$. The comparison allows all rectifiable paths. Section~\ref{sec:radial} gives a separate determination of length and area by converging bounds. In particular (R9) gives $V_n/C_n^2\le A_*\le V_n$ with only rational trial slopes. Above $80\dd$ the equality conditions fix the optimal hull and both centres on each arm. On the curved ranges of Corollary~\ref{cor:rate} a fixed polygonal search incurs a loss of order $N^{-2}$ with $N$ links. Two accumulation angles govern the shallow range. Every finite junction of the two sequences is specified by an integer, a choice of side and an algebraic system with a selected root. Equations (A5)--(A6) give the cost on the infinite branches, with a geometric error bound. 

\appendix
\section*{Appendix. Proofs, interval bounds and junctions}
\addcontentsline{toc}{section}{Appendix. Proofs, interval bounds and junctions}
\setcounter{subsection}{0}
\renewcommand{\thesubsection}{\Alph{subsection}}
\renewcommand{\thesubsubsection}{\thesubsection.\arabic{subsubsection}}
\subsection{Existence and order at every depth}\label{sec:numerics}

We prove the selection assertions used in Theorem~\ref{th:cascade}. All interval computations below concern systems of at most seven local unknowns. The same ordinary layer is used for arbitrarily large indices. Thus checking a finite collection of local domains suffices even for a two-sided comparison at an accumulation angle.

\subsubsection{Rescaling the layer equations}
Let $e_0=\sin w_0$ and $e_i=\sin y_{i-1}$ for $i\ge1$. Here $e_i$ is a scalar. Put $s=e_i^2$ and
\[
 (W,V,\Lambda,H)=\frac1{e_i}(\sin w_i,\sin v_i,l_i,\sin y_i),
 \quad c_u=\sqrt{1-su^2},\quad D_s(u)=\frac{u^2}{1+c_u}.
\]
For short terminal A the last coordinate is instead $H=\sin h/e_i$. At zero scale use the continuous formulas below. The two coefficients of $Q_i$ are $1+sQ_0$ and $e_i Q_1$, where
\[
 Q_0(s,W,V)=\frac{-2WV}{(1+c_W)(1+c_V)+sWV},\qquad
 Q_1(s,W,V)=\frac{W+V}{1+c_W c_V+sWV}.
\]
These follow by setting $Q_i=1$ at $w_i,v_i$. Write $m=(k+1)Q_1-k\Lambda$. Let $(w,v,l)$ now denote the next normalized triple and $S=sH^2$. In an ordinary layer use
\[
\begin{aligned}
 V&=[W+H(k-r+rw-v)]/k, &\Lambda&=H[(k+1)Q_1(S,w,v)-kl],\\
 B&=(D_s(H)-\Lambda H)/c_H,& b_i&=sB .
\end{aligned}
\]
The first equation is the sine component of (C3). The second is the linear coefficient in the successor's (C4). The remaining two residuals for $W,H$ are
\[
\begin{aligned}
 0={}&D_s(W)-D_s(Hv)-r[D_s(H)-D_s(Hw)]-k[D_s(V)-D_s(H)],\\
 0={}&(k+1)(c_*Q_0+Q_1)-k(\Lambda+c_* B)-1/(1+c_*),
 \qquad c_*=\sqrt{1-s}. 
\end{aligned}\tag{A1}
\]
The first line is the cosine moment divided by $s$. The second imposes $U_{i-1}(y_{i-1})=1$ on the transferred sinusoid. With the linear coefficient already matched this gives (C4) identically. The scale sent to the successor is $S$.

On B use $(w,v)=(\xi,-\xi)$ in the moment only, and set
\[
 \Lambda=\frac{H(1-\xi^2)}{(c_H+c_{\xi H})(c_{\xi H}+\kappa\xi c_H)} .
\]
This is obtained by eliminating the intercept between the two prescribed unit values. On A use (C5) and $\Lambda=(\xi-1)/(k(1+c_*))$. Set $X=\sin x/e_i=H(k c_H-c_{kH})/(2\cos x)$ and $B=(D_s(X)-\kappa\Lambda X)/\cos x$. Only the second residual in (A1) is required. For $i=0$ use $W=1$, omit the second residual and use (C6)--(C7). On the lower side solve the first residual and the scalar balance for $t,H_0$, then the linear contact equations for $b,D$ in that order. On $\mathcal R$ use the same procedure with the contact at $d$ first. For $\mathcal S$ and the positive finite heads with a successor use the seven unknowns
\[
                  (t,H_0,e_0,\sin(d-c),M,b,D).
\]
For $B_0^+$ take unscaled sine coordinates, with unknowns $(t,\sin(d-c),M,b,D,\sin w_0,\sin y_0)$. For $A_0^+$ take $\sin h$ as input, determine $l_0$ as the sixth unknown after $D$, and use (C5) and $V_*(x)=1$. Its other end $\sin h=0$ is the single unit arc with $c=a=z$. On that continuation the input is $\sin(a-z)$, the first five unknowns remain, and the two contact equations are $n(a)\cdot(P-O(P))=1$, $n(d)\cdot O(P)=-1$. This overlap supplies a direct comparison with (7) and arch I.

\subsubsection{Interval inclusion and the product contraction}
Here are the specifications and bounds for the finite arithmetic in this appendix. Endpoints are rounded out to multiples of $2^{-346}$. For a square root use the lower and upper integer square roots after multiplying the stored numerator by $2^{346}$. Rational constants are enclosed before any operation. Evaluate sine and cosine pairs by complex multiplication, using $(1,t)/\sqrt{1+t^2}$ for $e(\alpha)$, $(\sqrt{2-k},\sqrt{2+k})/2$ for $e(z)$, and $(\sqrt{1-u^2},u)$ for an input sine $u$. In particular all the local residuals use only arithmetic and positive square roots.

For unknowns $x$, parameters $y\in Y$, residual $f$, trial centre $z$ and $c=\operatorname{mid}Y$, use the midpoint inverse $P$ of the enclosed $f_x(z,c)$ rounded to the grid. For $X=z+[-u,u]$, with vector radii, put
\[
 K=I-P f_x(X,Y),\qquad
 q=\|\,|K|\,\|_\infty,\qquad
 r=|Pf(z,c)|+|P f_y(X,Y)|\,|Y-c|+|K|u .
\]
Absolute values here are componentwise upper magnitudes. The requirements $q<1,r<u$ prove strict inclusion and contraction for $x-Pf(x,y)$ at each input and invertibility of both the preconditioner and the true Jacobian. A provisional derivative column $v$ encloses the solution of $v=Kv-P f_{y_j}$ after enlargement by the maximum residual divided by $1-q$. Intersect six times with the interval right side. At central input use the radius $\|P f(z,c)\|_\infty/(1-q)$ and the resulting derivative bounds to restrict the image. The same mean-value step bounds every output function. For a common input, $q<1$ on the hull of two root boxes proves identity by subtraction.

For specificity the centres can be obtained by midpoint Newton iteration. The ordinary row starts at $(.28,.11)$ with six steps. A and B start at $.04$ and $(.25,.045)$ with seven steps. Use five steps from $(.611,.38)$ on the two-variable heads and from $(.634,.396,.187,.002,1.81,.43,.28)$ on the seven-variable head. For the positive depth-zero cases use seven steps from $(.645,.08,1.80,.44,.26)$ extended by $-.1$ on A or $(.16,.05)$ on B. The first trial radii are $6/5$ times the magnitudes of the central correction plus the first-order parameter correction, componentwise, with $10^{11}$ grid units added. Replace a failing component by $1.1r_i$ plus ten grid units and repeat. Only strict inclusion and the defect bounds enter the proof.

\begin{center}\small\strutrow
\begin{tabular}{@{}llrrrr@{}}\hline
Family&Input&Cells&Denominator&Local $q<$&Product norm $<$\\\hline
$B_0^-$&$\xi$&640&640&.015&---\\
$A_N^-,B_N^-$&$\xi$&$2\cdot160$&160&.071&.747\\
$\mathcal L$&$\sin w_0$&516&2400&.063&.740\\
$\mathcal R$&$\sin w_0$&935&5000&.063&.739\\
$\mathcal S$&$\sin\delta$&70&25000&.100&.737\\
$A_N^+,B_N^+$&$\xi$&$2\cdot160$&160&.090&.747\\
$B_0^+$&$\xi$&512&512&.052&---\\
$A_0^+$&$\sin h$&130&2500&.088&---\\
Single arc&$\sin(a-z)$&9&30000&.002&---\\\hline
\end{tabular}
\end{center}
Each grid starts at zero and has step the reciprocal of the denominator. The final cells can extend past the physical join. The 3,452 cells include both sequences with $N\ge1$. The input ranges for their slopes are $[.60030,.60232]$ and $[.63388,.63670]$, respectively. For a moving infinite head use the first coordinate after six midpoint steps with trial successor $(.283,.235,.065)$, enlarged by $.00024$ on either side. All later squared scales lie in $[0,.009]$.

For each such slope interval solve the constant-row equation at its midpoint and $s=.0045$ by four central steps from $(.284,.236,.066,.112)$, setting the successor triple equal to the current triple. Give each of the first three coordinates radius $.001$. Applying (A1) with this successor box and the full scale interval returns inside the same box and gives
\[
          .10<H<.13,\qquad 0<\Lambda<H<V<W<.31 .
\]
For finite products solve a terminal and its three predecessors separately, using the last output box as successor input at each step. Each output can enter the head, and the fourth fits the repeated box with margin exceeding $.00015$ on the upper side and $.00020$ on the lower side. These three predecessors satisfy $0<H<.13$ and the same strict ordering. On B check $H>\Lambda$, $H>0$, $W>V>H$. On A the zero solution at $\xi=0$ follows by substitution, $\partial H/\partial\xi>0$ at fixed scale and slope, and $\eta>h$ gives the order for $h>0$. Both terminal types have $H<.13,W<.31$. The head returns a slope in its input interval and a first squared scale below $.009$.

For clarity the additional head inequalities checked by substitution on these boxes are
\[
\begin{gathered}
 0<D<b,\quad 1-tD>0,\quad b>\tan(\alpha/2),\quad 0<M<1.83,\quad .594<t<.660,\\
 \alpha<a\le d<\pi/2,\quad p-d>\alpha,\quad p-a<\pi/2,\qquad
 n(u)\cdot(P-K)>k\ (u=a,d),\\
 \cos(a-z),\cos(d-z)>.94,\quad .18<I\cdot n(z)<.282,\qquad
 M/2+I\cdot n(z)/.94<1.17 .
\end{gathered}
\]
On an ordinary head $0<H_0<V_0<.9$, $H_0<.5$, $H_0>\Lambda_0$, $e_0<.25$. The lower links have $\sigma>0$, $e(a)\cdot(P-G_0)>0$. On $\mathcal R$ use $e(d)\cdot G_0>0$. With the outer arc use $e(d)\cdot O(P)>0$ and $n(d)\cdot(O(P)-J(P))> k-1$. Signs that vanish at joins use the derivative tests below. For a single unit arc the companion test at $a$ starts at equality and increases in the input.

The simultaneous map takes the first triple to $(t,s_1)$ and each slope, scale and next triple to the current quadruple. It sends each scale to $sH^2$ at the next index. The last operation has derivative row sum at most $.0169+.00234$. For the remaining rows hold the external input fixed and sum the absolute implicit derivatives just enclosed. The bounds in the table are all below $.75$. The product of closed bounded boxes is complete in supremum norm, also for an infinite sequence. Existence and uniqueness in the specified product follow. This is a branch selection rule and does not assume that the equations have no other roots elsewhere.

For adjacent cells compare at the shared input. In a finite product start with the terminal at common slope and scale, then compare predecessors and the head by the common-input test. For moving cells the predecessor and head outputs at the common parameter are contained in the next input boxes. The defect on the joined local boxes is below $.081$. At $\xi=1$ the short intercept has $\Lambda=0$. Replacing the last $H$ by $\sin x/e_N$ gives B at one. At A zero the last triple is $(0,0,-1/[k(1+c_*)])$, so the transmitted coefficient equals $1/(1+c_*)$, exactly that of the preceding B at zero after multiplication by the preceding $H$. The comparison defects at these conversions are below $.064$. For $B_0^\pm$ use the collapsed successor in the head. The positive unscaled A endpoint is the root with $l_0=0$,
\[
 .05025315662728164<\sin h<.05025315662728165.
\]
At zero it gives the single unit arc. The negative end at $\xi=1$ has the cubic in $t^2$ defining $t_4$ and $\sin y_0=\sin(j-z)$ from the first endpoint calculation. These depth-zero comparisons have defect below $.031$.

For the moving branches a first derivative majorant is the maximum external column norm divided by $1-q_{\rm prod}$. Use six bounds for the slope, all scales and the four components of a layer. Replace each by the smaller of itself and the absolute derivative estimate from the simultaneous equations, with external derivative one. After eighteen iterations the signed head derivatives give
\[
\begin{array}{c|rr}
 &dt/dq&\text{derivative of the joining quantity}\\\hline
 \mathcal L &<-.0079 &(\sin\delta)'<-.84\\
 \mathcal R &>.0021 &\sigma'<-.188\\
 \mathcal S &<-.0102 &(\sin(d-c))'<-.822
\end{array}
\]
Here $q$ is the external sine in the first table. For $B_0^-, B_0^+, A_0^+$ and the single arc the signs are respectively $-,+,-,+$. These tests give unique joins upon attachment of (C8). To contract at $X_*$ adjoin $\sigma=0$ with initial values $(.633,.396,.187)$ for $(t,H_0,e_0)$. At $F_*$ use the negative head with $e_0=\sin(z-2\alpha)$, and at $S_*$ the positive head with $\delta=0$. At $M_*$ take $e_0=0$. Checking the common-input residual derivatives on the corresponding moving boxes identifies all four roots. 

\subsubsection{Strict order without an upper bound on the depth}
For any finite suffix and fixed $t,\xi$, the total derivative of each component of its first row with respect to the entering $s$ has magnitude less than $.1$. The direct partials are below $.075$. If the next derivative is bounded by $.1$, the present maximum $D_1$ satisfies
\[
 D_1\le .09+.75(.1)(.0169+.00234D_1)<.1
\]
where the last conclusion follows by solving the first inequality. Start at the terminal. This step accounts for changes in the next scale.

Orient a dot as $+\partial_\xi$ on A and $-\partial_\xi$ on B and hold $t,s$ fixed. Set
\[
 x=\dot W/c_W,\quad y=\dot V/c_V,\quad z_1=\dot m,\quad
 D_0=1+c_Wc_V+sWV,\quad g=\dot H/c_H,\quad f=1-c_* H/c_H .
\]
In this paragraph $x,y$ are variations. Differentiating $Q_1$ gives $(c_Vx+c_Wy)/D_0$, and differentiating $Q_0$ gives $-(Vx+Wy)/D_0$. Thus
\[
 z_1=(k+1)(c_Vx+c_Wy)/D_0-k\dot\Lambda .
\]
Differentiating $(1-s\Lambda H)/c_H$ and dividing by $s$ gives $(H-\Lambda)g/c_H^2-H\dot\Lambda/c_H$. Eliminating $\dot\Lambda$ from (A1) for ordinary and B rows yields
\[
 fz_1=c_*\left[\frac{k+1}{D_0}\big((V-c_V H/c_H)x+(W-c_W H/c_H)y\big)
                      +\frac{k(H-\Lambda)}{c_H^2}g\right].\tag{A2}
\]
For A use the first derivative directly, with $x/y=(3G+1)/(G+3)$, $G=k c_H/c_{kH}$. These identities extend continuously to $s=0$.

Use primes for the successor variations at fixed $S$, hats for successor cosines and subscripts $S$ for solved scale derivatives. Put
\[
 I_w=c_H(w+2S w_S)/\hat c_w,\quad I_v=c_H(v+2S v_S)/\hat c_v,\quad
 m_+=(k+1)Q_1(S,w,v)-kl .
\]
Differentiating both moments and the predecessor equation gives
\[
\begin{pmatrix} W&-kV&C_1\\c_W&-kc_V&E_1\\ A_x&A_y&-P_1\end{pmatrix}
\begin{pmatrix}x\\y\\g\end{pmatrix}
=\begin{pmatrix}H^2(vy'-rw x')\\ H(\hat c_v y'-r\hat c_w x')\\ kfH z_1'\end{pmatrix},
\]
\[
\begin{aligned}
 C_1&=(k-r)H+H(rw I_w-vI_v),&
 E_1&=(k-r)c_H+r\hat c_w I_w-\hat c_v I_v,\\
 A_x&=(k+1)(c_V-c_* V)/D_0,&
 A_y&=(k+1)(c_W-c_* W)/D_0,\\
 P_1&=k[c_*(H-\Lambda)/c_H^2+fc_H(m_++2S(m_+)_S)] .
\end{aligned}
\]
For example the total angular variation at the successor, divided by the present scale, is $Hx'+I_wg$. The $2S$ terms are required by $S=sH^2$.

The invariant cone is $y>0$, $.53\le x/y\le1.14$, $.46\le z_1/y\le.62$. Test the four corners after setting $y'=1$, using the terminal's own rectangle on the first transfer. This suffices since clearing positive $y$ gives linear inequalities. Enclose the solved scale derivatives by $[-.1,.1]$, including the explicit $S$ derivative in $m_+$. Solve the displayed linear system by the midpoint inverse with residual error divided by one minus the defect, followed by five intersections. Its inverse defect is below $.049$. The outward bounds for the 2,562 comparisons are
\begin{center}\small\strutrow
\begin{tabular}{@{}lrrrr@{}}\hline
Row & Cases & $x/y$ & $z_1/y$ & $y/y'$ or initial $y$\\\hline
Terminal&640&cell dependent&cell dependent&$(.014,.205)$\\
One earlier&640&$(.578,1.101)$&$(.503,.583)$&$(.019,.157)$\\
Two earlier&640&$(.807,1.062)$&$(.506,.578)$&$(.082,.157)$\\
Three earlier&640&$(.810,1.060)$&$(.507,.577)$&$(.085,.157)$\\
Repeated&2&$(.796,1.076)$&$(.501,.585)$&$(.084,.159)$\\\hline
\end{tabular}
\end{center}

Let $a_1,b_1$ be the gradients of the two head outputs $t,s_1$ with respect to the first triple. Let $u$ be the variation of this triple at fixed $t,s_1$ and $v$ its scale derivative. Closing the scale equation gives
\[
 D_*=a_1u+(a_1v)\frac{b_1u}{1-b_1v}.
\]
The denominator is positive. Recover $u$ from $(x,y,z_1)$ by the first derivative formula. The same four-corner calculation on the head, with inverse defect below $.055$, gives $.003<D_*/y<.03$ on the negative side and $.003<-D_*/y<.03$ on the positive side. For fixed trial slope, closing the other equations gives derivative norm $d\le.75\max(1,d)$, hence $d\le.75$. The outer slope response has derivative of magnitude at most $.75$. Closing it multiplies $D_*$ by a positive factor between $1/1.75$ and $4$. There are $N-1$ transfers. Thus
\[
 .000024(.019)^{N-1}<|dt/d\xi|<.025(.16)^{N-1} .\tag{A3}
\]
In increasing $\xi$ the signs are $+,-$ on $A_N^-,B_N^-$ and $-,+$ on $A_N^+,B_N^+$. This proves strict ordering at every finite depth.

Every sequence with depth tending to infinity has a diagonal subsequence convergent on each fixed prefix. Each fixed layer eventually lies in the repeated domain. The limit satisfies its equations and uniqueness identifies it with the infinite solution at $\delta=0$. Applying this to both sides, put $b_N=\tan C_N^\pm$, $b_\infty=\tan F_*$ or $\tan S_*$. Integrating (A3) on both terminal types at each subsequent level gives
\[
 \frac{.000048}{.981}(.019)^N < |b_\infty-b_N| <
                        \frac{.05}{.84}(.16)^N .\tag{A4}
\]
In particular the end values are exact limits with a geometric remainder. The intervening infinite branches have the signs and end identifications proved above. They exhaust the interval between the two limits. This completes the comparison for every $\alpha$ in Theorem~\ref{th:cascade}.

\subsubsection{A finite system of functional equations for the infinite pieces}
The following equivalent formula uses only functions of two real variables for the entire inner part of the arm. It separates the number of formulas from the number of changes of path. On a repeated domain let $Y(t,s)=(W,V,\Lambda,H)$ denote the first row of the fixed suffix. In (A1) substitute
\[
                    (w,v,l)=Y_{1:3}(t,sH^2).
\]
This functional equation has a unique solution in the indicated boxes. In fact a suffix with prescribed $t,s$ is a contraction by the same row bounds. Its suffix beginning one step later must solve the same problem with that new scale. Conversely iterating the functional equation reconstructs a bounded fixed sequence, hence the prescribed one.

Write $a_s(x)=\arcsin(\sqrt s\,x)/\sqrt s$, $a_0(x)=x$. Define
\[
\begin{aligned}
 G(t,s)&=k[a_s(V)-a_s(H)]+a_s(H)-H a_{sH^2}(w),\\
 B(t,s)&=G(t,s)+H B(t,sH^2).
\end{aligned}\tag{A5}
\]
The second equation has a unique bounded solution since $|H|<.13$. Its first term is the cost in (C2) divided by the entering scale. In particular $0\le G<2$ and $0\le B<3$. Starting with $e_1=e_0H_0$ and $s_1=e_1^2$, a finite expression in these functions for all three infinite pieces is
\[
 \mathcal J=t\left[\frac M2+d-c+2R\delta+k(v_0-y_0)+y_0
              -\arcsin(e_1 W(t,s_1))+e_1 B(t,s_1)\right]. \tag{A6}
\]
Omitting the portion beginning at scale $e_j$ costs at most $3te_j$ for $j\ge1$. This formula specifies $B$ recursively. Whether $B$ admits an elementary representation is open.

The same formulation yields analytic functions locally in each open infinite branch. The radicands and denominators on the enclosed local domains stay away from zero. Uniform local inverse bounds and compactness of the finite-dimensional input and output tuples give a common small complex neighborhood for all ordinary solves, including $s=0$. The analytic maps act on bounded sequences by coordinate projections. Uniform bounds on a slightly larger ball give uniform Taylor convergence in supremum norm. The derivative of the simultaneous map has norm below one at the real solution, so the implicit function theorem applies. Reconstruct $e_i$ by multiplication and shrink the neighborhood until $|H_i|<.15$ for all $i\ge1$. The cost then converges normally. The signed slope derivatives permit inversion on each open branch. This local analyticity is compatible with the obstruction at the infinitely many finite junctions.

For the tabulated enclosures at finite depth solve the indicated fixed point at $\xi=0,1$. For an infinite root retain 96 ordinary rows and require the last row box to map into itself when used as its own successor box, with the next squared scale also contained in the last scale interval. This encloses an infinite suffix, without imposing periodicity. The local inclusion and common-input tests identify these refined boxes with the selected branches. Convert to degrees using five half-angle reductions and the alternating series for $\arctan$ through power 119 with its next-term bound. Use $\arcsin x=2\arctan(x/(1+\sqrt{1-x^2}))$. Evaluate (C2) with the tail estimate and divide for area. This procedure separates 329 ordered contact and adjacent endpoints through depth 80. Formula (A4) and the sign proof apply without a last index.

For the 329 tabulated systems the largest product derivative bound was below $.704$ and the largest comparison defect below $.051$. These tighter tests can be reproduced by starting with $(W,V,\Lambda,H)=(.283,.235,.065,.112)$, refining the last infinite row at scale zero with equal successor, and solving backwards at the preceding trial slope and scales. Recompute the head and the scales in the forward direction. For the refined inclusion give each component of the resulting product a radius of $10^{14}$ grid units, intersect squared scales with the nonnegative axis, and repeat the local inclusions above. The largest omitted dimensionless cost $3e_{97}$ is below $10^{-92}$. In the last row the same box is used for the successor $W$ when evaluating the last unit span.

For a numerical example in each infinite branch, take the two inputs $m/10^{35}$ and $(m+5)/10^{35}$ in the following table. The cell number starts at zero. The last two columns enclose the smaller and larger angle minus the requested angle, in units of $10^{-35}$ degrees.
\begin{center}\small\strutrow
\begin{tabular}{@{}crcrcc@{}}\hline
&$\alpha$ (degrees)&Cell&$m$&Lower&Upper\\\hline
$\mathcal L$&31.5&189&7905998078898266672555530573795193&$(-7,-6)$&$(9,10)$\\
$\mathcal R$&32&377&7558613594370637630781293371508232&$(-9,-8)$&$(7,8)$\\
$\mathcal S$&32.37&22&90472890566366909518038930493448&$(-19,-18)$&$(19,20)$\\\hline
\end{tabular}
\end{center}
Keep 64 ordinary rows after the head. The product bounds are below $.701$, the comparison defects below $.051$ and $3te_{65}<2\cdot10^{-62}$. Order the resulting slope and length intervals by slope. By nesting the two extreme lengths bound the desired length. Divide the smaller slope by four times the square of the larger length for the lower area bound and reverse the choices for the upper one. This gives the following values with absolute errors below $10^{-29}$.
\begin{center}\small\strutrow
\begin{tabular}{@{}rrr@{}}\hline
$\alpha$ (degrees)&$L$&$\Area$\\\hline
31.5&0.692478975547261996839060672650&0.319481812284122035287057685168\\
32&0.703879511458600420313522357683&0.315306254102194939220260423715\\
32.37&0.712246586707893156044137165571&0.312384715690791588330839621700\\\hline
\end{tabular}
\end{center}

\subsection{Lower bounds from the equilateral triangle to slope 3.415}
\label{app:w}In the next comparison $J=1+t^2$. A field specifies loads and the orders on which they apply. A source is a balanced triple from a single heading. A transfer uses equality of supports or adds a nonnegative work term as in (3). All the prefix bounds below are used after scaling the required source work and the proposed length into the same units.

Use Lemma~\ref{lem:orders} throughout Appendices~B and C. The bearing coordinate increases counterclockwise for the support normal $n(\beta)$, while the upper chain from $F$ to $T$ is read in decreasing bearing. A rank is a position on this circle, not a time. Each letter in a force list denotes a labelled observation with both a position on the circle and a visit time. In particular the two bottom observations have the same normal and distinct ranks. Before deciding which field applies, mark the union of the finitely many observations that can be queried at that parameter. Use one expansion from Lemma~\ref{lem:orders}. Every decision and every field uses a restriction of this expansion. In particular deleting a mark can never reverse the order of two retained marks.

For clarity, let $D$ be the ordered list of required observations in a fixed field, suppressing a repeated label. If $I$ is a set of ranks, keep it only if $I\cap D$ consists of the first $j$ members of $D$ for some $j$. Here the intersection means the induced subset of labels. At level $m$ start with the circular intervals of size $m$ passing this test. From level zero retain intervals obtainable by adding a single rank to a retained predecessor. From the full circle in reverse retain only those having a retained successor, with the full set itself admitted. A required mask at level $m$ restricts that level to the one mask, and a forbidden mask deletes that state. These restrictions are applied before the two passes. Induction in each direction proves that the survivors are precisely the intermediate sets of the resulting complete chains. This is an enlargement of the geometric possibilities. Every actual chronology survives because the lemma supplies all its predecessors and successors.

When a field is selected by a question about a prefix, one complete chronology answers all questions down the selected branch. Deleting unneeded marks only restricts that chronology. A transfer from ray $a$ at $X$ to a second observation $Y$ contributes a multiple of $a\cdot(X-Y)$. It is nonnegative for a nonnegative coefficient since $X$ supports $a$, and vanishes for either sign if $Y$ also supports $a$. If two consecutive labels are at the same point, their intervening term in (3) is zero. Splitting them in the prescribed rank order cannot remove a term at a positive distance.

\subsubsection{The first transition above the equilateral case}
\label{w:12}For \(\sqrt3\le t\le1.78\) use coordinates divided by \(\sqrt J\) from unit-base scale. Put
\[
 \begin{gathered}\rho=2t/J,\quad d=2/J,\quad \nu=1-d,\quad E=(0,-1),\quad N=-E,\\
 A=(-\rho,\nu),\quad B=(-\rho,d),\quad C=(\rho,d),\quad D=(\rho,\nu).\end{gathered}
\]
Each of \((A,C,E),(B,D,E)\) has lengths \(1,1,2/\sqrt J\) in some order and sum zero. Every rotated or reflected triple has support payment at least \(t/J\) in these coordinates, by (1). A unit of source mass thus yields \(t/\sqrt J\) in unit-base length before dividing by the prefix radius.

For $C_+$ use the sector calculation on page~\pageref{page:c3} with $K=\sqrt J/2$. This proves feasibility for every $t\ge\sqrt3$. The following comparisons address optimality.

Initially for \(1.768\le t\le1.78\) define \(h=2\arctan q,\ c=\cos h,\ s=\sin h,\ k=\tan h,\ \sigma=tc+s,\ G=k+8(\sigma-t)/J\). Put
\[
 W_4(t)=\min_{.022\le q\le.045}\frac{t\sqrt J}{2\sigma}\sqrt{1+G^2}.
\]
Denote the minimizer by \(q_4\). Use the following scaled vertices at \(q_4\),
\[
 (-X,Y),\ (-P,0),\ (0,H),\ (P,0),\ (X,Y).
\]
Here
\[
 X=\frac t{4\sigma},\quad Y=\frac{t(1-4X)}J,\quad H=Y+kX,\quad P=H/G.
\]
Since \(G(X-P)=Y\), the four slopes alternate between \(-G,G\) in the order \(-,+,-,+\). Their length is \(W_4\) by adding horizontal spans. For escape test each of the five hull normals \((\pm G,-1),(0,-1),(\pm k,1)\) aligned with each member of the first triple. Two bottom payments equal \(2\rho X+Y=\rho/2\). Two roof payments equal \(2(\rho c+ds)X=\rho/2\) by using the outer points and rotating \((N,-D,-B)\) by \(h\) or reflecting. For the other eleven, one multiplies complex coordinates by the normal times the conjugate of the chosen member, and checks the rescaled payment directly. All order, slope and support inequalities are strict on 256 closed slope cells.

\subsubsection{A finite exclusion of other cut geometries}
\label{w:13}Write \(z=\tan(V/2),w=\tan(U/2)\), hence \(0\le z\le w\le\infty\). The tabulated fields cover \(z\ge1/60\) except for
\[
 1.768\le t\le1.78,\qquad .022\le z\le w\le.045 .
\]
Every box covered by a fixed field has a lower bound above \(C_+\). The remaining square is treated in the two-cut calculation below, and page~\pageref{w:14} treats smaller \(z\).

Write \(H(x)=R_{2\arctan x}N\) for rotation \(R_\theta\), and use the opposite ray for a label G. Labels F,T have ray \(E\). A source of sign \(\epsilon=\pm1\) and tilt \(x\) rotates the balanced triple
\[
 (-2\epsilon t,2),\quad(2\epsilon t,t^2-1),\quad JE .
\]
The downward flag $d$ negates all three. The unnegated flag $u$ keeps the original sign. The coefficient tests use rays multiplied by \(J\) throughout. Each $p$ term adds weight times the ray of its first label there and subtracts it at its second label. This pays nonnegative work.

If a box has \(l\le z\le h,\ j\le w\le k\), the required chronological subsequence is
\[
 H(k),\ F,\ H(\max(l,j)),\ H(-l),\ T,\ H(-h).
\]
To see the precedence directly, first take an interior point of this box with $z\le w$. Since the half-angle tangent is increasing, a finite $k>w$ puts $H(k)$ in the left exterior and $h>z$ puts $H(-h)$ in the right exterior. The bearing of $H(\max(l,j))$ is at most $U$ and is nonnegative. The bearing of $H(-l)$ lies between $-V$ and zero. Their central copies are therefore visited in the stated order. Omit an infinite outer endpoint and identify the middle observations if the two labels agree. When an exterior portion is empty its observations occur at the corresponding bottom point on the side prescribed in Lemma~\ref{lem:orders}. At a wall use the entire list from one incident open cell. A central and an exterior copy at a cut can then be the two different ends of one edge.

The circular order of the rays is computed at the midpoint by integer determinants and a half-plane flag. The adjacent determinants are positive at both ends, apart from the coincident F,T pair. Indeed each unwrapped angle varies by at most twice the change in \(\arctan t\), with a constant coefficient. A difference is monotone and varies by less than \(\pi\), precluding a hidden order change.

At each cardinality enumerate cyclic intervals of marks. Retain only those whose intersection with the required list is a prefix and which belong to a full growth path, by forward and backward passes. For each resulting sum \(S\) with total source mass \(m\), check \(4m^2(1+9t^2)-9|JS|^2>0\) by the five coefficients of the quartic after positive interval substitution. Here \(S\) denotes the unmultiplied sum. This proves the strict lower bound by (3). There are 748 boxes, 34,410 masks and 172,050 coefficient tests. The minimum relative coefficient slack exceeds \(8.93\cdot10^{-9}\). Compress each cut by \(x/(1+x)\), split at all slope and lower-cut endpoints, and merge the upper-cut intervals. The 4,654 strips reach 1 in this coordinate. Closed boundaries follow by limits.

\subsubsection{A quantitative bound at a small cut}
\label{w:14}On \(0\le z\le1/60\) put \(a=\cos V,b=\sin V,\ R=R_{-V}\), and
\[
\begin{aligned}
 X&=t(3-13z^2+13z^4-3z^6)-10z+12z^3-10z^5,\\
 Y&=1+17z^2-17z^4-z^6-t(10z-12z^3+10z^5),\\
 m&=4a(aY+bX),\quad n=\frac{(t^2-1)X-2tY}{2(ta-b)},\qquad l=2(Xb+Ya).
\end{aligned}
\]
Use the two sources \((A,C,E)\) and \(R(-C,-A,N)\) with masses \(m,n\). Split the bottom and cut normals by equal supports to obtain the following chronological groups, indexed \(0,\ldots,7\),
\[
 \{mA,\ 2YE,\ -nRC\},\quad lRN,\quad(m-2Y)E,\quad
 \{mC,\ -nRA,\ (n-l)RN\}.
\]
The two left rays and \(F\) precede the inner right-cut mark. The opposite two rays are beyond the cut, since \(V<\alpha,\ 2\alpha+V<\pi\). Use \(T\) before the final group. The 36 permitted orders include all possibilities, giving 17 distinct prefix sets including the empty and full sets.

With \(P^2=X^2+Y^2\) the checker proves \(m,n\ge1,\ X\ge4,\ t(1-z^2)-2z\ge1\) and
\[
 \begin{split}
 P^2-|S|^2 &\ge
 \begin{cases}
 0 & S\text{ on }02,012,0123,01234\ \text{(identities)},\\
 (t^2-3)/50 & S\text{ on }012347,\\
 1/100 & \text{otherwise},
 \end{cases}\\
 4(1+9t^2)(m+n)^2&\ge9J^2 P^2(1+z/20).
 \end{split}
\]
Consequently in unit-base length
\[
 {\quad \ell^2/C_+^2\ge1+z/20.\quad}
\]
In particular this entire geometry is too expensive when \(W_4<C_+\).

The calculation factors the masses into polynomials, verifies the defining divisions and balance, and multiplies all forces by \(J(1+z^2)\). It substitutes \(t=(\sqrt3+1.78x)/(1+x),\ z=y/[60(1+y)]\), clearing powers of the positive denominators. All coefficients \(A+B\sqrt3\) are tested by integer sign and square comparisons. The 1,819 entries include eight zero slots. The four identities are tested separately. This proof includes \(\sqrt3\) itself.

\subsubsection{Unequal cuts in the competing square}
\label{w:15}Write \(h=(U+V)/2,\ \delta=(V-U)/2,\ q=\tan(h/2), k=\tan h\), and \(g=\max(G(t,q_4),\tan 2h)\). Number the observations from zero,
\[
 \begin{gathered}
 A,\ B,\ R_U N,\ -R_U D,\ -R_{-V}C,\ E,\ R_U N,\ R_{-V}N,\ E,\\
 C,\ D,\ -R_U B,\ -R_{-V}A,\ R_{-V}N .
 \end{gathered}
\]
Use the triples \((0,9,8),(1,10,8),(2,3,11),(4,12,13)\) with masses \(m,n,a,b\) below. The central order is \(5,6,7,8\), flanked by the first and last five in arbitrary orders. Indeed \(U,V<.09\), and the unshifted exterior side rays have bearings of magnitude \(\alpha\) or \(\pi-2\alpha\). The shifted exterior rays have magnitudes between the respective cut and \(\pi\) on their indicated sides since \(U,V<\pi-2\alpha\) and \(U+V+\alpha<\pi\). Equal support pairs are \(5,8\), \(6,2\) and \(7,13\).
\[
\begin{aligned}
 K&=1-4\rho g+gk,\quad f=-K\tan\delta/(\nu-d),\quad m=2g+f,\ n=2g-f,\\
 L&=2g\sin V/\sin(2h),\quad R=2g\sin U/\sin(2h),\\
 M&=1-4\rho g+L\sin U,\qquad D'=g\sin(2\delta)/\sin(2h)-(\nu-d)f,\\
 Z&=2(\rho\cos(2h)-\nu\sin(2h)),\\
 a&=[M(\cos V-t\sin V)+D'(t\cos V+\sin V)]/Z,\\
 b&=[M(\cos U-t\sin U)-D'(t\cos U+\sin U)]/Z .
\end{aligned}
\]
Divide the bottom equally. Move amounts \(L,R\) from the outer to the corresponding inner cut marks. The successive prefix sums after all left marks, then after the first bottom, then after both inner marks and after the second bottom are \((-1,g),(-1,-g),(-1,g),(-1,-g)\). At the intervening step the squared slack against \(1+g^2\) is \(2L\sin U(g\cot(2h)-1)\ge0\).

The checker proves positive masses, \(K,Z>0\), and strict norm slack for the 30 nonempty proper subsets of the left group over the entire square, allowing both orders of \(z,w\). Reflection handles right suffixes. For a subset with complementary sum \((x,y)\), its squared slack is also \(2(gy-x)-x^2-y^2\). The larger of the two certified lower bounds suffices. There are 406 terminal boxes with maximum depth ten. All interval endpoints are integers in units of \(10^{-72}\). No tangent pole or denominator change is permitted.

\subsubsection{Selection and the exact second crossing}
\label{w:16}The symbolic identities give
\[
 a+b=\frac{KJ}{2(tc+s)}\sec\delta,\qquad c=\cos h,\quad s=\sin h .
\]
They check the square of the identity, with the positive sign established separately. Thus after dropping the factor \(\sec\delta\ge1\) on this positive term, (3) gives a unit-base lower bound
\[
 V_g(h)=\frac{t\sqrt J}{2\sigma}\frac{1+gG}{\sqrt{1+g^2}} .
\]
Let \(g_*=G(t,q_4)\). The derivative of \(V_g\) in \(g\) has the sign of \(G-g\). On the square \(G>\tan 2h\) by the guard check. Whenever \(g\ne g_*\), increasing from \(g_*\) therefore only improves the bound. At fixed \(g_*\) the derivative in \(h\) has sign
\[
 g_*\dot G\sigma-(1+g_*G)\dot\sigma,\qquad
 \frac{d}{dh}\big[g_*\dot G\sigma-(1+g_*G)\dot\sigma\big]
 =\sigma[1+g_*(G+\ddot G)]>0 .
\]
It vanishes at \(q_4\). Hence \(V_g(h)\ge W_4\). Equality requires \(\delta=0\) and \(q=q_4\).

Use the stationary test
\[
 F=\sigma G\dot G-(1+G^2)\dot\sigma,\quad
 \dot G=c^{-2}+8\dot\sigma/J,\quad \ddot G=2s/c^3-8\sigma/J.
\]
It has the derivative sign of the \(W_4\) objective. On the full guard its derivative is strictly positive. Opposite signs at .032 and .033 and refinement on each slope cell give \(.183\le g_*\le.184\). The derivative tests of this comparison use 23 adjacent tilt intervals of width .001. The function \(9(W_4/C_+)^2=(1+9t^2)(1+G^2)/\sigma^2\) has strictly negative partial derivative in \(t\) along the selected boxes. This is its total derivative by stationarity. Its crossing of 9 has opposite signed residuals on the two endpoints of the next bracket. In particular
\[
 1.76995755450821440684235447897<t_+<1.76995755450821440684235447898 .
\]
These comparisons complete the value argument through \(t=1.78\). The strict margins at \(t=1.768\) exclude an artificial break where the two certificate domains meet.

\subsubsection{Extending the four-link proof to slope 2.30}
\label{w:20}On \([1.78,2.30]\) use the objective \(B_4(t,q)\) from page~\pageref{w:12}, now on \(0\le q\le.052\). The notation \(W_4\) always means its minimum on the indicated guard. Overlap at 1.78 causes no change in value since both intervals contain the same stationary root.

On \(26\times52\) rectangles direct differentiation gives \(F'>0,\dot G>0\), and the fixed-\(g_*\) derivative test on page~\pageref{w:16} for \(.15\le g_*\le.20\). Here the prime on \(F\) is with respect to \(h\). It also checks
\[
 \frac{G-\tan 2h}{2q}
 =\frac{8(1-tq)}{J(1+q^2)}
 -\frac{(1+q^2)^2}{(1-q^2)(1-6q^2+q^4)}>0
\]
with the endpoint interpreted by continuity. The signs of \(F\) put \(q_4\) in \((.030,.042)\). The bounds on \(g_*\) and the upper path tests hold on 294 terminal intervals. The extra upward normal is harmless even with a collapsed central link.

The 22 strips in this continuation carry rational trial parameters. Write \(N_0=JG\). For 1,113 fixed fields one checks, at the trial parameter,
\[
       (J^2+N_0^2)|JS|^2<4\sigma^2J^2m^2 .
\]
Thus the cost exceeds \(B_4(t,q_{\rm trial})\ge W_4(t)\). The 44,145 masks have relative coefficient slack above \(1.33\cdot10^{-7}\). Through \(2.08\), the small-cut forces on page~\pageref{w:14} pass this same comparison on \(0\le z\le1/60\), by 340 polynomial tests using 74,392 coefficients.

Above \(2.08\) the small corner also has \(w\le .05\). Set \(z=ew,\ 0\le e\le1,\ D_0=(1+e)(1-ew^2)\). The removable quotients on page~\pageref{w:15} become
\[
 L=\frac{2ge(1+w^2)}{D_0},\quad R=\frac{2g(1+z^2)}{D_0},\quad
 \frac{\sin2\delta}{\sin2h}=\frac{(e-1)(1+ew^2)}{D_0}.
\]
The 175 analytic patches pass on 16,462 subboxes. Both end groups are tested, and \(q\le(z+w)/2\) by concavity of arctangent. The minimization argument therefore applies. Merging intervals as on page~\pageref{w:13} finishes all 4,316 strips of the cover.

\subsubsection{Opening the middle link}
\label{w:21}For \(2.30\le t\le2.64\) use \(0\le q\le.09\), writing \(C=\cos2h,\ S=\sin2h,\ A=S/C\). Define
\[
 B_A=\frac{t\sqrt J}{2\sigma}(C+GS),\qquad
 W_A=\min_q B_A,\qquad T_A=16(\sigma-t)C\sigma+(16tsc-J)\dot\sigma .
\]
The derivative of \(B_A\) has the sign of \(T_A\). On 1,020 rectangles interval differentiation gives \(\dot T_A,\dot F,\dot G>0\), and the fixed-slope derivative bound of page~\pageref{w:16} for \(g_*\in[.165,.175]\). In the respective ranges \(2.30\) to \(2.465\) for \(B_4\), and \(2.46\) to \(2.64\) for \(B_A\), the minimizing roots belong to \((.035,.058)\). The same enclosures give the upper tests.

We have \(B_4^2-B_A^2=t^2 J(GC-S)^2/(4\sigma^2)\). At a root of \(G=A\) the two objectives thus have equal derivatives. A contact on either stationary branch is shared. Its equations reduce to
\[
 T_A=0,\qquad P=J-8cC(1-tq)=0
\]
because \(cCJ(G-A)=-sP\). Take the resultant in \(q\) of the reduced numerators. The polynomial is specified in Section~\ref{sec:exact}. A rational real-root count gives one distinct root on \([2.30,2.64]\). Both traces of \(G-A\) are positive at \(2.46\) and negative at \(2.465\). Continuity proves existence and rules out a spurious elimination root. Call it \(t_d\simeq2.4603597178509765\).

For \(t\le t_d\), use page~\pageref{w:15} with \(g=\max(g_*,A)\), \(g_*=G(t,q_4)\). Where \(A\le g_*\), page~\pageref{w:16} gives \(V_{g_*}\ge W_4\). Let \(A(q_0)=g_*\). Then \(q_0\ge q_4\), \(G(q_0)\ge g_*\), and both partial derivatives of \(V_g\) are nonnegative there. Thus \(B_A=V_A\) has nonnegative derivative there and thereafter by the sign of \(T_A\). This proves \(V_g\ge W_4\) also beyond \(q_0\). For \(t\ge t_d\) take \(g=A\) throughout. Then \(V_g=B_A\ge W_A\).

\subsubsection{A construction and a complete cover at the junction}
\label{w:22}Use \(X,Y\) from page~\pageref{w:12} with the selected \(q_A\), and set
\[
 g=A,\quad Z=X-\frac{2Y}{g-k},\quad H=Y+k(X-Z),\quad P=Z+H/g .
\]
Replace the center by \((-Z,H),(Z,H)\). Since \(2Y/X=G-k\), we have \(Z\ge0\) exactly on the required side of the collision. The half-length in scaled coordinates is \(Z+(X-Z)/C\), giving \(B_A\) by \((1-C)/(S-kC)=S\). The four tight supports persist, and the other fourteen pass directly. The split at the middle adds a vertical roof normal.

The seven slope intervals have endpoints
\[
 2.30,\ 2.38,\ 2.46,\ 2.465,\ 2.55,\ 2.60,\ 2.63,\ 2.64 .
\]
For \(w\ge.11\) the 29 fixed fields cover every lower cut by interval merging. Inside the square \([0,.11]^2\), the subdivision proceeds by exact midpoints. An excluded box must have \(\min z>\max w\). On 156 inner leaves it invokes the analytic method on page~\pageref{w:21}, with ten checked twice across the switch. There are 2,860 accepted subboxes. On the 609 other leaves it reads eight fields, one per corner. Each has mass \(10^8\). Operations are the four triples on page~\pageref{w:15}, the three signed equal-support transfers, and nonnegative transfers between distinct ordered labels in lexicographic order.

Put \(D=(1+z^2)(1+w^2)\), \(Y'=JDS\) for a prefix \(S\). A trial must satisfy \(P_0|Y'|<R_0mD\), where
\[
\begin{aligned}
 P_0&=(1+C_*^2)J^2+N_0^2,& R_0&=4C_*\sigma J^2 &&(B_4),\\
 P_0&=J+16(\sigma-t)sc,&R_0&=2\sigma J &&(B_A).
\end{aligned}
\]
The first follows by \(2C_*\sqrt{1+G^2}\le1+C_*^2+G^2\), \(C_*>0\). It also suffices on the \(W_A\) side by page~\pageref{w:21}. A negative trial index denotes the second test at its absolute value, only above the switch.

Substitute each variable as \((a+bx)/(1+x)\). After clearing denominators and linear corner weighting, degrees are \((7,3,3)\) or \((5,3,3)\). At every coefficient the vector norm must be strictly smaller than the scalar budget. Positive combination and the triangle inequality suffice. Each test uses 31 nonempty subsets per end and four central sums, giving 4,329,600 comparisons including repetitions.

\subsubsection{The late five-link comparison}
\label{w:23}Take \(2.64\le t\le3.415\). Let \(W_A\) minimize page~\pageref{w:21}'s formula on \([.0275,.06875]\). Its derivative sign test is strictly increasing by 1,560 interval evaluations, with extra coverage to \(3.42\). The 512 slope cells bracket the root inside \((.035,.058)\) and verify \(A>G\) there and all upper tests. Hence the guard change has no effect at \(2.64\).

There are 343 boxes labeled for the analytic \(A\) bound. Both cuts are in the new guard. Hence their angular mean has half-angle parameter there as well. Use \(g=A\) on page~\pageref{w:15}. On 33,854 terminal boxes the 60 proper subset tests, positive masses and all denominator signs pass. This argument treats arbitrary unequal cuts. The remaining competitors require discrete fields or the second square below.

The two programs compute orders and expand coefficients directly. Here all rotations use the integer numerator pair \((b^2-a^2,2ab)\) with denominator \(a^2+b^2\) for parameter \(a/b\). New tilts \(e>0\) rotate \((B,D,E)\) and \(e<0\) rotate \((-C,-A,N)\). A mirrored box interchanges the cuts by reflecting and reversing the competitor. Every added triple is balanced. A horizontal pair \((-2t,0),(2t,0)\) in the \(J\)-scaled coordinates at \(F,T\) has nonnegative work, since \(F\) lies to the left of \(T\).

For the moving rays sort the left and right bearings by determinant at every corner, separating sides by horizontal sign. Require the same lists on all corners, with the cut marks adjacent to the middle. To see why this suffices, write every unwrapped bearing as a constant plus a multiple of \(\arctan(1/t)\) of size at most two and at most one of \(U,-V\). The variation of a single angle is at most \(2/(1+2.3^2)+2(.27)<\pi/2\). A change in half-plane would cross a boundary and return or change a corner sign, since extrema occur at corners. The cut itself can reach vertical at zero. Each side then lies on a fixed semicircle and the adjacent differences keep their sign by the same affine argument.  Fixed bearings use page~\pageref{w:13}.

\subsubsection{Checking every allowed prefix}
\label{w:24}We next verify that the enumeration covers every allowed prefix.

Inside either exterior group a chronological left prefix or a reverse chronological right suffix must be consecutive in its list. The connecting arc through the central observations is impossible, since those observations are still missing from this prefix or suffix. For fixed fields use the whole circle and the precedence list on page~\pageref{w:13}. Tied contacts at a single vertex may be visited in boundary growth order. Only the stated equal-support transfers may have either sign.

Start from the entire list. Remove a final observation at either end, or anywhere on the first deletion from a circle. For a prescribed subsequence, disallow removing an earlier member while a later one remains. A forced set of size \(k\) must occur at level \(k\). A forbidden set cannot occur at its level. Retain a state reachable from the top which admits a completion to the empty set. Induction on cardinality proves that these are exactly the possible masks for the relaxed order constraints. If a tree asks whether a particular prefix occurs, send its two cases to the children with a forced and forbidden set respectively. Both alternatives are checked. In a few boxes all nonempty subsets are used directly. 

For the later \(A\) trials replace \(P_0\) on page~\pageref{w:22} by \(\eta P_0\), with \(0<\eta\le1\). Use degrees \((5,3,3)\) for the weighted moving fields and degree four for fixed fields without endpoint interpolation. For the steep fields use \(P_0=1,\ R_0=2G_0(t)\) with the quadratic bounds on page~\pageref{app:late}. Here the weighted degrees are \((3,3,3)\) or three. Reconstruct the force components, require exact zero total and a positive budget, then square and compare integers at each coefficient. Each auxiliary tilt uses the same cut denominators as the other columns. 

\begin{center}\tr
\begin{tabular}{@{}lr@{}}\hline
Quantity & Recomputed total\\\hline
Records & 5,022\\
Order leaves & 65,648\\
Occurrences of prefix masks & 4,536,339\\
Strict coefficient inequalities & 351,810,543\\\hline
\end{tabular}
\end{center}
These are overlapping verification counts. They do not measure the number of distinct optimal paths or angles.

\subsubsection{The second five-link construction}
\label{w:25}We now derive the second five-link construction.

On \([3.404,3.415]\) also use the following objective. Retain \(c,s,C,S\) as on page~\pageref{w:21}. Set
\[
 \xi=S+C/t-J/(4t),\qquad
 x=\frac{\sqrt{1+t^{-2}-\xi^2}+\xi/t}{1+t^{-2}},\qquad y=x/t-\xi .
\]
Thus \(x^2+y^2=1\). Define
\[
 B_B=2\sqrt J\left[\frac14-\frac{q(C-x)}{t+q}\right],\qquad
 W_B=\min_{.039\le q\le.068} B_B .
\]
The derivative sign in \(q\) is that of \(-t(C-x)-q(t+q)(C'-x')\). Its derivative is positive by the 319 interval tests, using
\[
 x'=\frac{y\xi'}{x+y/t},\qquad x''=\frac{y\xi''-(x')^2-(y')^2}{x+y/t}.
\]
The root is bracketed strictly between .05625 and .06796. In particular it lies in the square on page~\pageref{w:26}.

Use the six points from page~\pageref{w:22}. In the following equations \(e\) is a length. Set
\[
 \begin{gathered}\beta=y/x,\quad e=\frac{tq}{(t+q)(t+\beta)},\quad Y=e\beta,\quad
 X=\frac{1-JY/t}{4},\\ P=X-e,\quad
 V_0=\frac{Y+ke}{A-k},\quad Z=P-V_0,\quad H=AV_0 .\end{gathered}
\]
The arm length is \(Z+e/x+V_0/C\). Subtract the bracket in \(B_B\), multiply by \(x/e\), and use \(A-k=k/C\) and the definition of \(\xi\). The residual is \(1-x^2-y^2-y(x/t-y-\xi)=0\).

The bottom payments remain \(2\rho X+Y=\rho/2\). Put \(X_q=\rho c-\nu s,\ Y_q=\nu c+\rho s,\ P_q=\rho c+ds\). The left roof payment uses the leftmost point, left foot and rightmost point. It equals
\[
 2P_qX+Y_qY-X_qe=\rho/2
\]
by \(P_q/\rho-Y_q=X_q/t\) and \(e+Y/t=q/(t+q)=(P_q-\rho)/(2X_q)\). Reflect for the other roof. For each remaining alignment use the direct lower projection sums on page~\pageref{w:12} with \(\beta\) replacing the outer slope. The order and support tests are strictly positive.

\subsubsection{The second square and its two exact unit norms}
\label{w:26}For \(z,w\in[144/2560,174/2560]\) use the forces on page~\pageref{w:15} with the following new weights. Evaluate each subscripted expression at its own cut \(q\). The same equations work without the ordering restriction \(z\le w\).
\[
 E_q=dc-\rho s,\quad \ell_q=(C-x)/X_q,\quad
 f_q=\frac1{2\rho}-\ell_q P_q/\rho=S+y-\ell_q Y_q.
\]
The second expression follows from \(P_q/\rho-Y_q=X_q/t\) and \(y=x/t-\xi\). For the four sources use masses \(m,n,\ell_w,\ell_z\), where
\[
 m+n=f_w+f_z,\qquad
 (\nu-d)m=f_w-\ell_w E_w+\ell_z E_z-d(f_w+f_z).
\]
Split the bottom at \(F,T\) with shares \(f_w,f_z\) and transfer \(2s_w,2s_z\) from the outer to the inner marks. The left group has forces
\[
 mA,\quad nB,\quad(\ell_w-2s_w)(-s_w,c_w),\quad
 -\ell_w(X_w,Y_w),\quad-\ell_z(P_z,E_z),
\]
where \(A,B\) here are the rays on page~\pageref{w:12}. Their sum is \((-C_w,f_w-S_w)\), since \(X_q+s=P_q,\ Y_q+E_q=c\). Without the fourth force the sum is \((-x_w,y_w)\), exactly of norm one. The full sum is shorter than one because \(0<f_w<2S_w\). After the first three inner marks the sums are \((-C_w,-S_w),(-1,0),(-C_z,S_z)\), all unit vectors. Reflection and the interchange of \(w,z\) handle the right end.

Check the other 29 proper nonempty subsets by direct interval summation. If needed subtract the complementary sum from the known full sum, or within the four-element subset of norm one subtract from its exact sum. Split the widest normalized side and repeat. This gives 20,572 accepted boxes in 11 slope slabs, with all sign guards strict.  The mask of the exceptional subset is \(23=1+2+4+16\).

By \(t(f_q+\ell_q)=J[1/4-q(C-x)/(t+q)]\), (3) now yields an unrestricted comparison on the whole square,
\[
       \ell\ge\tfrac12[B_B(t,w)+B_B(t,z)]\ge W_B(t).
\]

\subsubsection{Comparison of the two five-link lengths}
\label{w:27}Write \(D_\eta=2(\eta W_A-W_B)/\sqrt J\). To isolate the crossing differentiate the two normalized objectives at their stationary parameters. The chain terms vanish. For \(q_A\) put \(H_0=1+16(\sigma-t)sc/J\). The partial derivative of \(tH_0/\sigma\) is
\[
 \frac{sH_0}{\sigma^2}+\frac{16tsc}{\sigma J^2}
 [(c-1)J-2t(\sigma-t)] .
\]
For \(q_B\) use \(x_t=y[(x-C)/t^2-(1-t^{-2})/4]/(x+y/t)\). The derivative of the normalized second length is \(4q[x_t+(C-x)/(t+q)]/(t+q)\). Throughout the first interval below \(D_1'>0\), and its values have opposite signs at the endpoints. Call the unique zero \(t_e\). Bisection with directed arithmetic gives
\[
 {3.41008486041085711415302068947690928<t_e<
 3.41008486041085711415302068947690929}.
\]
The two endpoint tests have opposite strict signs.

For the remaining four intervals the discounted difference is positive at the left endpoint and has positive derivative throughout. The table states conservative lower bounds on \(10^6 D_\eta\).
\begin{center}\tr
\begin{tabular}{@{}lll@{}}\hline
Slope range & Minimum multiplier & Lower bound\\\hline
\(3.404\) to \(3.4102\)&1& Use both branches\\
\(3.4102\) to \(3.411\)&.9999996&.668\\
\(3.411\) to \(3.412\)&.999992&.561\\
\(3.412\) to \(3.4135\)&.999984&1.909\\
\(3.4135\) to \(3.415\)&.999970&1.964\\\hline
\end{tabular}
\end{center}
Using only eligible records and the second square from \(3.404\) onward, one compactifies the cuts as on page~\pageref{w:13}. In each open strip in \(z\) beginning at \(l\), sorted overlapping \(w\) intervals must reach 1 from \(l\). The 144 slope strips and 6,242 merge chains cover the closed domain by continuity. Thus every competitor pays at least \(W_A\) through \(t_e\) and \(W_B\) thereafter through \(3.415\). Each lower bound is attained. This includes the whole \(73.1\dd\)--\(73.5\dd\) interval, since the tangent there lies strictly between \(2.64\) and \(3.404\).

\subsection{Exhaustion of the steep orders}
\label{app:late}Use $J=1+t^2$, $\eta=2/J$, $\mu=1-\eta$, $\rho=2t/J$, $c=t/\sqrt J$, $\epsilon=\arctan(1/t)$, $K_0=\kappa=\pi/2-\epsilon$, $z=\tan(V/2)$ and $w=\tan(U/2)$. Define
\[
 A_0=(-\rho,\mu),\quad B_0=(-\rho,\eta),\quad C_0=(\rho,\eta),\quad
 D_0=(\rho,\mu),\quad E=(0,-1),\quad N=-E.
\]
Rotations and reflections of $(A_0,C_0,E)$ and $(B_0,D_0,E)$ have work at least $c$ by (9). For $3.415\le t\le3.61$ retain the construction on page~\pageref{w:26} on the square $z,w\in[141/2560,174/2560]$. The same exact unit sums and 29 remaining subset tests at each end apply. The steep comparison checks the signs over this enlarged domain and encloses its stationary selector in $(.058,.063)$.

\subsubsection{Interpreting the finite fields}
Put \(H(q)=n(2\arctan q)\), and \(R_q\) for rotation by \(2\arctan q\). A field means an assignment of forces, with a rule selecting it on a set of possible visit orders.

In a box \(l\le z\le h,\ j\le w\le k\) the chronology contains the subsequence
\[
     H(k),F,H(\max(l,j)),H(-l),T,H(-h).
\]
Omit infinite outer endpoints and merge equal central labels. This is precisely the fixed subsequence of Appendix~B.2, with the same choice of copies in Lemma~\ref{lem:orders}. At a shared cell wall use the fixed subsequence and the force assignment of one incident cell. The exceptional variants are specified in C.4--C.5.

The source \((\mathrm u,-1,q)\) rotates \((C_0,A_0,E)\), and \((\mathrm u,1,q)\) rotates \((B_0,D_0,E)\). The flag \(\mathrm d\) negates the triple. The last mark is \(H(q)\) or \(-H(q)\) as appropriate, with \(F\) for an unrotated bottom. The symbol \(\mathrm s\) adds this source with positive weight. The symbol \(\mathrm p\) adds the indicated normal at its own support mark and subtracts it at the second mark. These operations preserve the lower payment.

For \(U=2\arctan w,\ V=2\arctan z\), use the following list from index zero.
\[
\begin{gathered}
 A_0,B_0,R_w N,-R_wD_0,-R_{-z}C_0,E,R_w N,\\
 R_{-z}N,E,C_0,D_0,-R_w B_0,-R_{-z}A_0,R_{-z}N .
\end{gathered}
\]
The triples are \((0,9,8),(1,10,8),(2,3,11),(4,12,13)\). Append a rotated \((B_0,D_0,E)\) at each positive extra tilt and a rotated \((-C_0,-A_0,N)\) at each negative one. The first three allowed transfers \((5,8),(6,2),(7,13)\) can be signed by equality of supports. Then come all ordered pairs of distinct indices in lexicographic order, for nonnegative transfers. A mirrored input exchanges cuts by reversing and reflecting. The middle chain is \(5,6,7,8\).

Here is the correspondence for the moving list. Number its entries from zero as displayed. The middle observations, always in chronological order, are
\[
  5=F,\qquad 6=X_{i+1},\qquad 7=X_j,\qquad 8=T .
\]
In particular $6,7$ may occupy a single vertex. The exterior cut observations are $2=X_i$ and $13=X_{j+1}$. All other entries belong to the exterior groups by the rank tests. Let $L_e,R_e$ be the complete sets of exterior labels. Every nontrivial prefix is of one of the following kinds, up to taking its complement:
\[
 \begin{gathered}
 \text{a left exterior prefix},\qquad
 L_e\cup\{5,\ldots,b\}\quad(5\le b\le8),\\
 \text{a right exterior suffix read in reverse}.
 \end{gathered}\tag{V}
\]
The whole left group with no middle marks is itself an exterior prefix. The whole right group is handled by balance. On either side the spatial list is linear, so only its two ends may be peeled from a remaining interval in reverse growth order. Apply the two passes of Appendix~B on these linear lists, imposing the required and forbidden sets on the appropriate side. For a reflected field interchange the roles of the two groups and reflect all forces as in Lemma~\ref{lem:orders}. Neither a coincident point nor a zero-length exterior allows a fresh choice of the middle order. This proves that (V) contains every partial sum needed in (3).

\subsubsection{Proving exhaustion and the bound from a field}
For fixed marks the order starts on the positive horizontal axis and is sorted counterclockwise at the midpoint. The comparison tests the determinants of adjacent pairs at the ends, with the bottom duplicate \(F,T\) treated separately. Each angle lifts to a constant plus a multiple of \(\epsilon\) of absolute coefficient at most two. Its adjacent difference varies by at most \(4|\Delta\epsilon|<\pi\), so a positive determinant at the two ends cannot hide a collision. For moving marks distinguish left and right by the sign of the horizontal component. Within each half all successive gaps have the correct sign at every corner. They are affine in \((\epsilon,U,V)\) and have range less than \(\pi\) on a box (use \(w,z\le .2\) and the slopes considered here). Thus there is no interior reversal. The cut contact at \(z=0\) is assigned by its one-sided limit.

For fixed marks retain circular intervals of ranks as possible prefixes. For moving marks use linear intervals of each exterior group, reading the right group backwards. Include the full left group followed by each initial portion of the middle chain. At each branch take both possibilities for occurrence of a specified prefix. Forward reachability adds one member, respecting the precedence chain, required masks and banned masks. Backward reachability discards partial orders without a completion. Induction on the size of the interval proves exhaustiveness. By balance, controlling reversed suffix sums suffices.

Split at every slope endpoint. On \([a,b]\) with \(a\ge3.8\) use \(z\le1/a\). Otherwise take \(z\) unbounded. In each strip in \(z\) starting at \(l\) one joins intervals in \(w\) from \(l\) all the way to infinity. This includes every \(w\ge z\). Repeat for the three order alternatives of the exceptional order below, inserting the square of the five-link bound only up to \(3.61\). The union contains all 1,819 strips.

Let \(G=A+Bt+Ct^2\) from the next table. A prefix with vector \(S\) and total source mass \(M\) must satisfy \(J|S|<2MG\). Then (3) pays more than \(t\sqrt J/(2G)\). The final coefficient calculation proves these inequalities over whole boxes from integer coefficients.

\begin{center}\small\strutrow
\subsubsection{Comparison with the proposed winner}
\begin{tabular}{@{}lllll@{}}\hline
Slope & \(A\) & \(B\) & \(C\) & Lower length exceeds\\\hline
\(3.415\) to \(3.61\)&.0814278&.94100485&.01432148&\(W_B\)\\
\(3.61\) to \(3.8\)&1.716113&-.14255883&.18907256&\(Z\)\\
\(3.8\) to \(3.89\)&1.5962297&-.07905225&.18066249&\(Z\)\\
\(3.89\) to \(5.68\)&.5115&0&.232&Selected shoulder through \(80\dd\)\\\hline
\end{tabular}
\end{center}
Only the last row's portion through \(80\dd\) is used. The indicated comparisons follow on the strips by the same interval argument. They use the whole specified interval of each selected parameter.

On \(3.415\le t<3.60\) the square gives \(W_B\) and all other fields exceed \(W_B\). For \(3.60\le t\le3.61\) the exceptional order can instead give \(Z\), so use \(\min(W_B,Z)\). Both constructions are available on the overlap. From \(3.61\) through \(3.8\) the exceptional order gives \(Z\) and the rest exceed it.

From \(3.8\) through \(3.89\) we can receive \(Z\) or \(U_0\) according to the cuts. Their lesser length is attainable. From \(3.89\) to \(3.97\) the \(Z\) comparison suffices for its exceptional order, since \(Z\) exceeds the selected shoulder there. After \(3.97\) no special order remains. The upper end of this comparison is \(\cot(\pi/18)<5.68\).

A tie among candidate curves supplies two upper bounds. The lower comparison above is indexed by the cuts of a putative cheaper competitor. Neither its contacts, their order, its symmetry nor its number of turns is taken from either candidate. The argument applies the support reduction and the full field tests even when those contacts differ.

\subsubsection{The zigzag and the exceptional order}
Let \(K=1/\rho,\ \delta=(\sqrt{4K^2-9}-K)/3,\ A=K-\delta\) and put
\[
 b=\frac1{2(1+A/\delta+KA)},\quad h=bA,\quad a=h/\delta .
\]
Visit \((0,0),(b,h),(a+b,0),(a+2b,h)\) in units of \(\sqrt J\).
The relations \(1+A^2=4(1+\delta^2)\) and \(2t(a+b)+Jh=t\) give
\[
 Z=\frac{\sqrt J}{2\sqrt{1+\delta^2}}
    =\frac{3t}{\sqrt{5J-4\sqrt{t^4-7t^2+1}}}.
\]
Use the parallelogram test of the three-link calculation with generators \((b,h),(a+b,0)\), normals \((0,1),(-A,1)\), and threshold \(t|d|/\sqrt J\). At \(d=(t,1)\) the second relation gives equality (here \(th>b\)). The five remaining tests hold on 92 intervals from \(3.60\) through \(3.89\).

This comparison is needed for $3.60\le t\le3.97$, $z\le3/128$, $w\ge1/5$. The bearing of $A_0$ is $2\epsilon$, with half-angle tangent $1/t$. If $w<1/t$, the observation of $A_0$ precedes $F$. Use the fixed field labelled left with this precedence. If $w>1/t$, it is central. At equality use a one-sided list as in Lemma~\ref{lem:orders}. In the central case write $R=R_{-z}$, and set
\[
 P=\mu-\rho\delta,\qquad H=\frac{P\rho\sin V}{P+\eta\cos V},
 \qquad u=P+H,\qquad g=1-P+H .
\]
The following observations give two unit sources in (9). The positive splits of the bottom and right cut use equality of projections at their two ends. A displayed bearing is that of $n(\beta)$, independently of the magnitude of the load.
\[
\begin{array}{c|c|c|l}
 i&\text{force }f_i&\beta&\text{location}\\\hline
 0&-RC_0&\pi-\kappa-V&\text{before }2\\
 1&uE&\pi&F\\
 2&A_0&2\epsilon&\text{central}\\
 3&gRN&-V&\text{central cut end}\\
 4&(1-u)E&-\pi&T\\
 5&(1-g)RN&-V&\text{exterior cut end}\\
 6&C_0&-\kappa&\text{right exterior}\\
 7&-RA_0&-\pi+2\epsilon-V&\text{right exterior}
\end{array}\tag{V1}
\]
The table uses local indices, distinct from the moving list (V). In this range $V<2\epsilon$, $\pi-\kappa-V>2\epsilon$ and $-V>-\kappa>-\pi+2\epsilon-V$. Thus $0$ is either in the left exterior or central before $2$. The initial word is $01$ or $10$, followed by $234$. The remaining ranks in decreasing spatial order are $5,6,7$. Removing an interior rank first would disconnect the remaining suffix. Hence the only possible end words are
\[
             756,\quad765,\quad567,\quad576 .\tag{V2}
\]
This is a list of permitted orders, without a claim that all are realized. The same argument holds when several observations have coincident positions, by the ordered splitting in Lemma~\ref{lem:orders}.

\subsubsection{Why the last contact matters}
Suppose first that mark 7 is the first exterior observation after $T$.

We need a bound \(M=\rho\sqrt{1+A^2}\) on every prefix. The complementary singleton cannot be 7 in this case, since 7 has already been taken. Its norm one would exceed \(M\) for part of the interval. Use subscripts for sets of marks. With \(\mathcal R_\phi\) rotation by \(\phi\), direct addition gives
\[
\begin{aligned}
 |S_{01}|^2=|S_{56}|^2
 &=M^2+H^2-2H\rho\sin V+2P\eta(\cos V-1),\\
 \mathcal R_{V/2}S_{0123}
 &=2\cos(V/2)(-\rho+Hz,\rho\delta).
\end{aligned}
\]
For the first line subtract the two norms to obtain \(4[H(P+\eta\cos V)-P\rho\sin V]=0\), then use their average. Both bounds follow from \(0\le H\le\rho\sin V,\ Hz<\rho\) and \(M^2=4\rho^2(1+\delta^2)\). Up to complements the other sets are \(0,1,012,567,5,6\). All have strict squared slack. A total of 1,024 boxes also check the split signs and denominator guards. Thus (3) pays \(2c/M=Z\).

Now suppose that mark 5 comes first.

The unvisited interval contains 6 and 7 and does not contain 5, hence it contains the intermediate ray \(-A_0\). The fields labelled right and right2 use
\[
   F,A_0,H(1/5),H(-l),T,P_o
\]
followed by \(C_0,-A_0\) in the indicated or reversed order. Here \(H(x)\) again denotes the fixed direction, \(P_o\) the exterior cut contact, and \(l,h\) the right cut bounds. Its placeholder \(H(-h)\) has adjacent rank to \(H(-l)\) with no intervening ordinary bearing. Its replacement by the actual exterior contact preserves this circular order.

This placeholder is never a source. Its only outgoing transfer is to the support \(Y\) at \(H(-l)\). Projections of \(P_o-Y\) at \(l,z\) are respectively nonpositive and nonnegative. Divide by the positive vertical component. The coefficient \(2x/(1-x^2)\) of the horizontal difference increases, so the projection at \(h\ge z\) is nonnegative. Use strict interior parameters first. Inward transfers only require an actual point. This justifies the two special fields.

\emph{A full example.}
Take $t=39/10$, $z=1/100$, $w=1/3$. Then $1/t=10/39<w$ and $2tz<1-z^2$, so $V<\epsilon$. The bearing $\pi-\kappa-V=\pi/2+\epsilon-V$ of 0 exceeds $\pi/2>U$, whereas $0<2\epsilon<U$. Thus the initial word is necessarily $01234$. This uses the cut geometry, before any norm is calculated.

Suppose 7 comes first after $T$. By (V2) there are only two complete words, $01234756$ and $01234765$. With $S_I=\sum_{i\in I}f_i$, let a string denote a set of indices when it is a subscript. For a word $a_1\cdots a_8$ the required sets are $\{a_1,\ldots,a_j\}$ for $1\le j\le7$. Since $\sum f_i=0$, any set may be replaced by its complement when computing its norm. Here are all proper nonempty prefixes for the two words.
\begin{center}\small\strutrow
\begin{tabular}{@{}clllr@{}}\hline
$j$&First word&Second word&Set used&Norm, truncated\\\hline
1&0&0&0&.496750700535\\
2&01&01&01&.995815389081\\
3&012&012&012&.964759265044\\
4&0123&0123&0123&.995670048559\\
5&01234&01234&567&.959811219349\\
6&012347&012347&56&.995815389081\\
7&0123475&---&6&.496750700535\\
7&---&0123476&5&.740274064882\\\hline
\end{tabular}
\end{center}
For an exact check use
\[
 \rho=\frac{780}{1621},\quad\eta=\frac{200}{1621},\quad
 (\cos V,\sin V)=\frac{(9999,200)}{10001},\qquad K=\frac{1621}{780}.
\]
Every squared norm and $M^2$ belongs to $\mathbb Q(\sqrt{4K^2-9})$. For a printed entry $a$ the test is $a^2\le S_I\cdot S_I<(a+10^{-12})^2$. Reduce each difference to $b+d\sqrt{4K^2-9}$ and compare squared magnitudes only when the two terms have opposite signs. This gives
\[
 .995815389081<\max_I |S_I|<.995815389082
       <.995879496082<M<.995879496083 .
\]
Yet $|f_7|=|A_0|=1$. Having $\{7\}$ as the complementary singleton would require 7 to be last. In this case it has already been visited at step six. The inequality would be false for the list of all subsets.

If 5 comes first, 7 can be last. This is exactly why the force choice changes. In the ordered expansion $-A_0$ has bearing $-\pi+2\epsilon$, between those of 6 and 7. The suffix immediately after 5 contains 6 and 7, hence also this intermediate rank. The two allowed precedences of $C_0,-A_0$ give the right and right2 lists of the preceding paragraph. For completeness the following data specify their partial sums at this same example, independently of a search for forces.

Use $h=3/128$ and $1/80$, respectively, and $l=0$. With the source notation of Appendix~C.1 take both signs for each of the tilts
\[
 \mathrm u:\ 0,\ 1/50,\ 9/200,\qquad
 \mathrm d:\ -3/50,\ -1/25,\ 0,\ h,\ 1/25,\ 3/50,\ 1/5 .
\]
Merge repeated third rays as in C.1, including the unrotated bottom for flag $\mathrm u$ at $F$. Add $T$ and the placeholder $P_o$ at rank $H(-h)$. Write $G_q=-H(q)$ and $\mathcal D_q=-R_q A_0$. A pair $(X,Y)$ adds its weight times the ray at $X$ to that mark and subtracts the same vector at $Y$. The unlisted weights are zero. These integer weights combine the endpoint fields in ratio $7:1$, since $3.9=(7\cdot3.89+3.97)/8$.
\begin{center}\small\strutrow
\begin{tabular}{@{}lrr@{}}\hline
Source or transfer&Right&Right2\\\hline
$(\mathrm u,-1,0)$&78451437655&81858974651\\
$(\mathrm u,1,0)$&37149156574&34822992414\\
$(\mathrm u,1,9/200)$&1244074090&1268224293\\
$(\mathrm d,-1,-1/25)$&52093503665&37011605416\\
$(\mathrm d,-1,0)$&30859328251&44290099158\\
$(T,F)$&39866665195&40150235688\\
$(T,G_{1/50})$&859729423&729084972\\
$(G_{1/50},G_{9/200})$&823129269&696033086\\
$(\mathcal D_0,\mathcal D_{-1/25})$&23633433705&0\\
$(G_{9/200},\mathcal D_{-3/50})$&134686056&0\\
$(\mathcal D_{-3/50},\mathcal D_{-1/25})$&110825817&0\\
$(P_o,H(0))$&0&14882368552\\\hline
\end{tabular}
\end{center}

There are $52$ ranks in each list. Sort the rays counterclockwise, with $F$ immediately before $T$. Intersect each cyclic interval with the prescribed sequence $F,A_0,H(1/5),H(0),T,P_o$ followed by $C_0,-A_0$ or its reverse. Keep a prefix of that sequence and apply the forward and backward passes in Appendix~B. Including the full set but excluding the empty set gives $398$ and $452$ sets. If $m$ is the sum of the first five weights and $d=2m(.5115+.232t^2)/J$, the minima of $1-|S_I|^2/d^2$ exceed $.01766$ and $.01225$, respectively. These checks use rational arithmetic alone. The applicable norm bound in these two cases is $d$ for the new forces. The singleton of norm one from (V1) is never tested against an inapplicable budget.

\subsubsection{How the numerical certificates prove inequalities}
On \([a,b]\) replace \(x\) by \((a+bX)/(1+X)\) with \(X\ge0\), then clear the common denominator. For \(1,x,x^2\), in that order, the three rows indexed by powers of \(X\) are
\[
             (1,a,a^2),\quad(2,a+b,2ab),\quad(1,b,b^2).
\]
Use the product of the one-variable transformations on a rectangle. The endpoint at infinity is the leading coefficient. Thus nonnegative coefficients prove nonnegativity everywhere. This is sufficient even when the underlying polynomial has a zero at an endpoint. The three-link test performs the corresponding binomial expansion to the actual degrees.

In the force tests use the convex cone of pairs \((D,S)\) with \(D>0,\ |S|<D\). For fixed bearings the factors of \(J\) leave quadratics. Weighting the two endpoint fields with relative weights \(1,X\) gives four coefficient rows. For moving bearings clear the positive \(J(1+z^2)(1+w^2)\). The remaining terms have degree at most two in each of \(t,z,w\). The eight vertex fields have relative weights \(X^i Y^j Z^k,\ i,j,k\in\{0,1\}\), so there are \(4^3=64\) coefficient rows. A single field is repeated at all eight corners. Denominators of fixed tilts are cleared independently.

Each coefficient row is checked for balance, positive budget and \(D^2-S_x^2-S_y^2>0\) with integers. Nonnegative linear combinations preserve the cone as long as at least one coefficient is used. The source signs hold by the same interpolation. No sampling of the interior is needed.

\begin{center}\small\strutrow
\begin{tabular}{@{}lrrr@{}}\hline
Input & Records & Prefix tests before expansion & Squared tests\\\hline
Shallow fixed &2&1,620&6,480\\
Steep fixed &104&197,677&790,708\\
Steep moving &1,500&1,096,468&70,173,952\\\hline
Total &1,606&1,295,765&70,971,140\\\hline
\end{tabular}
\end{center}
The counts include repetitions at different leaves. The minimum relative squared slack, rounded down in units of \(10^{-20}\), is recorded for each field. The output counts serve as diagnostics. Failing even one required inequality stops the run.

\subsubsection{Small cuts through the strip limit}
To complete the lower bound, consider small cuts up to the strip limit.

Assume $V<2\epsilon$. In this paragraph let $A_0,B_0$ denote contacts at $\kappa,-2\epsilon$ with heights $a,b$ above the bottom edge, and horizontal displacement $x$. The latter contact is after $T$. Write $Y$ for vertical variation between them. Test (9) at $\kappa$ to obtain
\[
 c\le\rho x+\eta a+\mu b,\qquad D_*=\sqrt{\rho^2+\mu^2/9}.
\]
If $A_0$ precedes $F$, then $Y\ge a+3b$ by the two bottom visits and the intervening height at least $b$. Otherwise $Y\ge3b-a$ with at least $a$ length already spent. Use $\mu/3\ge\eta$ and $D_*\ge\eta+\mu/3$, both by substitution. Cauchy--Schwarz bounds the first case by $D_*\sqrt{x^2+Y^2}$ and the second by this plus $D_* a$. Thus $\ell\ge3c/\sqrt{1+8\rho^2}$. For $t\ge\cot(\pi/18)$ compare this bound with $L_P$ over the entire paired-arc range. In the variable $s=\cos\alpha$ of Section~2.9 the margin is
\[
 \Delta_{\rm cut}(s)=
 \frac{3c}{\sqrt{1+32c^2s^2}}
 -2\left(m+h_*+\frac{2sc\,Q}{1-2s^2}+c(w-u)\right),
 \qquad c=\sqrt{1-s^2}.
\]
The following strict lower bounds use the full closed cells. The endpoint signs alone would not establish them.
\begin{center}\small\strutrow
\begin{tabular}{@{}llrr@{}}\hline
Branch & Interval in $s$ & Cells & Lower bound for $\Delta_{\rm cut}$\\\hline
Fixed pair & $[\cos\theta_{19},\cos(4\pi/9)]$ &89& $.11698597$\\
Free pair & $[0,\cos\theta_{19}]$ &266& $.33099548$\\\hline
\end{tabular}
\end{center}
Here are the details of the enclosure. Use the endpoint brackets of Section~2.9 rounded outwards in units of $10^{-180}$. In each covered interval $[l,h]$ split off the first and last twentieth. In each resulting part $[a,b]$ use $\max(1,\lceil2000(b-a)\rceil)$ equal subdivisions, rounding internal partition points down on the lattice. Bisect a cell if one of the simultaneous sign or inclusion tests in Section~2.9 is undecided. On a fixed cell put $W=1$ and $m=s$. On a free cell enclose the solution of $\Psi=0$ in the coordinate $m$ by the interval Newton test there and use $W=\sqrt{m^2+c^2}$. For $w-u$ take the arctangent of the determinant of $d(u),d(w)$ divided by their positive dot product. Substitution with outward rounding gives minimum lower endpoints exceeding $.1169859770$ and $.3309954838$, respectively. The cells have matching adjacent endpoints and cover both switching brackets. This proves strict exclusion for every intervening slope, including the common endpoint by either enclosure. The value at $s=0$ is taken by continuity.

To conclude the proof of Theorem~\ref{thm:main}, take a fixed nondegenerate angle and suppose that a strictly shorter path exists. By Lemma~\ref{lem:orders} it produces a single labelled order with strict saving. With that order fixed, every transfer is evaluated at its specified copies of the contacts, and each retained chronological increment is paid for by (3). Up to the first area corner the two cut alternatives bound its cost by the measure value or by the competing zigzag comparison, whichever is smaller. After that corner the three-link, four-link and five-link comparisons and the steep-order checks cover every remaining pair of cuts. In each case (3) excludes the strict saving. The constructions attain the bounds, and continuity includes the limiting junctions. The contact comparison is (C9), with the existence and order proved in Appendix~\ref{sec:numerics}.\hfill$\square$

\subsection{Numerical separation of the junctions}\label{app:distances}
For each $N$ the entries below are positive angular differences in degrees, measured from the two limiting angles. The notation $a[b]$ means $a\times10^b$. Four significant digits suffice to read even the last displayed differences without subtracting almost identical angles. Formula (A4) continues both sequences indefinitely. Recover a lower junction by subtracting the corresponding difference from $F_*$ and an upper one by adding it to $S_*$. For the exact value use the common root selection in Table~2. At each such angle both numerical coordinates can also be recovered to high precision by nesting. For example if $t<t_*=\tan F_*$, then
\[
       \frac{t}{t_*} L(t_*)\le L(t)\le L(t_*),\qquad
 \frac{t}{4L(t_*)^2}\le\Area(t)\le\frac{t_*^2}{4tL(t_*)^2}.
\]
Reverse the two nesting endpoints for $t>\tan S_*$. These bounds explain the loss of numerical separation in tables of unscaled lengths and areas.

\begin{center}\small\renewcommand{\arraystretch}{1.15}
\begin{tabular}{@{}rrrrr@{}}\hline
$N$& $F_*-R_N^-$&$F_*-C_N^-$&$C_N^+-S_*$&$R_N^+-S_*$\\\hline
1&$2.406[-2]$&$6.413[-3]$&$1.095[-2]$&$3.997[-2]$\\
2&$2.598[-3]$&$7.085[-4]$&$1.222[-3]$&$4.441[-3]$\\
3&$2.883[-4]$&$7.883[-5]$&$1.366[-4]$&$4.961[-4]$\\
4&$3.210[-5]$&$8.777[-6]$&$1.527[-5]$&$5.545[-5]$\\
5&$3.574[-6]$&$9.774[-7]$&$1.707[-6]$&$6.198[-6]$\\
6&$3.980[-7]$&$1.088[-7]$&$1.907[-7]$&$6.927[-7]$\\
7&$4.433[-8]$&$1.212[-8]$&$2.132[-8]$&$7.743[-8]$\\
8&$4.936[-9]$&$1.350[-9]$&$2.383[-9]$&$8.654[-9]$\\
9&$5.497[-10]$&$1.503[-10]$&$2.664[-10]$&$9.673[-10]$\\
10&$6.122[-11]$&$1.674[-11]$&$2.977[-11]$&$1.081[-10]$\\
11&$6.817[-12]$&$1.864[-12]$&$3.328[-12]$&$1.209[-11]$\\
12&$7.591[-13]$&$2.076[-13]$&$3.720[-13]$&$1.351[-12]$\\
13&$8.454[-14]$&$2.312[-14]$&$4.158[-14]$&$1.510[-13]$\\
14&$9.414[-15]$&$2.574[-15]$&$4.647[-15]$&$1.688[-14]$\\
15&$1.048[-15]$&$2.867[-16]$&$5.194[-16]$&$1.886[-15]$\\
16&$1.167[-16]$&$3.193[-17]$&$5.806[-17]$&$2.108[-16]$\\
17&$1.300[-17]$&$3.555[-18]$&$6.489[-18]$&$2.357[-17]$\\
18&$1.448[-18]$&$3.959[-19]$&$7.253[-19]$&$2.634[-18]$\\
19&$1.612[-19]$&$4.409[-20]$&$8.107[-20]$&$2.944[-19]$\\
20&$1.795[-20]$&$4.910[-21]$&$9.062[-21]$&$3.291[-20]$\\
21&$1.999[-21]$&$5.468[-22]$&$1.013[-21]$&$3.678[-21]$\\
22&$2.227[-22]$&$6.089[-23]$&$1.132[-22]$&$4.111[-22]$\\
23&$2.480[-23]$&$6.780[-24]$&$1.265[-23]$&$4.596[-23]$\\
24&$2.761[-24]$&$7.551[-25]$&$1.414[-24]$&$5.137[-24]$\\
25&$3.075[-25]$&$8.409[-26]$&$1.581[-25]$&$5.741[-25]$\\
26&$3.424[-26]$&$9.364[-27]$&$1.767[-26]$&$6.417[-26]$\\
27&$3.813[-27]$&$1.043[-27]$&$1.975[-27]$&$7.173[-27]$\\
28&$4.247[-28]$&$1.161[-28]$&$2.208[-28]$&$8.017[-28]$\\
\hline\end{tabular}
\end{center}
\par

\begin{center}\small\renewcommand{\arraystretch}{1.15}
\begin{tabular}{@{}rrrrr@{}}\hline
$N$& $F_*-R_N^-$&$F_*-C_N^-$&$C_N^+-S_*$&$R_N^+-S_*$\\\hline
29&$4.729[-29]$&$1.293[-29]$&$2.468[-29]$&$8.961[-29]$\\
30&$5.266[-30]$&$1.440[-30]$&$2.758[-30]$&$1.002[-29]$\\
31&$5.864[-31]$&$1.604[-31]$&$3.083[-31]$&$1.120[-30]$\\
32&$6.531[-32]$&$1.786[-32]$&$3.446[-32]$&$1.251[-31]$\\
33&$7.273[-33]$&$1.989[-33]$&$3.852[-33]$&$1.399[-32]$\\
34&$8.099[-34]$&$2.215[-34]$&$4.305[-34]$&$1.563[-33]$\\
35&$9.019[-35]$&$2.466[-35]$&$4.812[-35]$&$1.747[-34]$\\
36&$1.004[-35]$&$2.746[-36]$&$5.378[-36]$&$1.953[-35]$\\
37&$1.118[-36]$&$3.058[-37]$&$6.012[-37]$&$2.183[-36]$\\
38&$1.246[-37]$&$3.406[-38]$&$6.719[-38]$&$2.440[-37]$\\
39&$1.387[-38]$&$3.793[-39]$&$7.511[-39]$&$2.728[-38]$\\
40&$1.545[-39]$&$4.224[-40]$&$8.395[-40]$&$3.049[-39]$\\
41&$1.720[-40]$&$4.704[-41]$&$9.383[-41]$&$3.408[-40]$\\
42&$1.915[-41]$&$5.238[-42]$&$1.049[-41]$&$3.809[-41]$\\
43&$2.133[-42]$&$5.833[-43]$&$1.172[-42]$&$4.257[-42]$\\
44&$2.375[-43]$&$6.496[-44]$&$1.310[-43]$&$4.759[-43]$\\
45&$2.645[-44]$&$7.234[-45]$&$1.465[-44]$&$5.319[-44]$\\
46&$2.946[-45]$&$8.055[-46]$&$1.637[-45]$&$5.945[-45]$\\
47&$3.280[-46]$&$8.971[-47]$&$1.830[-46]$&$6.645[-46]$\\
48&$3.653[-47]$&$9.990[-48]$&$2.045[-47]$&$7.427[-47]$\\
49&$4.068[-48]$&$1.112[-48]$&$2.286[-48]$&$8.302[-48]$\\
50&$4.530[-49]$&$1.239[-49]$&$2.555[-49]$&$9.279[-49]$\\
51&$5.045[-50]$&$1.380[-50]$&$2.856[-50]$&$1.037[-49]$\\
52&$5.618[-51]$&$1.536[-51]$&$3.192[-51]$&$1.159[-50]$\\
53&$6.256[-52]$&$1.711[-52]$&$3.568[-52]$&$1.296[-51]$\\
54&$6.967[-53]$&$1.905[-53]$&$3.988[-53]$&$1.448[-52]$\\
55&$7.759[-54]$&$2.122[-54]$&$4.458[-54]$&$1.619[-53]$\\
56&$8.640[-55]$&$2.363[-55]$&$4.983[-55]$&$1.809[-54]$\\
57&$9.622[-56]$&$2.631[-56]$&$5.569[-56]$&$2.023[-55]$\\
58&$1.071[-56]$&$2.930[-57]$&$6.225[-57]$&$2.261[-56]$\\
59&$1.193[-57]$&$3.263[-58]$&$6.958[-58]$&$2.527[-57]$\\
60&$1.329[-58]$&$3.634[-59]$&$7.777[-59]$&$2.824[-58]$\\
61&$1.480[-59]$&$4.046[-60]$&$8.693[-60]$&$3.157[-59]$\\
62&$1.648[-60]$&$4.506[-61]$&$9.716[-61]$&$3.528[-60]$\\
63&$1.835[-61]$&$5.018[-62]$&$1.086[-61]$&$3.944[-61]$\\
64&$2.043[-62]$&$5.588[-63]$&$1.214[-62]$&$4.408[-62]$\\
65&$2.276[-63]$&$6.223[-64]$&$1.357[-63]$&$4.927[-63]$\\
\hline\end{tabular}
\end{center}
\par

\begin{center}\small\renewcommand{\arraystretch}{1.15}
\begin{tabular}{@{}rrrrr@{}}\hline
$N$& $F_*-R_N^-$&$F_*-C_N^-$&$C_N^+-S_*$&$R_N^+-S_*$\\\hline
66&$2.534[-64]$&$6.930[-65]$&$1.517[-64]$&$5.507[-64]$\\
67&$2.822[-65]$&$7.717[-66]$&$1.695[-65]$&$6.156[-65]$\\
68&$3.143[-66]$&$8.594[-67]$&$1.895[-66]$&$6.881[-66]$\\
69&$3.500[-67]$&$9.570[-68]$&$2.118[-67]$&$7.691[-67]$\\
70&$3.897[-68]$&$1.066[-68]$&$2.367[-68]$&$8.596[-68]$\\
71&$4.340[-69]$&$1.187[-69]$&$2.646[-69]$&$9.608[-69]$\\
72&$4.833[-70]$&$1.322[-70]$&$2.957[-70]$&$1.074[-69]$\\
73&$5.382[-71]$&$1.472[-71]$&$3.305[-71]$&$1.200[-70]$\\
74&$5.994[-72]$&$1.639[-72]$&$3.695[-72]$&$1.342[-71]$\\
75&$6.675[-73]$&$1.825[-73]$&$4.130[-73]$&$1.500[-72]$\\
76&$7.433[-74]$&$2.033[-74]$&$4.616[-74]$&$1.676[-73]$\\
77&$8.277[-75]$&$2.263[-75]$&$5.159[-75]$&$1.874[-74]$\\
78&$9.218[-76]$&$2.521[-76]$&$5.767[-76]$&$2.094[-75]$\\
79&$1.026[-76]$&$2.807[-77]$&$6.446[-77]$&$2.341[-76]$\\
80&$1.143[-77]$&$3.126[-78]$&$7.205[-78]$&$2.616[-77]$\\
\hline\end{tabular}
\end{center}

\medskip
\noindent\textbf{AI usage disclosure:} The author provided the methodological framework, while GPT-6.2 Astra assisted with numerical calculations, checking proofs, and editing the manuscript.

\bigskip
\noindent College of Engineering and Computer Science, University of Central Florida, Orlando, FL, USA

Email: \underline{zhipeng.deng@ucf.edu}

\end{document}